\documentclass[11pt,a4paper]{article}
\usepackage[T1]{fontenc}
\usepackage{lmodern,amsmath,amssymb,amsthm,mathtools,booktabs,array,tabularx,microtype}
\usepackage[margin=25mm]{geometry}
\usepackage{xcolor}
\usepackage[colorlinks=true,linkcolor=teal!55!black,citecolor=teal!55!black,urlcolor=teal!55!black]{hyperref}
\ifdefined\pdfglyphtounicode
  \pdfglyphtounicode{producttext}{220F}
  \pdfglyphtounicode{productdisplay}{220F}
  \pdfglyphtounicode{summationtext}{2211}
  \pdfglyphtounicode{summationdisplay}{2211}
  \pdfglyphtounicode{intersectiondisplay}{22C2}
  \pdfglyphtounicode{uniontext}{22C3}
  \pdfglyphtounicode{floorleftbigg}{230A}
  \pdfglyphtounicode{floorrightbigg}{230B}
  \pdfglyphtounicode{parenleftbig}{0028}
  \pdfglyphtounicode{parenrightbig}{0029}
  \pdfglyphtounicode{parenleftbigg}{0028}
  \pdfglyphtounicode{parenrightbigg}{0029}
  \pdfglyphtounicode{vextendsingle}{007C}
\fi
\hypersetup{pdftitle={Splitting weighted multiple blocking sets in PG(2,q)},
  pdfauthor={Peter Sziklai},pdfsubject={Version 14}}
\newtheorem{theorem}{Theorem}[section]
\newtheorem{lemma}[theorem]{Lemma}
\newtheorem{proposition}[theorem]{Proposition}
\newtheorem{corollary}[theorem]{Corollary}

\theoremstyle{remark}
\numberwithin{equation}{section}
\newcommand{\F}{\mathbb F}
\newcommand{\PP}{\mathbb P}
\newcommand{\PG}{\operatorname{PG}}
\newcommand{\ord}{\operatorname{ord}}

\newcommand{\Div}{\operatorname{div}}

\newcommand{\Nm}{\operatorname{Nm}}

\usepackage{fancyhdr}
\newcommand{\guide}[1]{\par\smallskip\noindent\textbf{#1}\enspace}
\allowdisplaybreaks[2]
\title{Splitting weighted multiple blocking sets in $\PG(2,q)$}
\author{Peter Sziklai\thanks{ELTE E\"otv\"os Lor\'and University, Institute of Mathematics,
Department of Computer Science, P\'azm\'any P\'eter s\'et\'any 1/C,
H-1117 Budapest, Hungary, and Department of Mathematics, J. Selye
University, 945 01 Komarno, Slovakia. \texttt{peter.sziklai@ttk.elte.hu}}}
\date{}
\begin{document}
\maketitle
\begin{abstract}
Let $q=p^h$ and $2\le t<p$. For a minimal weighted $t$-fold blocking
set $B$ in $\PG(2,q)$, let $e$ be the largest integer in $[0,h]$ for
which all line weights are $t$ modulo $p^e$. If $|B|<tq+(q+3)/2$,
then $e\mid h$, and any splitting into $t$ ordinary blocking sets
is unique up to order. We prove that such a splitting exists for
$t=2$ or $p^e\ge3t+1$. In the latter case the much weaker hypothesis
$|B|\le(p^e-1)q+t$ suffices. Indeed we prove a gap in the possible
sizes, forcing $|B|\le t(q+1)+(q-p^e)/2$.


\end{abstract}

\section{Introduction}
Let $q=p^h$ with $p$ prime. Take two distinct lines in $\PG(2,q)$
and count their intersection twice. This gives a minimal double
blocking set. A line through the intersection
sees both copies there, and a line missing it sees one point on each
of the two lines.

More generally, give each point $P$ a nonnegative integer weight
$w(P)$, thought of as a number of copies. Write $|B|=\sum_Pw(P)$ and
$n_\ell=\sum_{P\in\ell}w(P)$. If $n_\ell\ge t$ for every line, $B$
is a \emph{weighted $t$-fold blocking set}. Can we colour the copies
with $t$ colours so that every line sees every colour?

We call $B$ \emph{minimal} if reducing any positive weight by one
destroys the blocking property. Equivalently, every support point
lies on a $t$-secant, a line of weight exactly $t$. Such a line
needs one copy of each colour. Thus $w(P)\le t$, and in any solution
the copies of a point have distinct colours. Put
\[
 e=\max\{0\le i\le h:n_\ell\equiv t\pmod{p^i}\text{ for every }\ell\},
 \qquad r=p^e .
\]
\begin{theorem}\label{main}
Suppose $q=p^h$, $2\le t<p$, and $B$ is a minimal weighted $t$-fold
blocking set in $\PG(2,q)$ with
\[
 |B|=t(q+1)+c<tq+\frac{q+3}{2}.
\]
If $p^e\ge3t+1$ or $t=2$, then $B$ splits. More precisely, there
is a unique multiset of ordinary minimal
blocking sets $B_1,\ldots,B_t$ such that $w=\sum_i 1_{B_i}$.
Their sizes are at most $q+1+c<3(q+1)/2$.
Summands may be lines, may meet, and may coincide. Writing $e(B_i)$
for the exponent of $B_i$, defined in the same way with $t=1$, we have
$e=\min_i e(B_i)$ and $e\mid h$.
\end{theorem}

For ordinary $B$ the summands are disjoint. Under the strict size
bound the only case left open is $e=1$, $t\ge3$, $t<p<3t$, since
$e\ge1$ by Lemma~\ref{lem:fssw} and $p^2\ge(t+1)^2\ge3t+2$.

The next result allows a much larger upper bound when the line
weights satisfy a sufficiently strong congruence. Here $r$ may be
\emph{any} prescribed power of $p$ dividing $q$.

\begin{theorem}[Size gap]\label{thm:gap}
Let $1\le t<p$ and let $B$ be a minimal weighted $t$-fold blocking set
in $\PG(2,q)$. Suppose every line has weight $t\bmod r$, where
$r\mid q$ and $r\ge3t+1$. Then
\[
 |B|\le(r-1)q+t\qquad\Longrightarrow\qquad
 |B|\le t(q+1)+\frac{q-r}{2}.
\]
In particular, for $2\le t<p$ and $p^e\ge3t+1$ all conclusions of
Theorem~\ref{main} hold under the size bound $|B|\le(p^e-1)q+t$.
\end{theorem}

Indeed the upper bound on the right is less than $tq+(q+3)/2$.
We prove the gap in Section~\ref{sec:gap}. It uses only the incidence
counts and polynomial arguments of Sections~\ref{moments}--\ref{tests}
and~\ref{sec:large-dual}, independently of the splitting theorem.

\begin{corollary}[Exponent divisibility]\label{thm:exp}
For $2\le t<p$, every minimal weighted $t$-fold blocking set of
size less than $tq+(q+3)/2$ satisfies $e\mid h$.
\end{corollary}
\begin{proof}
By Lemma~\ref{lem:fssw}, $e\ge1$. If $e\ge2$, Theorem~\ref{main} applies.
\end{proof}

\begin{proposition}\label{prop:unique}
For $2\le t<p$, a minimal weighted $t$-fold blocking set of size less
than $tq+(q+3)/2$ is a sum of $t$ ordinary blocking sets in at most
one way, up to the order of the summands.
\end{proposition}
We prove this in Section~\ref{sec:colours}. This uniqueness concerns the
summands of a minimal set. It is different from the unique reducibility
of Harrach \cite{Harrach}, which concerns the minimal weighted blocking
set contained in a larger one.

\paragraph{The linearity conjecture.}
A blocking set is \emph{linear} if it is a projection of a subgeometry
over a subfield of $\F_q$. The Linearity Conjecture \cite{Sziklai}
states that every small minimal blocking set in $\PG(2,q)$ is linear.
Its general form for multiple blocking sets \cite{Sziklai,FSSW} states
that, for $t$ small enough, a small minimal $t$-fold blocking set is a
union, not necessarily disjoint, of linear and possibly multiple
blocking sets. Here small means size less than $tq+(q+3)/2$, as in
Theorem~\ref{main}. For $t=2$ and for $p^e\ge3t+1$, Theorem~\ref{main}
proves the splitting part of this conjecture, also for weighted sets.
Since the summands are lines or small minimal blocking sets, the rest
reduces to $t=1$. There the conjecture is known for sets of R\'edei
type \cite{BBBSS,Ball03,SzRedei}, hence for $q=p^3$, $p\ge7$
\cite{Polverino}. The preprint \cite{SzLC} gives a proof of the
planar conjecture for $p^e\ne3,4$. Combined with it, Theorem~\ref{main}
gives the general conjecture whenever $t<p$ and $p^e\ge3t+1$, since
every summand has exponent at least $e$.

\paragraph{Higher dimensions.}
In the companion paper \cite{SzHigher} we use a spread to extend
Theorem~\ref{main} to $\PG(n,q)$. Let $n\ge3$, $1\le k\le n-1$ and
$2\le t<p$. For a minimal weighted $t$-fold $k$-blocking set $B$,
define $e$ as above, using $(n-k)$-spaces in place of lines.
If $t=2$ or $p^e\ge3t+1$, then $|B|<tq^k+(q^k+3)/2$ implies a unique
splitting into $t$ ordinary minimal $k$-blocking sets $B_i$, with
$e=\min_i e(B_i)$. For $k=1$ the strict bound is sharp even when
$t=2$. For $k\ge2$ its right hand side can be increased by
$\min\{k-1,(p+1)/2\}$. When $p^e\ge3t+1$, the size gap of
Theorem~\ref{thm:gap} gives the same splitting for $|B|\le(p^e-1)q^k$.
For odd $q$ the same construction reduces the linearity of small
minimal $k$-blocking sets to the planar case and, assuming planar
linearity, gives sharp lower bounds on the sizes of intersections
of the summands.

\paragraph{Background.}
For $t=1$ the same size condition defines the small blocking sets. If such a set is minimal, every line meets it in $1$ modulo $p$ points, by a theorem of Sz\H{o}nyi \cite{Szonyi}, and the
exponent divides $h$ \cite[Corollary 4.18]{Sziklai}. Ball proved lower
bounds for the size of multiple blocking sets \cite{Ball96}. Small multiple
blocking sets were studied with lacunary polynomials by Blokhuis, Storme
and Sz\H{o}nyi \cite{BSS}. Blokhuis, Lov\'asz, Storme and Sz\H{o}nyi
added algebraic curves and proved a $t$ (mod $p$) result for small
$t$-fold blocking sets in $\PG(2,q)$ \cite{BLSS}. Ferret, Storme,
Sziklai and Weiner proved the corresponding result for weighted $t$-fold
blocking sets \cite{FSSW}, which is our starting point. Recently
Csajb\'ok, Kepes, Robin, S\'ogor, Wang and Williams constructed small
$2$- and $3$-fold blocking sets in $\PG(2,p^n)$ as disjoint unions of
linear blocking sets \cite{CKRSWW}. Small double blocking sets, and their
use for colourings of the plane, are studied in \cite{BHS,DHSV,CsH}.
In coding theory weighted multiple blocking sets are weighted
minihypers. For small parameters these are sums of lines and points
\cite{DMS}, and Landjev and Storme study planar ones with the parameters
of a sum of lines \cite{LandjevStorme}. The R\'edei polynomial goes back to
\cite{Redei}. We prove the polynomial identities used below.

\subsection*{How the proof works}
Write $V=(X,Y,Z)$ for the triple of indeterminates giving homogeneous
coordinates in the dual plane, our \emph{source plane}. For each support point choose
a rational coordinate vector $a$ and put $w_a=w(a)$. The dual lines
$L_a:\ a\cdot V=0$ form the \emph{arrangement}. We call $L_a$ simple
if $w_a=1$. The R\'edei polynomial $R(V)=\prod_a(a\cdot V)^{w_a}$
has one factor for every copy of $a$ in $B$. We know the factors and
seek their grouping into colours.

A nonzero rational value $v$ of $V$ represents a line of weight
$n_v$. Put $k_v=(n_v-t)/r$. The multiplicity of $R$ at $v$ is
$t+rk_v$. Write $V^{[q]}=(X^q,Y^q,Z^q)$ and let $F$ be the cross
product of $V$ and $V^{[q]}$. With forms $g_I$ of degree $m=c/r$,
Section~\ref{normal} separates the two terms by writing
\[
 R(V)=\sum_{|I|=t}g_I(V)^r F(V)^I,\qquad
 F(V)=V\times V^{[q]}.
\]
At $v$ the coordinates of $F$ supply the compulsory $t$ incidences.
The coefficients supply the remaining multiplicity in multiples of
$r$. Let $u=(u_0,u_1,u_2)$ be independent coordinates in an auxiliary
plane. Replacing $F$ by $u$ and taking $r$th roots of the coefficients
gives $\Gamma(V,u)=\sum g_I(V)u^I$. A factor of degree $j$ in $u$ gives
a $j$-fold blocking set. A linear factor gives one colour.

There is a catch. Even when $\Gamma$ describes $t$ lines, choosing
one may require an extension field, as for $u_0^2-Xu_1^2$ over
$\F_q(X)$. We use the rational zeros on the lines of $R$ twice,
first to force linear factors and then to show that they are defined
over the required field.

We call the coefficient point $s=[s_0:s_1:s_2]$ of a linear factor
$s\cdot u$ a \emph{label}. Each choice gives a sheet over the source
plane. For differentiation $\delta$ in a fixed source direction,
scaled to clear poles, the Wronskian is $\det(s,\delta s,\delta^2s)$.
Put $x=X/Z$, $y=Y/Z$. The matrix $M$ in the table is invertible over
the field obtained by adjoining the coordinate ratios of $s$ to
$\overline{\F}_q(x,y)$. We write $\sim$ for proportionality and
take bracketed powers of vectors and matrices entry by entry.

If expanding the coordinate ratios of a label across a curve requires
fractional powers of a variable vanishing simply along it, we speak
of \emph{ramification}. Such curves form the \emph{branch curve}.

\smallskip
\begin{center}\small
\renewcommand{\arraystretch}{1.12}
\begin{tabularx}{\linewidth}{@{}lXr@{}}
\toprule
Case & Main step & Section\\
\midrule
All cases & Counts, construction of $\Gamma$, uniqueness and the Hessian
 & \ref{moments}--\ref{tests}\\
$t=2$ & Separate proof using a conic and its discriminant &\ref{sec:ternary}\\
$3c\ge q$ & Extra argument for the Hessian, only for $e=1$ and $t\ge3$
&\ref{sec:large-dual}\\
$t\ge3$ & Follow a single linear factor and differentiate its coefficients &\ref{sec:weighted-spectral}\\
 & Prove that the Wronskian vanishes &\ref{sec:square}\\
 & Obtain $s\sim M^{[p^e]}V$ by successive root extraction &\ref{sec:jet}\\
 & Count ramification on simple arrangement lines &\ref{sec:global-polar}\\
 & Bound the same count using directions at singular points of the branch curve &\ref{sec:slopes}\\
All cases & Finish the induction and determine the exponent &\ref{conclusion}\\
Size gap & Compare an average with a root count on one line &\ref{sec:gap}\\
\bottomrule
\end{tabularx}
\end{center}

Sections~\ref{sec:weighted-spectral}--\ref{sec:slopes} count zeros of
algebraic functions, mostly on one \emph{variable line}
$y=\alpha x+\beta$ with $\alpha,\beta$ independent indeterminates.
Section~\ref{sec:global-polar} states three rules for counting on
individual sheets. One can read the application first.
Appendix~\ref{app:facts} proves the rules using finite fields,
polynomials and power series.

\section[Incidence counts]{Counting incidences with multiplicities}\label{moments}
Put $S_2=\sum_a w_a(w_a-1)$, where $w_a=w(a)$.
This counts ordered pairs of \emph{different copies at the same point}.
In a splitting it equals $2\sum_{i<j}|B_i\cap B_j|$. In the opening
example $S_2=2$. We cannot simply discard this term in a second
moment calculation.

\guide{Removing a line.}
Call a point of weight zero \emph{exterior}. There is one, since
$|B|<q^2+q+1$. The lines through an exterior point contain every copy
exactly once, so the excesses $n_\ell-t$ in its pencil sum to $c$. We
use the following results.

\begin{lemma}[{\cite[Theorems 2.2, 2.5 and 2.13]{FSSW}}]\label{lem:fssw}
Let $1\le t<p$ and let $B$ be a minimal weighted $t$-fold blocking set
with $|B|=t(q+1)+c<tq+(q+3)/2$.
\begin{enumerate}
\item[(a)] Every line has weight congruent to $t$ modulo $p$. Thus $e\ge1$.
\item[(b)] If $c=0$, then $B$ is a sum of $t$ lines.
\item[(c)] If $t\ge2$ and the support contains a full line, then removing one copy
of it leaves a minimal weighted $(t-1)$-fold blocking set with the same $c$.
\end{enumerate}
\end{lemma}

In using the cited results, Theorem~2.5 gives (b) and excludes $c=1$
for minimal sets in our range. For $c=0$ the sum of lines gives (a)
directly, and for $c\ge2$ we use Theorem~2.13.
The pencil sum gives $c\ge0$ and $r\mid c$. The size bound gives
$t+c\le(q+1)/2$, hence $2t+c<q+2$ as needed for line removal.

We argue by induction on $t$ for the splitting. At $t=1$ the set is
already ordinary by minimality. We determine the exponents at the end.
In (c) only the removed line changes its excess, by $q$. Thus the
exponent, defined using powers up to $q$, stays the same. In (b) it is
$h$. We may therefore assume that no full line is in the support,
$c>0$, and $r\ge3t+1$ unless $t=2$.

\guide{Changing to the dual plane.}
Write $v$ for the point representing a line of weight $n_v$,
and $L_a$ for the dual line of a support point $a$.
The lines $L_a$, taken with weights $w_a$, form the \emph{arrangement}.
A simple line means $w_a=1$. Put
\[
 Q=q/r,\quad m=c/r,\quad n_v=t+rk_v,\qquad
 Q\ge p,\quad 0<m<Q/2,\quad 0\le k_v\le m .
\]
Here $Q\ge p$ since $r$ divides $c$ and $0<c<q$, and $m<Q/2$ since
$c<q/2$. Every original line has an exterior point, so its excess is
at most $c$ by the pencil count. This gives $k_v\le m$ and
$n_v\le t+c<q$.
A point with $k_v=1$ corresponds to a $(t+r)$-secant. We call
such a point a point of first positive excess.

\guide{Two counts.}
A pair of copies at different points lies on just one line, whereas
copies at the same point lie together on $q+1$ lines. Thus
\[
 \sum_v n_v=(q+1)|B|,\qquad
 \sum_v n_v(n_v-1)=|B|(|B|-1)+q S_2 .
\]
Substitute $n_v=t+rk_v$ and subtract the first moment from the
second with the appropriate multiplier. We obtain
\begin{align}
 r\sum_v k_v&=tq+c(q+1),\label{M1}\\
 r^2\sum_v k_v^2&=tq(q-t+1)+qc+c^2+qS_2,\label{M2}\\
 \Phi_w:=r^2\sum_v k_v(k_v-1)
 &=c^2-((r-1)q+r)c+tq(q-r-t+1)+qS_2.\label{Phi}
\end{align}
The last count receives contributions only from $k_v\ge2$.
All three identities hold for any $r\mid q$ with $n_v\equiv t\pmod r$,
without a size restriction. We use them again in Section~\ref{sec:gap}.

\section[The R\'edei polynomial]{Grouping the factors of the R\'edei polynomial}\label{normal}
Let $k=\F_q$ and $V=(X,Y,Z)$. The R\'edei polynomial and the equation of
a typical line of its arrangement are
\[
 R(V)=\prod_{a}(a\cdot V)^{w_a},\qquad L_a:\ a\cdot V=0 .
\]
Choose one rational representative for each point. Only an overall
nonzero scalar depends on this choice. Write $V^{[b]}$ for coordinatewise
$b$th powers. The vector
\[
 F=V\times V^{[q]}=(YZ^q-ZY^q,\ ZX^q-XZ^q,\ XY^q-YX^q)
\]
vanishes at precisely the rational projective points. At any other
point it gives the line joining the point to its Frobenius image.
A polynomial in two triples $V,u$ has bidegree $(d,s)$ if it is
homogeneous of degree $d$ in $V$ and of degree $s$ in $u$.
We call these the source and auxiliary degrees, respectively.
For $U=\sum_I g_I(V)u^I$ we use the convention
\[
 U^{[r]}(V,u)=\sum_I g_I(V)^r u^I .
\]
In particular $u$ is left alone. Our aim is to write $R$ as
$\Gamma^{[r]}(V,F)$, where $\Gamma$ has bidegree $(m,t)$.

\guide{The opening example again.}
The points $a=(0,b,d)$ of a full line give all the factors
$bY+dZ$ up to scalar. Their product is $F_0=YZ^q-ZY^q$ up
to a constant. Similarly the points $(b,0,d)$ give $F_1$.
For their sum $R$ is therefore $F_0F_1$ and $\Gamma=u_0u_1$,
up to constants. The common point gives a factor $Z$ in both
$F_0$ and $F_1$. Taking the first line twice gives $\Gamma=u_0^2$.
The aim is to recover such a grouping when $c>0$.

\subsection{Polynomial division on the grid}
There are three expressions $X^q-X,Y^q-Y,Z^q-Z$ on the affine grid.
The next lemma explains how homogeneity replaces them by the three
coordinates of $F$.

\begin{lemma}\label{sat}
Let $T$ be homogeneous of degree $s(q+1)+d$ and have multiplicity
at least $s$ at every rational point. If $d\ge0$ and $d+2s<q$,
then $T=U(V,F)$ for some $U$ of bidegree $(d,s)$.
\end{lemma}
\begin{proof}
We may take $s>0$. Put $D=V^{[q]}-V$. Every polynomial has a unique
expansion $\sum_I h_I(V)D^I$, with individual degrees of $h_I$ less
than $q$. Indeed, for a graded monomial order the polynomials $V^J D^I$,
$0\le J_i<q$, have distinct leading monomials $V^{J+qI}$, one for
each monomial.
The degree bound gives $q|I|+\deg h_I\le sq+s+d$, so $|I|\le s$.

Why are there no terms with $|I|<s$? Take the least such degree $j$
and expand at a rational vector $v$. The terms of degree $j$ in
$T(v+W)$ are $(-1)^j\sum_{|I|=j}h_I(v)W^I$. Hence every such
$h_I$ vanishes on the whole grid, including the origin, and is zero.
Thus $T=H(V,D)$, where $H(V,W)=\sum_{|I|=s} h_I(V)W^I$.
Each $h_I$ is homogeneous of degree $s+d$. Indeed the basis elements
$V^JD^I$ are homogeneous for the grading by degree modulo $q-1$, so all
degrees in $h_I$ are congruent to $s+d$. As $\deg h_I\le s+d<q-1$, only
$s+d$ occurs.

Expand $H(V,W+\lambda V)=\sum_{j=0}^s\lambda^j H_j(V,W)$.
Putting $W=V^{[q]}$ and $\lambda=-1$ gives $T$.
The terms have different total degrees $sq+s+d-j(q-1)$,
so $H_j(V,V^{[q]})=0$ for $j>0$. The $V$-degree in $H_j$ is
$s+d+j<q$, so distinct monomials remain distinct under this
substitution. Consequently
\[
 H(V,W+\lambda V)=H(V,W),\qquad T=H(V,V^{[q]}).
\]

For $X\ne0$, subtract $(W_0/X)V$ from $W$. The remaining entries
are $0,u_2/X,-u_1/X$, where $u=V\times W$. Thus $X^sH$ is a
polynomial in $V,u$. We can cancel the $X$'s one at a time.
Indeed, if $X^aH=P(V,V\times W)$ with $a>0$, set $X=0$.
Then $P(0,Y,Z;u)$ vanishes for $Yu_1+Zu_2=0$. This is a polynomial
identity, as is seen by taking $Y\ne0$ and varying $W$ freely.
It follows by division and Gauss's lemma that this specialization is
a multiple of $Yu_1+Zu_2$. Subtract the corresponding multiple of
$V\cdot u$ from $P$. The result is divisible by $X$, and its value
at $u=V\times W$ is unchanged. Repetition gives $H=U(V,V\times W)$.
Counting degrees gives $(d,s)$.
\end{proof}

\subsection{Taking roots of the coefficients}
On a rational line $a\cdot V=0$ we have $F=a\phi_a$, where the
binary form $\phi_a$ has the $q+1$ rational points as simple zeros.
For example, on $X=0$ we have $\phi_a=YZ^q-ZY^q$ for $a=(1,0,0)$.
Hence on this line $U(V,F)=\phi_a^s U(V,a)$.
We want to pass from powers on the individual lines to powers in one
polynomial valid for all lines.

\begin{lemma}\label{extract}
Let $U(V,u)$ have bidegree $(d,s)$ with $r\mid d$ and $d+s<q$.
If on every rational line $a\cdot V=0$ the binary form $U(V,a)$
is an $r$th power, then
\[
 U(V,F)=\Lambda^{[r]}(V,F),\qquad \deg_V\Lambda=d/r,\quad\deg_u\Lambda=s .
\]
Here zero counts as an $r$th power.
\end{lemma}
\begin{proof}
On the line with coordinates $(a,b,1)$ substitute $Z=-aX-bY$.
In the resulting polynomial in $X,Y$ every coefficient has degree
at most $d+s$ in $a,b$. If either exponent of $X,Y$ is not divisible
by $r$, that coefficient vanishes at all $q^2$ choices of $a,b$.
Thus it is identically zero. We have proved the same assertion for
indeterminate $a,b$.

For an arbitrary $u$ with $u_2\ne0$, substitute
$Z=-(u_0X+u_1Y)/u_2$. Only $X^r,Y^r$ occur, with denominators
powers of $u_2$. Clear these denominators and write
$W=(X^r,Y^r,Z^r)$. On $V\cdot u=0$ we have
\[
 u_2^a U(V,u)=P(W,u),\qquad u_0^r W_0+u_1^r W_1+u_2^r W_2=0 .
\]
If $a>0$, put $u_2=0$. Now $P(W,u_0,u_1,0)$ is divisible by
$u_0^r W_0+u_1^r W_1$. Indeed solve for $W_1$ when $u_1\ne0$
and use Gauss's lemma, just as above. Subtract a multiple of the
displayed relation and cancel $u_2$. This cancellation is valid
modulo $V\cdot u$ since that polynomial is irreducible and does not
divide $u_2$. Repetition gives a polynomial in $W,u$ with no
denominators. Its coefficients in $u$ are $r$th powers in $V$ since
$k$ is perfect. Taking the specified bidegree and putting $u=F$
finishes the proof. In particular there is no need to assume $s<r$.
\end{proof}

\begin{lemma}[Uniqueness rule]\label{lem:unique}
Let $P(V,u)$ be bihomogeneous with $\deg_VP<q$ and $P(V,F)=0$.
\begin{enumerate}
\item[(a)] Then $V\cdot u$ divides $P(V,u)$.
\item[(b)] If, for a power $r'$ of $p$, the coefficients of $P$ as a
polynomial in $u$ are polynomials in $V^{[r']}$, then $(V\cdot u)^{r'}$
divides $P$.
\item[(c)] In particular, if $P=\Lambda^{[r']}$ and $\deg_uP<r'$, then $P=0$.
\end{enumerate}
\end{lemma}
\begin{proof}
There are two obvious relations $V\cdot F=V^{[q]}\cdot F=0$.
For (a), first allow division by $X$ and eliminate $u_0$ by
$V\cdot u=0$. The remaining binary form vanishes at $(F_1,F_2)$,
so it is divisible by $F_2u_1-F_1u_2$, which is $X$ times the
remaining relation $V^{[q]}\cdot u$ on this chart. This uses
$\gcd(F_1,F_2)=1$ after inverting $X$. Clearing denominators gives
\[
 X^aP=A(V\cdot u)+B(V^{[q]}\cdot u).
\]
At $X=0$ the two linear polynomials $Yu_1+Zu_2$ and
$Y^qu_1+Z^qu_2$ are coprime. Thus if $a>0$, the reductions of
$A,B$ are a common multiple of the pair
$(V^{[q]}\cdot u,-V\cdot u)$ reduced at $X=0$. Subtract that
multiple and cancel $X$. After repetition, comparison of $V$-degrees
excludes the second relation.

For (b) use the substitution $Z=-(u_0X+u_1Y)/u_2$ as in
Lemma~\ref{extract}, now dividing in $Z^{r'}$. Part (c) follows, since
$(V\cdot u)^{r'}$ has degree $r'$ in $u$.
\end{proof}

\subsection{The polynomial which remembers the colours}\label{sec:colours}
For the construction we need only $t<r$, $r\mid c$ and $c+2t<q$,
besides the line congruence. Here the last inequality follows from
$t<p$, $q\ge pr$ and $t+c\le(q+1)/2$. Apply Lemma~\ref{sat} with
$s=t$, $d=c$. For a rational line
$L_a$ of the arrangement the binary polynomial $U(V,a)$ is zero.
On every other rational line it is $R/\phi_a^t$, with rational
roots of multiplicities $rk_v$. It is therefore an $r$th power.
Lemma~\ref{extract} and Lemma~\ref{lem:unique}(c) give a unique $\Gamma$
such that
\begin{equation}\label{NF}
 R=\Gamma^{[r]}(V,F),\qquad \deg_V\Gamma=m,\qquad \deg_u\Gamma=t.
\end{equation}
The coefficients of $\Gamma$ as a polynomial in $u$ have no common
nonconstant factor. Otherwise its $r$th power divides $R$, although
each factor of $R$ has multiplicity at most $t<r$. We call such a
polynomial \emph{primitive}.

\guide{Orders at a rational point.}
For a rational $v$ put $\lambda_v:\ u\cdot v^{[Q]}=0$.
Here $Q=q/r$ undoes the $r$th power on $\F_q$.
Write $\ord_v$ for the least total degree in local coordinates
centred at $v$. Then
\begin{equation}\label{local}
 \min\ord_v(\text{coefficients of }\Gamma|_{\lambda_v})=k_v .
\end{equation}
To see this take $v=(0,0,1)$ and $Z=1$. Below degree $q$ we
can replace $F$ by $(Y,-X,0)$. A term with auxiliary monomial
$u_0^i u_1^{t-i}$ then has exponent residues $(t-i,i)$ modulo $r$.
These are different for different $i$. Thus a least order $b$
among the binary coefficients gives order $t+rb$ in $R$ whenever
this is below $q$. As $\ord_v R=t+rk_v<q$, this proves the formula.
The change of coordinates is legitimate since
$(MV)\times(MV^{[q]})=\det(M)M^{-\mathsf T}F$ for rational $M$,
with the $Q$th power on the auxiliary coordinates before coefficient
powering.

\guide{Proof of Proposition~\ref{prop:unique}.}
In any proposed splitting every summand is minimal, since a $t$-secant
of $B$ meets each summand once, and it has size
$q+1+c_i$ with $c_i\ge0$, by an exterior pencil. We have
$\sum_i c_i=c$, so each is small and has line sizes $1\bmod p$
by \cite{FSSW}. Apply the construction above at power $p$ to
each summand. It gives a primitive linear polynomial in $u$,
also for a line. Here $c_i+2<q$ since $t\ge2$ and $t+c\le(q+1)/2$.
The product of these linear polynomials is uniquely determined
up to a scalar by Lemma~\ref{lem:unique}(c), since $c<q$ and $t<p$.
Unique factorization and substitution now give precisely the same
multiset of summands for every splitting. The argument uses only $t<p$ and the size and minimality assumptions.

\guide{Factoring and splitting.}
Factor $\Gamma$ in $u$ over the field $k(\PP^2)$ of rational functions
in $V$, where we may set $Z=1$. By Gauss's lemma we obtain primitive
bihomogeneous factors.

\begin{lemma}\label{lem:reduce}
Let $\Gamma=\Gamma_1\Gamma_2$ with $\Gamma_i$ of bidegree $(m_i,j_i)$
and $j_i>0$. Then $\Gamma_i^{[r]}(V,F)$ is, up to a constant, the R\'edei
polynomial of a minimal weighted $j_i$-fold blocking set $B_i$, with
$w=w_1+w_2$. Its excess is $rm_i\le c$, all its line weights are
congruent to $j_i$ modulo $r$, and it is an ordinary minimal blocking set
if $j_i=1$. For $j_i\ge2$ it satisfies the hypotheses of
Theorem~\ref{main} with $j_i$ in place of $t$.
\end{lemma}
\begin{proof}
The polynomial $\Gamma_i^{[r]}(V,F)$ divides $R$ and has degree
$j_i(q+1)+rm_i$, so it is a product of R\'edei factors. At each rational
point its order is at least $j_i$ and congruent to $j_i$ modulo $r$, by
the residue calculation for \eqref{local}, since even the order of $R$
is below $q$. A $t$-secant of $B$ meets the two parts in at least $j_1$
and $j_2$ points, hence in exactly these numbers, so both parts are
minimal. The size bound follows from $j_i+rm_i\le t+c$. Finally
minimality gives point weights at most $j_i$. If $j_i\ge2$, then
$t\ge3$ and $p^{e(B_i)}\ge r\ge3t+1$.
\end{proof}

By induction, a counterexample of smallest fold therefore has an
\emph{irreducible} $\Gamma$ of degree $t\ge2$ in $u$ over
$k(\PP^2)$. We call such a $\Gamma$ an irreducible obstruction
and assume for a contradiction that one exists. Its factors over an algebraic closure are distinct
since $t<p$. Indeed some auxiliary partial derivative is nonzero
and coprime to $\Gamma$, and coprimality persists on extending the field.
Also, its coefficient ratios cannot all be $p$th powers in $k(\PP^2)$.
If they were, the exponents of any irreducible polynomial in the
nonzero coefficients would all agree modulo $p$, and their minimum
is zero by primitivity. Hence the coefficients themselves would be $p$th powers.
Then \eqref{local} would give $p\mid k_v$ for every $v$, contrary
to the choice of $r$.

\subsection{Restriction to an arrangement line}
Let $L=L_a$ have weight $w=w_a$, and put $\bar a=a^{[Q]}$.
Normalize $L$ to $X=0$, using the $Q$th power on the auxiliary
coordinates as in \eqref{local}, so $\bar a=(1,0,0)$. Expand
$\Gamma(0,Y,Z;1,u_1,u_2)$ into its homogeneous parts $G_j$ of
degree $j$ in the last two variables. To find the coefficients of
$X^0,\ldots,X^w$ in $R$, we may put $X=0$ in the coefficients of
$\Gamma$ since they will be raised to the $r$th power. In $F$
retain just $(\phi,-XZ^q,XY^q)$, where $\phi=YZ^q-ZY^q$.
Thus for $0\le j\le w$,
\[
 [X^j]R=\phi^{t-j} G_j(Y,Z;-Z^Q,Y^Q)^r .
\]
As $m<Q$, the exponents of $Y$ from different auxiliary monomials
lie in disjoint intervals of length $m+1$. The first nonzero
$G_j$ is therefore $G_w$. Removing the $w$ copies of $L$, we find
that $(R/X^w)|_L$ has only rational zeros, of orders $t+rk_v-w$.
Writing $\Div$ for the list of zeros with their orders, we obtain
\begin{equation}\label{eq:line}
 f_L=G_w(Y,Z;-Z^Q,Y^Q)\ne0,\qquad
 \Div(f_L)=\sum_{v\in L(k)}k_v[v],\qquad \deg f_L=wQ+m .
\end{equation}
For a simple line this is the familiar lacunary binary form
$Y^Q A+Z^Q B$ with $A,B$ of degree $m$. In particular
$\sum_{v\in L(k)} k_v=wQ+m$, also obtained by counting the lines
of the original pencil through $a$. The extra information here is
the polynomial which has exactly those zeros.

\subsection{Notation for the splitting proof}
We collect the notation for Theorem~\ref{main}. In the proof of the
size gap the restrictions on $c,m$ will be stated separately.
\begin{center}\small
\renewcommand{\arraystretch}{1.12}
\begin{tabularx}{\linewidth}{@{}lX@{}}
\toprule
Symbol & Meaning\\
\midrule
$q=p^h$, $k=\F_q$ & the field, $p$ prime\\
$t$ & the fold, $2\le t<p$\\
$w_a$, $n_\ell$ & weight of the point $a$, weight of the line $\ell$\\
$c$ & the excess, $|B|=t(q+1)+c$, $0<c<q/2$\\
$e$, $r=p^e$ & $e$ is maximal with $e\le h$ and all $n_\ell\equiv t\pmod r$\\
$Q=q/r$, $m=c/r$ & so that $Q\ge p$ and $0<m<Q/2$\\
$S_2$ & $\sum_a w_a(w_a-1)$\\
$v$, $k_v$ & the dual point of a line, with $n_v=t+rk_v$ and $0\le k_v\le m$\\
$L_a$, $\bar a$ & the arrangement line $a\cdot V=0$ of a support point $a$, and $\bar a=a^{[Q]}$\\
$F$, $R$ & $F=V\times V^{[q]}$, and the R\'edei polynomial $R=\prod_a(a\cdot V)^{w_a}$\\
$\Gamma$ & the polynomial of bidegree $(m,t)$ with $R=\Gamma^{[r]}(V,F)$\\
$\lambda_v$ & the line $u\cdot v^{[Q]}=0$ of the auxiliary plane\\
$f_L$ & the binary form \eqref{eq:line} of an arrangement line, of degree $wQ+m$\\
\bottomrule
\end{tabularx}
\end{center}

\section[Discriminant and Hessian]{Two tests for the auxiliary polynomial}\label{tests}
We ask two questions. How many times can a point be repeated in $B$?
And if we regard $V$ as a triple of indeterminates, can the curve
$\Gamma(V,u)=0$ in the $u$-plane have a nonlinear component?
For the first question we use a binary discriminant. For the second
we use the Hessian of a ternary form. Both tests turn multiplicities
of points into divisibility by their R\'edei factors.

\subsection{The contribution of multiple points}
\begin{lemma}\label{lem:discriminant}
If $\Gamma$ is irreducible over $k(\PP^2)$, then
\[
 S_2\le(t-1)(t+2c).
\]
\end{lemma}
\begin{proof}
Cut $\Gamma^{[r]}(V,u)$ by the line $W\cdot u=0$ in the
auxiliary plane. Parametrize the line and take the discriminant of
the resulting binary form. Recall that for a monic polynomial this
is the product of the squared differences of its roots. We first keep
$W$ independent of $V$ and then set $W=V$. As a function of $V,W$ its
bidegree is $(2(t-1)c,t(t-1))$. Indeed, a choice of two column
vectors spanning the line changes the discriminant by the determinant
of the basis change to the power $t(t-1)$. Normalizing the cross
product of the columns to $W$ gives a well-defined homogeneous
function. On $W_i\ne0$ its only possible denominator is a power of
$W_i$. Using two different indices removes all denominators.
The degree in the coefficients is $2(t-1)$.
Here and below a general choice means one outside the zeros of
finitely many specified nonzero polynomials, over an algebraic closure.

To prove nonvanishing at $W=V$, put $b=r/p$ and
$\Omega=\Gamma^{[b]}$, so $\Omega^{[p]}=\Gamma^{[r]}$.
The form $\Gamma$ remains irreducible over $k(V)$ since the
extra scaling coordinate is a free indeterminate. So does
$\Omega$. Indeed $\Omega(V,u^{[b]})=\Gamma(V,u)^b$, so a factor
of $\Omega$ of auxiliary degree $j$ would give a divisor of
$\Gamma^b$ of degree $bj$. Thus $t\mid bj$, forcing $t\mid j$.

Suppose the binary form factors in degrees $j,t-j>0$. Eliminate
$u_2$ using $Z\ne0$. By Gauss's lemma, clearing powers of $Z$ gives
\[
 Z^a\Omega^{[p]}(V,u)=A(V,u)B(V,u)\qquad\text{on }V\cdot u=0 .
\]
Here $A,B$ are polynomial and bihomogeneous by comparison of
highest and lowest degrees. If $a>0$, set $Z=0$. The irreducible
$Xu_0+Yu_1$ divides one specialized factor. Subtract the corresponding
multiple of $V\cdot u$ from that factor and cancel $Z$. Repeat
until $a=0$.

Substitution of $F$ now factors $R$. The two parts have orders at
least $j,t-j$ at every rational point, with equality on $t$-secants.
Thus they are minimal blocking sets of these folds. Their excesses are
the source degrees and add to $c$. By Lemma~\ref{lem:fssw} each
part has line weights congruent to its fold modulo $p$. As
$c+2t<q$, both have normal forms at power $p$ by
Section~\ref{normal}. Multiplying them and using uniqueness in
\eqref{NF} would factor $\Omega$. Hence the binary form is
irreducible, and separable since $t<p$. This gives a nonzero discriminant of degree $(t-1)(t+2c)$.

We now count the contribution from $L:X=0$ of weight $w$.
Treat $Y,Z$ as indeterminates, and on $V\cdot u=0$ put
$u=(1,-Zs-X/Y,Ys)$. At $X=0$, $s=0$ is a root of order exactly $w$.
Indeed $G_w^{[r]}(Y,Z;-Z,Y)\ne0$ by distinct exponent residues
modulo $r$. For $j<w$ the coefficient of $s^j$ is divisible by
$X^{w-j}$. This follows by expanding the terms of degree at least
$w$ at $\bar a$, as the coefficients themselves first change in
degree $r$ in $X$.

A power series is a \emph{unit} if its constant term is nonzero.
Move infinity off the roots by a parameter change fixing zero,
if necessary, and divide by the leading coefficient, a unit at
$X=0$. Separate the factor $s^w$ from the other roots by lifting
the two coprime factors modulo $X$ to power series in $X$.
At each step the corrections $A,B$ to factors $f,g$ satisfy
$Ag+Bf=E$, where $E$ is the known error at the next power of $X$.
Division modulo $f$ and $g$ gives the unique corrections of degrees
less than those of $f,g$. This is Hensel's lemma in the form we need.

The lifted monic factor $f$ of degree $w$ still has its $s^j$
coefficient divisible by $X^{w-j}$, since the complementary factor
is a unit at $(X,s)=(0,0)$. Thus $X^{-w}f(Xs)$ has integral
coefficients, meaning that no negative powers of $X$ occur. Rescaling the roots shows that the discriminant of
$f$ is divisible by $X^{w(w-1)}$. So is the full discriminant, by
the product formula for discriminants. Sum these contributions over
the distinct lines and compare with its degree $(t-1)(t+2c)$.
\end{proof}

Set $x=c/q$ and put $A_0=r-2t+1/2$. In the following estimate assume
$A_0>0$, thus excluding $t=2,r=3$ from this estimate alone. By
\eqref{Phi} and Lemma~\ref{lem:discriminant},
\[
 0\le\Phi_w\le c^2-((r-2t+1)q+r)c+tq(q-r).
\]
Using $c<q/2$ gives
\begin{equation}\label{eq:a-upper}
 x<\frac{t(1-r/q)}{A_0}.
\end{equation}
If $e\ge2$ then $A_0\ge t^2+3/2$, so $x<1/3$ for $t\ge3$. The next
lemma needs $3c<q$, so for $t\ge3$ it applies whenever $e\ge2$, and
Section~\ref{sec:large-dual} treats the remaining case $e=1$, $3c\ge q$.
For $t=2$ the next lemma needs no bound on $x$.

There is always a point of weight one. Otherwise
$|B|\le S_2\le(t-1)(t+2c)\le(t-1)(q+1-t)<tq$.

\subsection{When the Hessian forces lines}
The next conclusion is a factorization over an algebraic closure.
It is an intermediate step, since a line over that field need not
have an equation over $k(\PP^2)$.

Put $H=\det(\Gamma_{u_i u_j})$, of bidegree $(3m,3t-6)$.
It has the following two properties.
\begin{enumerate}
\item[(P1)] Every constant linear factor of $\Gamma$ divides $H$, even
after truncating the coefficients in local source coordinates. Indeed
for the factor $u_2$ the upper left $2\times2$ block of the Hessian
matrix vanishes on $u_2=0$. Here truncating means discarding, in every
coefficient, the terms of order at least a given bound. Each term of
$H$ is a product of three second derivatives of $\Gamma$, so $H$ formed
from the truncated $\Gamma$ agrees with $H$ up to terms of at least
that order.
\item[(P2)] At a point of multiplicity $w\ge2$ of the auxiliary curve,
$H$ has order at least $3w-4\ge w$. Use the radial vector and two affine
coordinate vectors as a basis. Euler's identities give orders at least
$w,w-1,w-2$ for the radial entry, its neighbours and the remaining
block, respectively. Every determinant term has order at least $3w-4$.
\end{enumerate}
We state the consequences for any form with these two properties,
since Section~\ref{sec:large-dual} will use them with the two sets of
variables interchanged.

By the field of $L_a$ we mean the field $k(L_a)$ of rational
functions in one coordinate on the line.

\begin{lemma}\label{lem:transfer}
Let $H$ be a form of source degree $3m$ with properties \textup{(P1)}
and \textup{(P2)}.
\begin{enumerate}
\item[(a)] On every arrangement line $L_a$, the form $H$ has auxiliary
order at least $w_a$ at $\bar a$ over the field of $L_a$. In particular
$H(V,\bar a)$ vanishes identically on $L_a$.
\item[(b)] Suppose moreover that $H$ has auxiliary degree $t+s_H$, where
\[
  s_H\ge0,\qquad 3c<q,\qquad 2c+2s_H<q .
\]
Then for some polynomial $B$ and some $\Lambda$ of bidegree $(2m,s_H)$,
\begin{equation}\label{eq:transfer}
 H=\Gamma\Lambda+(V\cdot u^{[r]})B .
\end{equation}
If $t+s_H<r$, then $B=0$, that is, $\Gamma$ divides $H$.
\end{enumerate}
\end{lemma}
\begin{proof}
(a) At $v$, discard terms of order at least $k_v$. Then $\lambda_v$
divides $\Gamma$ by \eqref{local}, hence also $H$ by (P1). For
$v\in L_a(k)$ we have $\bar a\in\lambda_v$. Thus $H(V,\bar a)$
restricted to $L_a$ has zeros at the rational points of $L_a$ totalling
at least $w_aQ+m$ by \eqref{eq:line}. This exceeds its degree $3m$, so
it vanishes identically. For $w_a=1$ this is the assertion. For
$w_a\ge2$ the curve $\Gamma=0$ has multiplicity $w_a$ at $\bar a$
over the field of $L_a$ by \eqref{eq:line}, and (P2) applies.

(b) Expanding normally to each $L_a$ as in \eqref{eq:line}, part (a) gives
\[
 H^{[r]}(V,F)=RT_H,\qquad \deg T_H=s_H(q+1)+2c.
\]
If the numerator is zero, take $T_H=U=0$. Otherwise, at $v$ its
order is at least $t+s_H+rk_v$ by the truncated calculation. A term using the third local coordinate of $F$ gains
at least $q-1\ge rk_v$ in order. Thus $T_H$ has order at least $s_H$
at every rational point. By Lemma~\ref{sat}, $T_H=U(V,F)$.

By Lemma~\ref{lem:unique}(a), since $3c<q$,
\[
 H^{[r]}(V,u)=\Gamma^{[r]}(V,u)\,U(V,u)\qquad\text{on }V\cdot u=0 .
\]
Set $Z=-(u_0X+u_1Y)/u_2$ with $u$ indeterminate. The factor
$\Gamma^{[r]}$ remains nonzero, for otherwise it would vanish at
$u=F$ as well. Both $H^{[r]}$ and $\Gamma^{[r]}$ involve only
$X^r,Y^r$. Grouping the monomials of $U$ by their exponent residues
modulo $r$ shows that the same holds for $U$. Clearing denominators
as in Lemma~\ref{extract} gives $T_H=\Lambda^{[r]}(V,F)$ with
$\Lambda$ of bidegree $(2m,s_H)$.

Lemma~\ref{lem:unique}(b) now gives
$(V\cdot u)^r\mid (H-\Gamma\Lambda)^{[r]}$.
Both polynomials involve only $r$th powers of the $V_i$, hence so
does the quotient. Undoing the coefficient powers gives
\eqref{eq:transfer}. If $t+s_H<r$, the auxiliary degrees force $B=0$.
\end{proof}

\begin{lemma}\label{lem:geo}
Suppose $t=2$ or $3c<q$.
Over an algebraic closure of $k(\PP^2)$, the form $\Gamma$ is a
product of $t$ distinct linear forms in $u$.
\end{lemma}
\begin{proof}
For $t=2$ the Hessian is independent of $u$. By
Lemma~\ref{lem:transfer}(a) it vanishes on all arrangement lines.
This forces it to be zero, since there are at least $|B|/t>q>3m$ such
lines. A singular conic that is reduced (has no repeated component)
consists of two lines.

For $t\ge3$ we have $s_H=2t-6$. Then $t+s_H<r$ and $2c+2s_H<q$, since
$q/3\ge(t+1)(3t+1)/3>4t-12$. Thus $\Gamma\mid H$ by
Lemma~\ref{lem:transfer}(b).

\guide{Why does this imply splitting into lines?}
At a smooth point on just one component, take local affine coordinates
with tangent $y=0$. Write the beginning of the equation as $ay+bx^2$
up to terms involving $xy,y^2$ or of higher degree. Euler's identity
gives Hessian value $-2(t-1)^2a^2b$ in these coordinates.
Thus $b=0$ at every such point. On a nonlinear component choose axes
so the curve can locally be written $y=y(x)$ at a general point.
A nonconstant map of curves is separable if its derivative is nonzero at a
general point. The projection to $x$ is separable since the degree
is at most $t<p$.
Then $y''=0$ identically, by the calculation just made.
In the formal power series for $y$ at such a point a term of degree
$j$ survives this test only if $j(j-1)=0$ in $k$. After the constant
and linear terms, the next possible degree is $p$. This gives tangent
contact at least $p$, impossible for a nonlinear component of degree
at most $t<p$ by B\'ezout. Hence all components are lines, and they
are distinct.
\end{proof}

\subsection{A common point of all components}
Twice below, all components of $\Gamma(V,u)=0$ pass through one moving
point $a(V)$ of the $u$-plane. This is very restrictive.
We call a polynomial vector \emph{primitive} if its entries have
no common nonconstant factor.

\begin{lemma}\label{lem:cone}
Let $a(V)$ be a primitive vector of homogeneous polynomials of degree
$\delta$ such that $\Gamma(V,u+\lambda a(V))=\Gamma(V,u)$ for an
indeterminate $\lambda$. Put $J_0=a^{[r]}\cdot V$.
\begin{enumerate}
\item[(a)] $J_0$ is a nonzero squarefree polynomial of degree $r\delta+1$.
\item[(b)] Every arrangement line $L$ dividing $J_0$ has weight $t$.
If $L$ is normalized to $X=0$ as in Section~\ref{normal}, then
$a_1=a_2=0$ on $L$.
\item[(c)] $tq+c(q+1)\le rm^2+(tq+c)(r\delta+1)$.
\end{enumerate}
\end{lemma}
\begin{proof}
The terms of $J_0=\sum_ia_i^rV_i$ have distinct exponent residues
modulo $r$, so $J_0\ne0$. Its partial derivatives are the $a_i^r$. If an irreducible $g$ occurred twice in $J_0$, it would divide
all three partials, hence every $a_i$, contrary to primitivity.

Under a rational change of coordinates $u$ and $a$ transform by the
same matrix and $J_0$ is unchanged, since that matrix is the inverse
transpose of the $Q$th power of the change in $V$. For (b) we may
therefore take the line $X=0$. On it
$Ya_1^r+Za_2^r=0$, and the two terms have different exponent residues,
so $a_1=a_2=0$ there. By primitivity $a_0\ne0$ on the line. Thus
$\Gamma(0,Y,Z;u)$ does not depend on $u_0$, that is, $G_j=0$ for $j<t$
in the notation of \eqref{eq:line}. So the weight is $t$.

For (c), let $v$ be rational with $J_0(v)\ne0$. At rational vectors
$J_0$ agrees with $(a\cdot V^{[Q]})^r$, so $a(v)\cdot v^{[Q]}\ne0$. Put
$\lambda=-(u\cdot v^{[Q]})/(a(V)\cdot v^{[Q]})$. Then $u+\lambda a(V)$
lies on $\lambda_v$, and the denominator is a unit at $v$. By
\eqref{local} every coefficient of $\Gamma$ as a polynomial in $u$ has
order at least $k_v$ at $v$. Two general linear combinations over $\bar k$ of these
coefficients have no common component, by primitivity, so B\'ezout
gives $\sum_{v\notin J_0}k_v\le\sum_{v\notin J_0}k_v^2\le m^2$.

On an arrangement line $L$ dividing $J_0$, \eqref{eq:line} gives
$r\sum_{v\in L(k)}k_v=wq+c\le tq+c$. Intersect the rest of $J_0$ with
the arrangement, that is, with $R$. A rational point $v$ on it
contributes at least $t+rk_v$ to this intersection. As $rk_v\le c$,
\[
 rk_v\le\frac{c}{t+c}(t+rk_v),\qquad
 \frac{c}{t+c}\bigl(t(q+1)+c\bigr)\le tq+c .
\]
Hence $\sum rk_v$ over the rational points of $J_0$ is at most
$(tq+c)(r\delta+1)$. Adding the points off $J_0$ and using \eqref{M1}
gives (c).
\end{proof}

\section[Double blocking sets]{Double blocking sets in odd characteristic}\label{sec:ternary}
For $t=2$ the conic splits over an extension. We shall see that
if choosing one line requires a square root, every simple arrangement
line meets the curve defined by its squarefree part only in singular
points. There are too many such incidences.

\subsection{The curve on which the two lines come together}
Let $d$ be the number of double points, $S_1=2q+2+c-2d$
the number of simple points, and $x=c/q$.
Write $\Gamma=u^{\mathsf T}G u$ with $G$ symmetric of rank two.
Let $a$ be a primitive polynomial vector in the kernel of $G$.
Then $\operatorname{adj}G=haa^{\mathsf T}$ with $h$ a homogeneous
polynomial of degree $2(m-\delta)$, where $\delta=\deg a$,
by primitivity. Let $J$ be the product of the irreducible factors of
$h$ over $k$ that occur with odd multiplicity, and write $D=\deg J$.
As $k$ is perfect, $J$ is squarefree also over $\bar k$. Put $\theta=V^{[Q]}\cdot a$. We claim $D>0$.
In fact a rank-two ternary quadratic form splits over $k(\PP^2)$
exactly when the negative of a nonzero principal minor of order two
is a square. To see it, take the kernel as the third coordinate
direction and use the binary quadratic formula on a complementary
coordinate plane. Thus the relevant square class is $-h$.

Choose a simple arrangement line, which exists by
the estimate after Lemma~\ref{lem:discriminant}, and take it to be $X=0$. There
$G_{00}=0$ and at least one of $G_{01},G_{02}$ is nonzero by
\eqref{eq:line}. The principal minors give
$G_{01}^2=-ha_2^2$, $G_{02}^2=-ha_1^2$ on the line. In particular
$-h$ restricts to a nonzero square in $k(Y,Z)$. If $D=0$, every
irreducible factor of $-h$ over $k$ has even multiplicity, so $-h$
is a constant times a square over $k$. The restriction shows the constant
is a square too. This contradicts irreducibility. Hence $J$ is a
genuine curve, of degree $D>0$.

\paragraph{Bounds for the two degrees.}
Since $Ga=0$ we have $\Gamma(V,u+\lambda a)=\Gamma(V,u)$. Put
$J_0=a^{[r]}\cdot V$, which agrees with $\theta^r$ at rational vectors.
Lemma~\ref{lem:cone}(c) with $t=2$ gives
\[
 2q+c(q+1)\le rm^2+(2q+c)(r\delta+1),\qquad
 \frac{\delta}{m}\ge\frac{1-x/r}{2+x}.
\]

The displayed bound gives $\delta\ge1$, and $0<D\le 2(m-\delta)$ gives $\delta\le m-1$.
Hence $c=rm\ge6$. For $r\ge5$ we have $\delta/m\ge9/25$, so
$D\le32c/125$. Our next aim is to show that $D>2c/7$.

\subsection{Counting incidences with the simple lines}
For a curve $C$ and a line $L$ through $v$, write $I_v(C,L)$ for
the order of the zero at $v$ after restricting the equation to $L$.
It is at least the multiplicity of $C$ at $v$, with equality unless
the lowest homogeneous part vanishes in the direction of $L$.

For a simple arrangement line $L:X=0$, one has $G_{00}|_L=0$.
Writing $b=G_{01}|_L$ and $b'=G_{02}|_L$, the two vectors
$(b,b')$ and $(a_2,-a_1)|_L$ are proportional. In fact
$-b^2=ha_2^2$ and $-(b')^2=ha_1^2$ there.
By \eqref{eq:line}, $b,b'$ are not both identically zero.
Consequently $L$ divides neither $h$ nor $\theta$, and
$f_L^2$ is a nonzero constant times $(h\theta^2)|_L$.
In particular all intersections on $L$ with $h$ or $\theta$ are rational,
and
\[
 2k_v=I_v(h,L)+2I_v(\theta,L).
\]
Write $\mu'_v,\tau_v$ for the multiplicities of $h,\theta$ at $v$.
In coordinates $v=(0,0,1)$, $\tau_v\le k_v\le m<Q$ gives
$\ord_v a_2=\tau_v$. Equation~\eqref{local} implies
\[
 2k_v\le \ord_v(G_{00}G_{11}-G_{01}^2)
 =\mu'_v+2\tau_v\le2k_v.
\]
Thus $L$ is transverse to each component, in the sense that the
intersection order equals its multiplicity at $v$. Moreover
$\mu'_v$ is even. The same transversality and parity hold for $J$.
Indeed removing squares subtracts even multiplicities, and the
equality of orders for a product holds separately for each factor.

Let $\mathcal V$ consist of the intersections of $J$ with simple
arrangement lines. Set $\mu_v=\operatorname{mult}_vJ$ and let $n_s(v)$
count the simple lines through $v$. Then $k_v\ge1$ and $\mu_v\ge2$
on $\mathcal V$. By B\'ezout, first with the simple lines and then
with a general polar,
\[
 S_1D=\sum_{\mathcal V} n_s(v)\mu_v,\quad
 \sum_{\mathcal V}\mu_v\le D(D-1),\quad
 \sum_{\mathcal V}\mu_v^2\le 2D(D-1).
\]
Here a general polar means a general linear combination of the
three partial derivatives. It has degree $D-1$ and multiplicity at
least $\mu_v-1$ at $v$, and shares no component with the squarefree
$J$. Thus $\sum\mu_v(\mu_v-1)\le D(D-1)$, and we used $\mu_v\ge2$.

We may shift $n_s$ by a constant $\lambda$. This lets us use the
known values of $n_s$ at the many points with $k_v=0$.
For $\lambda\ge0$ and $S_1>\lambda D$, Cauchy--Schwarz gives
\[
 (S_1-\lambda D)^2<2\sum_{\mathcal V}(n_s(v)-\lambda)^2.
\]
Indeed $\sum_{\mathcal V}(n_s-\lambda)\mu_v\ge D(S_1-\lambda D)$.

\subsection{A lower bound for the degree of the squarefree part}
Doubled lines affect the count in two ways. Their number is bounded
in terms of the degree left over after removing $J$ from $h$. Each
also contains many points with no excess, which we can leave out of
the second moment. We first prove both estimates.
\paragraph{Counting on a doubled line.}
At a rational point $v$ write $k=k_v$, let $i$ count the doubled
lines through $v$, and put $n=n_s(v)=2+rk-2i$. As before, let
$\mu=\operatorname{mult}_vJ$ on $\mathcal V$ and put $\mu=0$
elsewhere. For $k>0$ put $W_v=2i$ if $i\ge2$ or $\mu>0$, and $W_v=i$
otherwise. Put $W_v=0$ at $k=0$. We claim
\begin{equation}\label{eq:three-double}
 \sum_v W_v\le d(c+2).
\end{equation}
On a doubled line $L:X=0$ use the binary form
\[
 P_L=G_{11}^r Z^2-2G_{12}^r YZ+G_{22}^rY^2 .
\]
It has degree $c+2$, is nonzero by distinct exponent residues
and \eqref{eq:line}, and has value $f_L^r$ at rational vectors.
Thus every point with $k>0$ is a zero. If $\mu>0$, then $h(v)=0$
and $G(v)$ has rank at most one. If $i\ge2$, two doubled lines
give two independent kernel vectors by \eqref{eq:line}, again
giving rank at most one. In either case freezing the coefficients
at $v$ gives zero or a scalar times a square. The powered coefficients
have zero derivative. Thus both derivatives
of $P_L$ vanish there, proving \eqref{eq:three-double}.

Now suppose $L\nmid J_0$. Then $L\nmid\theta$, since
$Y^Qa_1+Z^Qa_2$ cannot vanish identically on $L$ unless
$a_1=a_2=0$ there, by $\delta<Q$. At \emph{every} rational point
we have
\[
                 2k_v\le 2\ord_v\theta+\ord_v h .
\]
Indeed, at $v=(0,0,1)$ either $\ord_v\theta\ge Q>k_v$ or
$\ord_v\theta=\ord_v a_2$ and we use the principal minor as in
the transversality argument. Let $\nu$ be the exponent of $L$ in $h$
and $N_L$ the number of points of $L$ with $k_v>0$. Sum just over
these points, restricting $\theta$ and $h/X^\nu$ to $L$. By \eqref{eq:line},
\[
 2(2Q+m)\le 2(Q+\delta)+2(m-\delta)-\nu+\nu N_L .
\]
Thus $2Q\le \nu(N_L-1)$, in particular $\nu\ge1$. If $r=3$,
then $N_L\le c+2$ by $P_L$ and $2Q>c+1$, so $\nu\ge2$.
For $r\ge5$ every doubled line divides $J_0h$, giving
$d\le r\delta+1+2(m-\delta)\le c+1-3D/2$. For $r=3$ write
$h=Jh_1^2$ up to a constant. Every doubled line divides $J_0h_1$,
giving $d\le3\delta+1+m-\delta-D/2$. Since $m-\delta\ge D/2$
we have in both cases
\begin{equation}\label{eq:three-degree}
                    d\le c+1-3D/2\le c .
\end{equation}

\paragraph{Removing the points of zero excess.}
Put $N=q^2+q+1$ and $N_+=(2q+c(q+1))/3$. By \eqref{M1} at least
$N-N_+$ points have $k_v=0$. There $n_s=2$, except on doubled
lines where $n_s=0$. Each doubled line supplies at least $q-c-1$
such points by $P_L$, and these sets are disjoint since $n_v=2$.
Using $\sum n_s=S_1(q+1)$ and $\sum n_s^2=S_1(q+S_1)$, we obtain
for $\lambda\ge 2$ and $S_1>\lambda D$
\begin{align*}
 P_\lambda&:=(S_1-\lambda D)^2-2\bigl[S_1(q+S_1)
 -2\lambda S_1(q+1)+\lambda^2N\\
 &\hspace{35mm}-(\lambda-2)^2(N-N_+)
       -4(\lambda-1)d(q-c-1)\bigr]<0 .
\end{align*}
Indeed the bracket bounds $\sum_{\mathcal V}(n_s-\lambda)^2$
from above. We subtracted $(\lambda-2)^2$ at each omitted point
of zero excess and an extra $\lambda^2-(\lambda-2)^2$ on the doubled lines.

Take $\lambda=3$. Here $S_1>3c$ and $D\le 2c/3$.
If $D\le2c/7$, then $P_3$ increases with $q$, with slope
$4d+16c/3-12D+56/3$. At $q=2c$ it is concave in $d$, with
quadratic coefficient $-4$. At the endpoints $0,c+1-3D/2$
from \eqref{eq:three-degree} its values are respectively
\begin{align*}
 &9D^2-30cD+29c^2/3+134c/3-12D+4,\\
 &5c^2/3-18D^2+2c/3+60D-32 .
\end{align*}
The first decreases in $D$ on $1\le D\le2c/7$, and the second is concave
in $D$. At $D=2c/7$ they equal $269c^2/147+866c/21+4$ and
$29c^2/147+374c/21-32$, and at $D=1$ the second equals
$5c^2/3+2c/3+10$. All three are positive since $c\ge6$. Hence $D>2c/7$.
This excludes every $r\ge5$ since $32/125<2/7$.

\subsection{The remaining ternary case}
Now $r=3$ and $c=3m$. Measure sizes in units of $c$, writing
\[
             w=q/c>2,\qquad z=D/c,\qquad \rho=d/c .
\]
The bound on $\delta/m$ in the first subsection and \eqref{eq:three-degree}
give
\[
  \frac27<z\le\frac{6w+8}{18w+9}\le\frac49,\qquad
  0\le \rho\le1-3z/2+1/c<3/4 ,
\]
where $c\ge6$. We shall use one more shift to bound $w$ from above,
then count incidences with $J$ directly.

As $S_1>4D$, we have $P_4<0$. Expanding gives
\[
 P_4=c^2 A+c(68w/3-48\rho-16z+28/3)+4 ,
\]
where
\[
 A=-4\rho^2+(4w+16z-20)\rho+(22/3-16z)w+16z^2-8z-1 .
\]
The coefficient of $c$ is positive by the displayed bounds, so $A<0$.

To use concavity in $w$ in the last count we want a linear upper
bound. The following choice keeps both endpoint checks quadratic.
\[
                    w<U:=11/6+2z+5\rho/2 .
\]
For $z\ge8/19$ the bound on $z$ gives $w\le8/3<U$.
For $z\le8/19$, $A$ increases with $w$. Substituting $U$ for $w$
gives a function of $z$ with derivative $-16\rho-32z-68/3<0$, and
with value $6\rho^2-61\rho/57+208/3249>0$ at $z=8/19$. This proves
the bound.

\paragraph{Counting the incidences directly.}
The two shifted counts lose information when doubled lines meet.
We can retain it by writing $n=2+3(k-i)+i$. The useful feature
of the integer $j=k-i$, of either sign, is $j(j-1)\ge0$.
We claim
\[
 \mu n\le \frac{15}2\mu(\mu-1)+\frac76(k^2-k-2ki)
             +\frac73 W_v+\frac{59}{48}i(i-1).
\]
For $k=0$ both sides vanish. Otherwise put
$I=1_{\{i\ge2\ {\rm or}\ \mu>0\}}$. The last three terms become
\[
 \frac76 j(j-1)+\frac73 iI+\frac1{16}i(i-1).
\]
These are nonnegative for integers. When $\mu=2$, subtracting
$\mu n=2(2+3j+i)$ leaves
$(j-3)(7j-22)/6+i/3+i(i-1)/16\ge0$ since $j$ is an integer.
When $\mu\ge4$, completing squares in $j,i$ bounds the surplus
below by $11\mu^2/7+43\mu/6-12049/576>0$.
This covers all cases by the parity of $\mu$.

To sum the mixed terms, count first on each doubled line
by \eqref{eq:line}, then count ordered pairs of doubled lines. This gives
\[
           \sum_v ki=d(2q+c)/3,\qquad
           \sum_v i(i-1)=d(d-1).
\]
Use $S_1D=\sum\mu n$, the polar bound $\sum\mu(\mu-1)\le D(D-1)$,
\eqref{eq:three-double} and \eqref{M1}--\eqref{M2} with $S_2=2d$.
Subtracting the resulting upper bound from $S_1D$ gives
\[
 0\ge c^2 \mathcal E+c\left(-55\rho/16+28w/27+19z/2+7/18\right),
\]
where
\[
 \mathcal E=-\frac{59}{48}\rho^2+\left(\frac{35w}{27}-2z-\frac{14}9\right)\rho
   -\frac7{27}w^2+2wz+\frac7{27}w-\frac{15}2z^2+z-\frac7{54}.
\]
The bracket exceeds $2$, so $\mathcal E<-2/c$. We finish by checking the
two endpoints in $w$, since $\mathcal E$ is concave in $w$.

At $w=2$ the quadratic is jointly concave in $z,\rho$ since
$15\cdot59/24>2^2$. On
$2/7\le z\le4/9$, $0\le \rho\le1-3z/2$, its values at the four
vertices $(z,\rho)=(2/7,0)$, $(4/9,0)$, $(2/7,4/7)$, $(4/9,1/3)$ are
$445/2646$, $5/54$, $29/882$, $7/1296$, respectively. Increasing the
upper bound on $\rho$ by $1/c$ costs at most $2/c$, since
$\mathcal E_\rho\ge-2$ at $w=2$ for $\rho\le3/4$.

At $w=U$ the expression is concave in $z$, with quadratic
coefficient $-245/54$. At $z=2/7$ it is
$169\rho^2/432-19\rho/378+41/972>0$, and at $z=4/9$ all its
coefficients in $\rho$ are positive. Thus $\mathcal E>-2/c$ throughout.
This contradiction proves the double case. For $t=2$ one may
now turn to Section~\ref{conclusion}.

\section[Large excess]{Large excess at exponent one}\label{sec:large-dual}
For the splitting proof it remains to obtain the geometric factorization
when $t\ge3$, $r=p\ge3t+1$ and $1/3\le x=c/q<1/2$. We will find
a common linear factor of $\Gamma$ and its auxiliary Hessian on many
arrangement lines. A resultant then gives the factorization as in
Lemma~\ref{lem:geo}.

The same calculation will also prove the key estimate for the size
gap. For that purpose we allow $x$ to exceed $1/2$ and work without
any irreducibility assumption. Recall that $Q=q/p$ and $m=c/p$ when
$r=p$. Call $L_a$ \emph{good} if $w_a=1$ and the gradient
$\Gamma_V(V,\bar a)$ does not vanish identically on $L_a$.

\begin{lemma}\label{lem:first-line}
Let $2\le t$, $p\ge3t+1$ and let $B$ be a minimal weighted $t$-fold
blocking set of size $t(q+1)+c$ with all line weights $t\bmod p$
and no full line in its support. Suppose
\[
 \frac13\le x=\frac cq=\frac mQ<\frac{t}{t+1}.
\]
\begin{enumerate}
\item[(a)] Every line of weight $t+p$ contains at least $p+1$ distinct
support points. Its dual point lies on at least $p-2t+3$ good lines.
\item[(b)] If $x<1/2$, then on each good line $L$ the polynomial
$\Gamma$ has a linear factor in $u$ over $k(L)$, the field of rational
functions on $L$.
\end{enumerate}
\end{lemma}

We prove the lemma in the next three steps. Throughout the proof use
$r=p$, even if the exponent is larger. An exterior pencil gives
$p\mid c$ and $n_v\le t+c$ for every $v$, since each line has an
exterior point. Thus $Q\ge p$, $m<Q$ and $c+2t<q$ since $c\le q-p$.
These are the bounds needed for \eqref{NF}, \eqref{local} and
\eqref{eq:line}. In particular $0\le k_v=(n_v-t)/p\le m$.
\subsection{Interchanging the two planes}
The inequality $3c<q$ needed for Lemma~\ref{lem:transfer}(b) fails.
Interchanging the two triples of variables replaces it by $3Qt<q$,
which holds since $p>3t$.

Give the dual points $v$ weights $k_v$. They form an $m$-fold
blocking set of size $m(q+1)+Qt$, whose line corresponding to $a$ has
weight $m+Qw_a$. This follows from \eqref{M1} and the pencil at $a$.
Let $\Gamma^*(u,V)$ be $\Gamma(V,u)$ with the $Q$th root taken of each
scalar coefficient. Then
\[
 R^*(u)=\prod_v(v\cdot u)^{k_v}
 \ \doteq\ \Gamma(F(u),u^{[Q]})=\Gamma^{*[Q]}(u,F(u)),
\]
where $\doteq$ means equality up to a nonzero constant and the
coefficient powering on $\Gamma^*$ is in the source variables $u$.
Indeed at the \emph{generic} point of the line, where $u$ is indeterminate
subject only to $v\cdot u=0$, the vector $F(u)$ is proportional to $v$,
and $u^{[Q]}$ lies on $\lambda_v$.
In a normal expansion the variation of $u^{[Q]}$ starts in order
$Q>k_v$, so \eqref{local} gives divisibility by $(v\cdot u)^{k_v}$.
The substitution cannot give the zero polynomial, by
Lemma~\ref{lem:unique}(c) with the roles of $u$ and $V$ exchanged,
since $Qt<q$ and $m<Q$. Degrees give the equality.

For any choice of rational coordinates $V=(X,Y,Z)$ put
\[
 \mathcal K(\Gamma)=\Gamma_{XX}\Gamma_Y^2
 -2\Gamma_{XY}\Gamma_X\Gamma_Y+\Gamma_{YY}\Gamma_X^2 .
\]
This expression is, up to sign, the numerator in the formula for
the second derivative of $X$ with respect to $Y$ along $\Gamma=0$
when $u$ and $Z$ are fixed. We claim that
\begin{equation}\label{eq:dual-curvature}
 \mathcal K(\Gamma)=A\Gamma+B(V^{[Q]}\cdot u)
 \quad\text{for some polynomials }A,B.
\end{equation}
We apply Lemma~\ref{lem:transfer} to $\Gamma^*$. The parameters change
as follows.
\begin{center}\small
\begin{tabular}{@{}lcc@{}}
\toprule
 & Original & Dual\\\midrule
Source and auxiliary variables & $V$, $u$ & $u$, $V$\\
Fold and excess & $t$, $c$ & $m$, $Qt$\\
Power and complementary power & $p$, $Q$ & $Q$, $p$\\
Point and line weights & $w_a$, $t+pk_v$ & $k_v$, $m+Qw_a$\\
Degree in \eqref{eq:line} & $w_aQ+m$ & $k_vp+t$\\
\bottomrule
\end{tabular}
\end{center}
For clarity, $m$ may exceed $p$. In the dual version of
\eqref{local} the residues are distinct since $m<Q$, and the orders
$m+Qw_a$ are below $q$. The coefficient comparison in \eqref{eq:line}
uses $k_v<Q$ and $t<p$. For $k_v>0$ the degree $k_vp+t$ exceeds
$3t$, as required in the proof of Lemma~\ref{lem:transfer}(a).

The bidegree of $\mathcal K(\Gamma^*)$ is $(3t,3m-4)$, so
$s_H=2m-4\ge0$ since $m\ge Q/3$ and $Q\ge p\ge7$. Part (b) uses
$3Qt<q$ and
\[
 2Qt+2s_H<\left(2t+\frac{4t}{t+1}\right)Q<(3t+1)Q\le q .
\]
In particular it is important that part (b) allows $s_H\ge Q$.

Finally, (P1) and (P2) hold in the fixed coordinates. If
$\Gamma^*=\ell h$ with $\ell$ linear in $V$, then modulo $\ell$
the direction $(\Gamma^*_Y,-\Gamma^*_X,0)$ is $h(\ell_Y,-\ell_X,0)$.
The second derivative of $\ell h$ in the fixed direction
$(\ell_Y,-\ell_X,0)$ is divisible by $\ell$. Thus
$\ell\mid\mathcal K(\Gamma^*)$, also after truncating the coefficients.
At a point of multiplicity $b\ge2$ every term has order at least
$3b-4\ge b$. Lemma~\ref{lem:transfer}(b) now gives
\eqref{eq:dual-curvature} on undoing the change of scalar coefficients.

\subsection{Interpolation on a good line}
Take a good line $L=L_a$ and choose coordinates with $L:X=0$ and
$\bar a=(1,0,0)$. Write
\[
 R_1(Y,Z)=\Gamma_X(0,Y,Z;\bar a),\qquad
 D_L(Y,Z)=\Gamma_{u_1}(0,Y,Z;\bar a),\qquad
 E_L(Y,Z)=-\Gamma_{u_2}(0,Y,Z;\bar a).
\]
Here $R_1\ne0$ has degree $m-1$ and $D_L,E_L$ have degree $m$.
By \eqref{eq:line}, up to sign $f_L=Z^Q D_L+Y^Q E_L$.
Choose the point at infinity on $L$ off the zeros of $f_L$ and
$R_1$, possible since their degrees sum to $Q+2m-1<q+1$.
With $y=Y/Z$ put
\[
 g(y)=\frac{D_L(y,1)+y^Q E_L(y,1)}{R_1(y,1)} .
\]
It has at least $Q+1$ finite zeros, all rational and simple.
Indeed, the numerator has degree $Q+m$ and all its zeros are
rational, of orders $k_v$ by \eqref{eq:line}. At such a point $v$
we have $\bar a\in\lambda_v$, so $\Gamma(V,\bar a)$ has order
at least $k_v$ by \eqref{local}, giving $\ord_v R_1\ge k_v-1$.
Cancelling $R_1$ removes at most $m-1$ zeros with multiplicity.

To see why $g''=0$, put $Z=1$ and retain only the constant and
linear terms in an indeterminate $\epsilon$, so $\epsilon^2=0$.
Set
\[
 V=(-\epsilon g,y,1),\qquad u=(1,\epsilon,-\epsilon y^Q).
\]
Then $V^{[Q]}\cdot u=0$ and $\Gamma(V,u)=0$, since its linear term is
$\epsilon(-gR_1+D_L+y^QE_L)$. Hence $\mathcal K(\Gamma)(V,u)=0$
by \eqref{eq:dual-curvature}. Differentiate the equation for $\Gamma$
twice with respect to $y$. The entries of $u$ have derivative zero
and $\Gamma_X$ has nonzero constant term $R_1$. Thus
\[
 X'=-\Gamma_Y/\Gamma_X,\qquad
 -\epsilon g''=X''=-\mathcal K(\Gamma)(V,u)/\Gamma_X^3=0 .
\]
Comparing coefficients of $\epsilon$ gives $g''=0$.

Since $g$ has a simple zero, $g'\ne0$. Both $g'$ and $g/g'-y$ have
derivative zero, hence are $p$th powers in $k(y)$. Write
\[
 \frac{g}{g'}-y=(A/B)^p,\qquad \gcd(A,B)=1 .
\]
It follows that $g=(A^p+yB^p)h^p$ for a rational function $h$.
The polynomial $A^p+yB^p$ has only simple zeros, since its derivative
is $B^p$. As every finite zero of $g$ is simple, $h$ has no finite
zeros. Thus $h=1/C$ with $C$ a polynomial. At most one copy of each
root of $C$ cancels, so $(p-1)\deg C\le\deg R_1=m-1$.
The pole at infinity has order $Q+1$, so
$\deg(A^p+yB^p)=Q+1+p\deg C$. Since this is $1\bmod p$, the leading
term comes from $yB^p$. Thus
\begin{equation}\label{eq:dual-g}
 g=\frac{A^p+yB^p}{C^p},\qquad
 \max(\deg A,\deg B)\le\frac Qp+\frac{m-1}{p-1}
 <\frac{Q(1+x)}{p-1}.
\end{equation}

At each finite zero $\beta$ of $g$ we have $B(\beta)\ne0$ and
$A(\beta)=-\beta^Q B(\beta)$, by the formula for $g/g'-y$ and
$\beta\in\F_q$. At $v=(0,\beta,1)$, \eqref{local} gives
$u_2+\beta^Q u_1\mid\Gamma(v,u)$. Thus each homogeneous part $G_j$
from Section~\ref{normal} vanishes at $(\beta,1;B(\beta),A(\beta))$.
There are at least $Q+1$ such values of $\beta$, so
\begin{equation}\label{eq:interpolate-good}
 G_j(y,1;B,A)=0
 \qquad\text{whenever}\qquad x+\frac{j(1+x)}{p-1}\le1 .
\end{equation}
Indeed the degree is at most $m+j\max(\deg A,\deg B)$.

For $x<1/2$ the inequality holds for all $j\le t$ since $p-1\ge3t$.
Hence $Bu_2-Au_1$ divides $\Gamma|_L$ over $k(L)$, proving part (b).
In the whole range $x<t/(t+1)$ it holds at least for $j=1$,
since $2t+1\le p-1$. We shall use precisely this first term,
\begin{equation}\label{eq:first-term}
 D_L B=E_L A .
\end{equation}
\subsection{Lines of weight \texorpdfstring{$t+p$}{t+p}}
We first record a root count for use here and in Section~\ref{sec:gap}.
Let $f=A+T^\nu B$, where $\nu$ is a positive power of $p$ and
$A,B$ are linearly independent with $\deg A\le\deg B=d<p$.
The polynomial $Bf'-B'f=BA'-B'A$ is nonzero, since $A/B$ is
nonconstant of degree at most $d<p$. Its degree is at most $2d-2$.
A root of $f$ of multiplicity $b\ge2$ accounts for at least $b-1$
of its zeros, and a simple root common to $A,B$ for at least one.
Thus, over the algebraic closure,
\begin{equation}\label{eq:binomial-count}
 \#\{\text{distinct roots of }f\}\ge\nu-d+2 .
\end{equation}
Discarding repeated roots and common roots removes at most $4d-4$
copies, leaving at least $\nu-3d+4$ simple roots where $B\ne0$.

Now take a dual point $v$ with $k_v=1$. Put $v=(0,0,1)$ and choose a
missing direction as infinity, so that no arrangement line through $v$
has equation $Y=0$. Define
\[
 U(T)=\Gamma_Y(v;1,-T,0),\qquad W(T)=\Gamma_X(v;1,-T,0),\qquad
 \chi(T)=U(T)+T^p W(T).
\]
The lowest homogeneous part of $R(X,Y,1)$ has degree $t+p$ and is
the product of the linear forms through $v$ with their multiplicities,
up to a scalar. Evaluating it at $(T^p,1)$ gives $\chi(T)^p$
by \eqref{NF}, since only the linear terms of the coefficients of
$\Gamma$ at $v$ contribute. Thus $\chi$ has degree $t+p$ and its roots
$\alpha$ correspond to the lines $X-\alpha^pY=0$ through $v$,
with exactly their weights.

We have $\deg W=t$, and $U,W$ are linearly independent since
otherwise $\chi$ would have a root of multiplicity at least $p$.
The count above gives at least $p-3t+4>0$ simple roots $\alpha$
with $W(\alpha)\ne0$. Each gives a good line $L_a$, since
$\bar a=(1,-\alpha,0)$ and $\Gamma_X(v,\bar a)=W(\alpha)$.

Choose one such $L_a$ and return to the coordinates of the preceding
subsection. Then $R_1(v)\ne0$, since $\Gamma(V,\bar a)$ vanishes along
$L_a$ and its gradient at $v$ is nonzero. Thus $v=(0,\beta,1)$ gives
a simple zero of both $D_L+y^QE_L$ and $g$. By \eqref{eq:first-term}
and coprimality, $D_L=C_0A$ and $E_L=C_0B$ for a polynomial $C_0$.
Since $A+y^QB$ already vanishes at $\beta$, simplicity gives
$C_0(\beta)\ne0$.
Hence the linear part $D_L(\beta)u_1-E_L(\beta)u_2$ is a nonzero
multiple of $u_2+\beta^Qu_1$.

Write $\ell_v=u\cdot v^{[Q]}$. We have shown that the binary form
\[
 T_v=\left.(\Gamma(v,u)/\ell_v)\right|_{\ell_v=0}
\]
is nonzero at $\bar a$. At each support point $b$ on the original line
$v$, the expansion in \eqref{eq:line} gives multiplicity at least
$w_b-1$ for $T_v$ at $\bar b$. Its degree is $t-1$, so
$\sum_{b\in v,\,w_b>0}(w_b-1)\le t-1$. This gives at least $p+1$
distinct points, of which at least $p-t+2$ have weight one.
At most $t-1$ of the latter can be common zeros of the linearly independent
polynomials $U,W$ of degrees at most $t$. The rest give good lines,
proving part (a) of Lemma~\ref{lem:first-line}. \hfill$\square$

\subsection{Completing the geometric factorization}
Return to the irreducible obstruction with $t\ge3$ and $1/3\le x<1/2$.
Put $N_1=\#\{v:k_v=1\}$. By \eqref{M1}, \eqref{Phi} and
Lemma~\ref{lem:discriminant},
\[
 \frac{N_1}{Q^2}\ge px-\frac{\Phi_w}{q^2}
 >(2p-2t+1)x-t-x^2\ge(4t+3)x-t-x^2
 \ge (t+3-x)x .
\]
Indeed $k_v\le k_v(k_v-1)$ for $k_v\ge2$, and $3x\ge1$.
Each good line contains at most $Q+m$ such points by \eqref{eq:line}.
Thus the number $M_g$ of good lines satisfies
\[
 M_g(Q+m)\ge(p-2t+3)N_1
 >(t+4)(t+5/2)xQ^2>(6t-6)m(Q+m),
\]
since $(t+4)(t+5/2)>9(t-1)$ and $1+x<3/2$.
Finally restrict $\Gamma,H$ to a general constant auxiliary
line and take their binary resultant. Its source degree is
$t(3m)+(3t-6)m=(6t-6)m$. On each good line the linear factor
from Lemma~\ref{lem:first-line}(b) divides both $\Gamma$ and $H$
by the Hessian calculation in (P1), now over $k(L)$. Thus the
resultant vanishes on all $M_g$ lines. Hence it vanishes identically.
If $\Gamma$ and $H$ had no common component over the generic
source point, a general auxiliary line would miss their finite
intersection. Irreducibility therefore gives $\Gamma\mid H$,
and the tangent-contact argument of Lemma~\ref{lem:geo} proves
the required geometric factorization.

\section[Following one factor]{Following one linear factor}\label{sec:weighted-spectral}
We now have $t\ge3$, $r\ge3t+1$, $q>r$ and $Q>2m$. Although
$\Gamma$ is assumed irreducible over $k(\PP^2_V)$, it describes $t$
distinct lines over an extension. We study how the coefficients of
one of them vary with $V$.

\subsection{Counting on curves}
We shall count zeros of polynomials whose coefficients are algebraic
functions. A \emph{general} point avoids a specified finite list of
exceptional equations. At the \emph{generic} point we calculate with
indeterminates, subject only to the equations of the object in question.
In these counts we allow coordinates in $\bar k$, unless we explicitly
require rationality.

A plane curve may have several branches at one point. We count the
branches (places of the one-variable function field) separately.
Counting all places, including those at infinity, amounts to working
on the \emph{complete} curve. On each branch choose a local parameter
$z$, a function with a simple zero there. A function $z^j u(z)$,
where $u(0)\ne0$, has order $j$. A negative order
indicates a pole, and a function of order zero is called a unit.
The list of orders, with their points, is its divisor. The basic
rule on a complete irreducible curve is that a nonzero rational
function has equally many zeros and poles, with orders included.
For a nonconstant function this common number is its degree, also
the number of solutions of $f=a$ for general $a$, with multiplicities.

For example, consider the two equations
\[
             s^2=x,\qquad s^2=x^2(1+x).
\]
In each case the two roots coincide at $x=0$. In the first there is
one branch with parameter $s$ and $x$ has order two. We say the
projection to $x$ is ramified, with index two. In the second,
$s=\pm x\sqrt{1+x}$ gives two power series, since $p$ is odd.
Each branch has parameter $x$ and index one. A discriminant detects
both coincidences. Only the first contributes to ramification.
This distinction will be important when several labels give the
same line. We recall more precise rules as we need them. For the
one-variable facts on orders and field degrees see \cite[Chs.~1, 3]{Stich}.

\subsection{Which factors to count}
Write one factor as $s\cdot u$, with $s=[s_0:s_1:s_2]$ in the
coefficient plane. Call the $t$ choices of $s$ the \emph{labels}.
The labels are defined over a separable extension. Indeed cut the
lines by two general auxiliary lines over the infinite field
$k(\PP^2_V)$. Both binary forms have $t$ distinct roots, and each
label is determined by its two intersections. The Galois group
permutes the labels faithfully in their splitting field and transitively
by irreducibility. Thus the splitting degree divides $t!$, and adjoining
the coordinate ratios of one label gives degree $t$.

\guide{Why a variable line suffices.}
Take one simple arrangement line as $X=0$, put $Z=1$, and substitute
$y=\alpha x+\beta$ with $\alpha,\beta$ independent indeterminates.
Write $K_0=k(\alpha,\beta)$. Then
$K_0(x)=k(x,y,\alpha)$, so $\Gamma$ is still irreducible in $u$.
It stays irreducible even over $\overline{K_0}(x)$.

Here is a short proof of the last assertion. Take primitive factors
in $x$ over $\overline{K_0}$, removing any common factor of the
coefficients first. Each factor is primitive in $x$, so none
specializes to zero at $x=0$, and the product specializes, up to scale,
to $\Gamma(0,\beta,1;u)$. By \eqref{eq:line} this form has multiplicity
one at $(1,0,0)$. Exactly one factor vanishes there. Call this factor $P$, normalizing one nonzero scalar
coefficient of a monomial in $x,u$ to one. Every automorphism
of $\overline{K_0}$ over $K_0$ fixes $P$ by uniqueness. Thus some
$p$-power $P^{p^a}$ has coefficients in $K_0$, since each coefficient
has just one conjugate. As $P^{p^a}$ divides $\Gamma^{p^a}$ over
$K_0(x)$, it is proportional to $\Gamma^b$ by irreducibility. The
multiplier is a unit at $x=0$ and comparison at $(1,0,0)$ gives
$b=p^a$. Hence $P$ accounts for the whole auxiliary degree.

In particular $\Gamma$ is irreducible over $\bar k(x,y)$. We now
work with two fields. Adjoining one label to $\bar k(x,y)$ gives a
field $K$ of degree $t$. Doing the same on the variable line over
$\overline{K_0}(x)$ gives the field of a curve $T$, again of degree
$t$ over the line. The former field embeds in the latter by the
substitution above. Thus we can prove an identity in $K$ by counting
zeros on $T$. Here $\alpha$ remains transcendental over $K$, since $K$ is
algebraic over $\bar k(x,y)$.

\guide{How labels come together.}
Write $\pi$ for the projection forgetting the label, and $\sigma$ for
the map giving its coefficient point $s$. We think of the $t$ choices
as sheets over the plane and write $\mathcal X$ for all these sheets
together. Here is how to calculate on them.

For an irreducible equation $g=0$ in the plane, the order at $g$
is the exponent of $g$ in the numerator minus that in the denominator.
Use $g$ as transverse variable and choose a \emph{separating} coordinate
$y$ along the curve, so its function field is separable over $\bar k(y)$.
Each way of extending the order at $g$ to $K$ gives a \emph{curve
above $g$}, say $C$. Its index $e_C$ is the order of $g$ upstairs.
The residue of a function of nonnegative order is its value modulo
the local parameter. These residues form the function field of $C$,
of degree $n_C$ over the field of $g=0$.
We have $\sum e_C n_C=t$. In particular $n_C,e_C<p$.

The $n_C$ embeddings of this residue field into an algebraic closure
fixing the field of $g=0$ give the \emph{residue conjugates}. For each of them we have
the series description
\[
           (z,y)\longmapsto (g,y)=(z^{e_C},y).
\]
For clarity, choose the other coordinate $x$ so that $g_x\ne0$
on the curve. The residue of $x$ is a simple root over $\bar k(y)$.
It lifts uniquely to a root of $g(X,y)=0$ in series by successive
linear corrections. The same applies to the other residue elements
since $n_C<p$. We can therefore use these lifted elements as
coefficients and expand by successive division by an upstairs
parameter. In this expansion $g$ is a unit times the $e_C$th
power of the parameter. Extract the $e_C$th root of the unit,
first in a residue extension and then one coefficient at a time,
and absorb it in the parameter.
For each residue conjugate, the $e_C$ expansions obtained by replacing
$z$ by $\zeta z$, $\zeta^{e_C}=1$, form a \emph{block}.
We call the case $e_C>1$ \emph{ramification}. For the order calculation see
Appendix~\ref{app:bases}.

For a given order, a triple or matrix is \emph{regular} if its
entries have no poles, and \emph{primitive} if in addition at least
one entry is a unit.
To specialize $s$, divide by a coordinate of smallest order.
Each resulting ratio has a denominator nonzero on the curve
upstairs, hence zero at only finitely many places of that curve.
We shall always use such normalized triples in local calculations.

Normalize $L_a$ to $X=0$, so $\bar a=a^{[Q]}=(1,0,0)$, and
write $w=w_a$. A curve over $L_a$ is \emph{selected} if
$s\cdot\bar a=0$ along it. Specialize the factors at a general
point of $L_a$, removing common powers of the local parameter from
each coefficient triple first. Their product equals the specialization
of $\Gamma$ up to a nonzero scalar, by primitivity and Gauss's lemma.
Exactly $w$ labels are selected. Indeed, the first nonzero homogeneous
part of $\Gamma(0,Y,Z;1,u_1,u_2)$ has degree $w$ by \eqref{eq:line}.
It is the product, up to scale, of the selected $s_1u_1+s_2u_2$.
Call it $G_L$. Thus
\begin{equation}\label{eq:w-sheets}
                 \sum_{C\ {\rm selected\ over}\ L_a} e_C n_C=w_a .
\end{equation}

On a selected curve put $x=[Y:Z]$, $y=[s_1:s_2]$. Their relation is
an irreducible factor of $G_L(Y,Z;-s_2,s_1)$. The value of $y$
cannot be constant. Otherwise $f_L=G_L(Y,Z;-Z^Q,Y^Q)$ would have a
zero of order at least $Q$, whereas all its zeros are rational of
orders $k_v\le m<Q$. Thus each selected curve maps onto the line
$s\cdot\bar a=0$. In particular $s$
satisfies no nonzero polynomial relation over $\bar k$ in projective
coordinates. An irreducible relation would have to contain two
distinct lines, since there are at least two support points.
Thus the two affine coordinates of $s$ are algebraically independent.

Write $d_C$ for the degree of $y$ on $C$. Thus $d_C>0$, whereas
the degree $n_C$ of $x$ is at most $t$.

\subsection{Counting degrees on a general line}
The variable line misses any fixed finite set and meets each fixed
curve transversely. Indeed its two independent parameters preclude
a prescribed point or a tangent, since the tangents to a curve
depend on at most one parameter.

Here is why the preceding series count applies to $T$. A point
of our line has coordinates of transcendence degree at least one
over $\bar k$, since the line passes through it. If this degree is
two, a separable equation for a primitive element has distinct
roots there. Otherwise the point is generic on a plane curve $g=0$.
Then $g$ is a parameter on the line by transversality. Choose a
coordinate $y$ over which the curve equation is separable. Substitute
its series on the line, lifting the other residue elements by their
simple equations. Nonzero residues remain nonzero by genericity.
For each $C$ above $g$ we obtain $n_C$ branches of index $e_C$,
with $g=z^{e_C}$ as before. An order $a$ upstairs stays $a$ on
each of these branches, since the leading coefficient stays nonzero.
They account for all $t$ sheets.
At infinity use the same argument in a different chart.

Let $W_\pi$ denote the sum of the indices minus one, counting
each point separately. The Jacobian determinant of $\pi$ has order
$e_C-1$ there.

For a tuple of projective coordinates on $T$, its degree is the
number of zeros of a general linear combination, after cancelling
common factors locally. We have
\begin{equation}\label{eq:w-basic-intersections}
 \deg_T V=t,\qquad \deg_T s=m,\qquad W_\pi\le2(t-1)m .
\end{equation}
The first equality counts the sheets. For the second, the product
of $s\cdot u$ over the sheets is $\Gamma(V,u)$ up to a local unit,
by primitivity and Gauss's lemma. The orders add correctly even at
a point of index $j$, since the $j$ conjugates have the same order
in $z$ and $z^j=x$ for a local parameter $x$ downstairs. Thus a general $u$ gives $m$ zeros. More generally
an expression homogeneous of degrees $a,b$ in $V,s$ has degree
$at+bm$. Divide by corresponding powers of general linear forms and
use equality of the numbers of zeros and poles of the quotient.

For the inequality restrict $\Gamma$ to a general fixed line of the
$u$-plane and take the binary discriminant. It is nonzero of degree
$2(t-1)m$ in $V$. The $j$ labels in a ramified block specialize to
the same line. Each difference of their binary roots has order at
least $1/j$ in $x$, choosing the coordinate at infinity away from
them. The squared differences therefore contribute at least
$j(j-1)/j=j-1$, as required.

\subsection{Why two derivatives of the coefficient point are independent}
For a pair of projective coordinates we differentiate after choosing
an affine chart. The differential of a map is its matrix of first
derivatives. The map is separable if this matrix has full rank at
a general point. An inseparable map of curves has derivative zero,
as happens for $x\mapsto x^p$. We explain the degree rule for the derivatives used
here and later.

In the chart $V=(x,y,1)$ we read a direction $w$ modulo $V$.
Subtract $w_2V$ and keep the first two entries. Thus for constant
$w$ the derivative is
\[
 (w_0-xw_2)\partial_x+(w_1-yw_2)\partial_y .
\]
It extends uniquely to the separable field $K$. Near $x=z^j$ in
local coordinates, $\partial_x=(jz^{j-1})^{-1}\partial_z$.
Multiplication by the Jacobian determinant clears this pole. We
write $Jw$ for the resulting regular direction upstairs, meaning
that its coefficients in local coordinates have no poles.
Here $J=\operatorname{adj}(d\pi)$ acts on the pair
$(w_0-xw_2,w_1-yw_2)$, so $JV=0$.

We always differentiate in the two-variable field \emph{before}
restricting to $T$. The direction need not be tangent to the
variable line. This operation adds $W_\pi-t$ to the degree on $T$.
Indeed clearing the poles costs $W_\pi$. At infinity, in coordinates
$u=X/Y$, $v=Z/Y$, the displayed derivative is
$v((w_0-uw_1)\partial_u+(w_2-vw_1)\partial_v)$, gaining a zero
of total order $t$ over infinity. Here $v$ has order $j$ on a
branch of index $j$, and these orders sum to $t$. Thus, up to a unit,
we multiply the original affine operator by $z^{j-1}$ at a finite
point and by $z^{j-1}/v$ at infinity to get the regular operator in
the local chart. If $w$ varies, add its degree.
We use this rule in expressions where derivatives of local scaling
factors cancel. Similarly, $d\sigma(Jw)$ is represented by $(Jw)(s)$
modulo $s$. Adding a multiple of $s$ has no effect on the cross
product $s\times d\sigma(Jw)=s\times (Jw)(s)$, and replacing $s$
by $a s$ multiplies it by $a^2$. Thus for constant $w$ the triple has degree $2m+W_\pi-t$
before removing common zeros.

\begin{lemma}\label{lem:pbasis}
Let $K$ be a finite separable extension of $\bar k(x_1,x_2)$.
\begin{enumerate}
\item[(a)] The monomials $x_1^ax_2^b$, $0\le a,b<p$, form a basis of $K$
over $K^p$. An element with both partial derivatives zero lies in $K^p$.
The same holds for one variable.
\item[(b)] If $L$ is an extension of a field $K_0$ of finite degree
prime to $p$, then $L^p\cap K_0=K_0^p$.
\end{enumerate}
\end{lemma}
\begin{proof}
(a) By separability the two coordinate derivatives extend uniquely to
$K$, and they commute. In a dependence $\sum c_{ab}^px_1^ax_2^b=0$ with
$c_{ab}\in K$, apply $\partial_1^a\partial_2^b$ for a term of maximal
total degree. Only this term survives, with the nonzero multiplier
$a!\,b!$. Comparing the two towers over $\bar k(x_1^p,x_2^p)$ gives
$[K:K^p]=p^2$, since Frobenius preserves the degree. In the expansion of
an element killed by both derivatives only the constant term remains.

(b) Let $\alpha=\beta^p$ with $\alpha\in K_0$ and $\beta\in L$. The
minimal polynomial of $\beta$ over $K_0$ divides $z^p-\alpha=(z-\beta)^p$,
so it is $(z-\beta)^j$ with $j\le p$. If $j=p$, then $p$ divides the
degree of $L$. Otherwise its coefficient $-j\beta$ shows $\beta\in K_0$.
\end{proof}

\begin{lemma}\label{lem:w-separability}
The coefficient map $\sigma$ is separable.
\end{lemma}
\begin{proof}
Put $D=s^{[r]}$. As a direction we read $D$ modulo $V$.
We first prove
\begin{equation}\label{eq:w-theta}
        \Theta=V^{[Q]}\cdot\bigl(s\times d\sigma(JD)\bigr)=0 .
\end{equation}
Its degree on $T$ is $(Q-1)t+W_\pi+(r+2)m$ by the degree rule.
Consider a selected $C$ over $X=0$, with $j=e_C$. In the chart
$Z=1$ the first component $s_0^r-xs_2^r$ of $D$ has order $j$,
since $s_0$ vanishes along $C$, $s_2$ is generically nonzero there
and $j<r$. The second component $s_1^r-ys_2^r$ has order zero,
since otherwise $n_C=rd_C>t$. In coordinates $x=z^j,y=y$,
the inverse differential divides the first component by $jz^{j-1}$.
Thus $(d\pi)^{-1}D$ is regular and tangent to $C$, with nonzero
tangential component. In particular $JD$ is tangent as well.
Since $s_0=0$ on $C$, the cross product in \eqref{eq:w-theta}
is a multiple of $(1,0,0)$ there. Thus $\Theta$ vanishes on $C$.

If $\Theta\ne0$, its zeros on $T$ include the intersections with all
selected curves. By \eqref{eq:w-sheets} and \eqref{eq:w-basic-intersections},
\[
 t(q+1)+rm-2(t-1)m
 \le\sum_C n_C\le t(Q-1)+(r+2t)m.
\]
This gives $t(q-Q+2)\le(4t-2)m<(2t-1)Q$, so $t(r-1)<2t-1$, contrary
to $r\ge3$.

Rank zero would make all the coordinate ratios of the labels $p$th
powers in the splitting field, by Lemma~\ref{lem:pbasis}(a). Normalize
each factor to have one fixed general coefficient equal to one.
The coefficient ratios of $\Gamma$ are then rational functions of
the label ratios, hence $p$th powers in the splitting field and so
in the base field by Lemma~\ref{lem:pbasis}(b). This contradicts the observation after Lemma~\ref{lem:reduce},
whose argument works equally over $\bar k$.

Suppose the rank is one. If $d\sigma(JD)\ne0$, for a general constant
$w$ the triple $\tau=s\times d\sigma(Jw)$ is nonzero and proportional
to the triple in \eqref{eq:w-theta}. Thus $V^{[Q]}\cdot\tau=0$.
Its entries have degree at most $2m+W_\pi-t\le 2tm-t<tQ$ on $T$.
On $y=\alpha x+\beta$ we get
\[
 x^Q(\tau_0+\alpha^Q\tau_1)+(\tau_2+\beta^Q\tau_1)=0.
\]
Both brackets vanish, since otherwise their ratio would have
degree $tQ$. As $\alpha$ is transcendental over $K$ and $w$ is
fixed independently, the first identity forces $\tau_0=\tau_1=0$,
hence also $\tau_2=0$, a contradiction.

We conclude that $d\sigma(JD)=0$. But $(d\pi)^{-1}D$ induces a
nonzero derivative along each selected $C$. Thus every selected
restriction of $\sigma$ is inseparable. Now take a second direction
$\eta=V^{[q]}$ modulo $V$, or $(x^q-x,y^q-y)$ in affine coordinates.
It is tangent to every rational line. In the same local coordinates
as above, $\xi=J\eta$ has normal component of order at least $j$
and tangential component of order at least $j-1$. Since the tangential
derivative of $\sigma$ vanishes along $C$, the triple
$s\times d\sigma(\xi)$ vanishes to order at least $j$ there. If
nonzero its degree on $T$ would give
\[
 t(q+1)+rm\le t(q-1)+W_\pi+2m\le t(q-1)+2tm,
\]
again impossible, as $r\ge2t$. The differential therefore kills both
directions.
They are independent at a general point since
\[
       \det(V,V^{[q]},s^{[r]})=s^{[r]}\cdot F\ne0,
\]
the last expression being one of the factors of $R$ up to scale.
This excludes rank one.
\end{proof}

\guide{A useful consequence.}
The expression $s^{[r]}\cdot F$ has degree $(q+1)t+rm=|B|$
on $T$. On a selected curve above $X=0$, the term $s_0^r F_0$
has order at least $r$, and both other terms have order at least
$e_C$ because $X$ divides $F_1,F_2$. Thus the selected curves
occur with multiplicity at least $e_C$. They account for the entire
degree by \eqref{eq:w-sheets}. On the sheets, $\Div$ records the
order along each curve as its coefficient in a formal sum, using
primitive local representatives. We have proved
\begin{equation}\label{eq:selected-div}
 \Div(s^{[r]}\cdot F)=\sum_{C\ {\rm selected}} e_C C
 \quad\text{over all curves of the source plane}.
\end{equation}
Here and below the sums are over orders above irreducible plane equations.

\section[The Wronskian]{A cubic in the direction of differentiation}\label{sec:square}

Keep the hypotheses of Section~\ref{sec:weighted-spectral}, in particular
$r\ge3t+1$. What does the map $V\mapsto s$ do to a straight line?
We shall show that, at a general point, the image has
contact of order at least three with its tangent.
In characteristic $p$ this is a strong restriction, as the next
section will illustrate.

Use a general source line and its inverse image $T$ as in
\eqref{eq:w-basic-intersections}. Recall that $W_\pi$ is the total
ramification of $T$ over the line. To make the cubic argument work
we need $3m+3W_\pi-4t<rm$. For $e\ge2$ this follows already from
$W_\pi\le2(t-1)m$ and $r\ge(t+1)^2\ge6t-3$. After Lemma~\ref{lem:det-rule}, readers
with $e\ge2$ can go straight to the Wronskian. The intervening
argument proves the remaining inequality
\begin{equation}\label{eq:wr-bound}
                     3m+3W_\pi-4t<pm\qquad (r=p).
\end{equation}

\subsection{Interpolation at the coefficient points}
Above a variable point of the line write $s_1,\ldots,s_t$ for the
$t$ coefficient points, using subscripts here to distinguish labels.
Normalize each by the same general linear form, so $\ell(s_i)=1$.
A \emph{branch value} is a point of the base line with ramification
above it. The points of $T$ above it form a \emph{ramification fibre}.
The zeros of $\ell$ on $T$ have total degree $m$ and avoid the
ramification fibres. We shall form rational functions on the base
line by taking expressions symmetric in the $t$ labels. Their only
possible poles come from this normalization.

\begin{lemma}[Determinant rule]\label{lem:det-rule}
Let $a$ sheets of $T$ come together over a point of the base line, so
that a local parameter $z$ of the line is $\tau^a$ upstairs, with
$p\nmid a$. In an evaluation determinant take $b$ rows from these
sheets, using the same list of forms in regular local representatives.
If all other rows are regular, the square has $z$-order at least
$b(b-1)/a$. The bounds add over the blocks in a fibre. Taking all
rows gives at least $a-1$ per block. Consequently, if degree-$d$
forms allow arbitrary interpolation on the $t$ generic points
of a map of degree $\beta$ on $T$, then
$W_\pi\le2d\beta$. The same holds for points in any projective space.
\end{lemma}
\begin{proof}
The rows are one row of power series evaluated at $\zeta\tau$ for
$b$ different $a$th roots of unity $\zeta$. Equal powers of $\tau$
from two rows give proportional rows, so the lowest possible exponents
are $0,1,\ldots,b-1$, and the determinant has $\tau$-order at least
$b(b-1)/2$. For the last claim, the squared determinant of $t$ general
forms of degree $d$ is symmetric in the labels, hence a rational
function on the line. Its pole degree is at most $2d\beta$, and by
the first part its zeros count at least $W_\pi$.
\end{proof}

\paragraph{Case 1. Noncollinear coefficient points.}
No line contains more than $(t+1)/2$ of the generic coefficient
points. Two such lines would contain more than $t$ points together,
so one such line would be unique. Its points would then form a proper
nonempty subset invariant under the transitive group of the labels.

Take $2j+1$ points, all $t$ if $t$ is odd and any $t-1$ otherwise.
We can interpolate on them with forms of degree $j$. For a fixed
point $P$, group the other points by their lines to $P$. Each group
has size at most $j$. Pair off two points from different groups,
each time using the two largest remaining groups. No group ever has
more than half the remaining points. The product of the $j$ joining
lines vanishes at all points except $P$.

Take $2j+1$ general forms of degree $j$ and evaluate them at the $t$
points. Every maximal minor is generically nonzero by interpolation.
For odd $t$ the squared determinant has pole degree at most $2jm$,
giving $W_\pi\le2jm=(t-1)m$. For even $t$ multiply the squares of all
$t$ minors obtained by omitting one row. Each row occurs $t-1$ times,
so the pole degree is at most $2j(t-1)m$. A block of size $a$ contributes
at least
\[
 (t-a)(a-1)+a\,\frac{(a-1)(a-2)}a=(t-2)(a-1).
\]
Since $2j=t-2>0$, again $W_\pi\le(t-1)m$, which gives \eqref{eq:wr-bound}.

\paragraph{Case 2. Collinear coefficient points.}
Their common line has an equation $a(V)\cdot s=0$ over the base
field of rational functions, by uniqueness. Choose its three
coefficients relatively prime of degree $\delta$. We have $\delta>0$ since $s$ satisfies no constant linear relation. For a general constant vector $w$ use
\[
 \prod_{i<j}\bigl(w\cdot(s_i\times s_j)\bigr)^2 .
\]
This has pole degree at most $2(t-1)m$ and counts at least $W_\pi$
zeros by Lemma~\ref{lem:det-rule} applied to pairs. Each cross product is proportional
to $a(V)$. The base line avoids the common zeros of the $a_i$.
Hence at a point where the normalized labels are finite we can
divide by a nonzero coordinate of $a$ to find the proportionality
factor without a pole. Each zero of $w\cdot a$ therefore contributes
at least $t(t-1)$ times its order. By choosing $w$ generally we keep
these zeros away from the finitely many branch values and poles. Thus
\[
 W_\pi\le 2(t-1)m-t(t-1)\delta .
\]

\subsection{Counting points on the curve of the common line}
We need a lower bound on $\delta$. All the factors of $\Gamma$
annihilate $a$, so $\Gamma(V,u+\lambda a(V))=\Gamma(V,u)$, and
Lemma~\ref{lem:cone} applies with $r=p$. Put $J_0=a^{[p]}\cdot V$ and
$d_J=p\delta+1$. Part (c) of the lemma reads
\begin{equation}\label{eq:axis}
   tq+c(q+1)\le pm^2+(tq+c)(p\delta+1).
\end{equation}
As $x=m/Q=c/q<1/2$, we obtain
\[
 \frac{t\delta}{m}\ge\frac{t(1-x/p)}{t+x},\qquad
 \frac{W_\pi}{m}\le(t-1)\left(1+\frac{x(1+t/p)}{t+x}\right)
 <t-1+\frac23 .
\]
This proves \eqref{eq:wr-bound} for $p\ge3t+2$.

\paragraph{The endpoint $p=3t+1$.}
We sharpen \eqref{eq:axis} by keeping track of two losses, the
overlap of the arrangement lines in $J_0$ and the compulsory $t$
incidences at each remaining point.
If \eqref{eq:wr-bound} fails, then
$3t(t-1)\delta\le(3t-4)m-4t$, so
\[
 3m-d_J\ge\frac{4m}{3t(t-1)}+\frac{4p}{3(t-1)}-1>3+m/t^2 .
\]
By Lemma~\ref{lem:cone}, $J_0$ is squarefree, and each arrangement
line in $J_0$, normalized to $X=0$, has $a_1=a_2=0$ on it. Hence
$a\sim(1,0,0)$ generically there and every label is selected.

Let $\ell$ be the number of these lines. For a point on none
of them, the intersection with $R$ at a zero of $J_0$ includes
$t$ compulsory incidences. To use these without having to estimate
the number of such points, count the weight
\[
             h(k)=(p+2x)k-x^2 k^2/t\le pk+t .
\]
The inequality is just $(t-xk)^2\ge0$. This choice costs little
in the second moment. By \eqref{M2} and Lemma~\ref{lem:discriminant},
$\sum k_v^2/Q^2\le t+(2t-1)x+x^2<2t$, so \eqref{M1} gives
\[
                \sum_v h(k_v)>(p+2x)mq-2m^2 .
\]

Off $J_0$ the sum is at most $(p+2x)m^2$ by the proof of
Lemma~\ref{lem:cone}(c). On the $\ell$ lines first count
$(p+2x)k_v$ separately on each. If $i\ge2$ of them meet at $v$,
then $t(i-1)\le pk_v<4tk_v$, hence $i\le4k_v$. Thus the overcount
is at least $p i(i-1)/4$. Sum over ordered pairs of lines.
On the rest of $J_0$ use $h(k_v)\le pk_v+t$ and intersect the
remaining curves after deleting these lines from $J_0$ and all
their copies from $R$. By \eqref{eq:line} we obtain
\begin{align*}
 \sum_v h(k_v)\le{}&
 (p+2x)m^2+(p+2x)\ell(tQ+m)-p\ell(\ell-1)/4\\
 &+(d_J-\ell)\bigl(t(q+1)+c-t\ell\bigr).
\end{align*}
Replacing $d_J$ by $3m$ increases the bound by at least
$(3+m/t^2)t(q-3m)>3m^2+3tm+p\ell/4$, since $\ell<3m$ and
$q>2pm$. Collecting terms and dropping $-t\ell$ gives
\begin{align*}
 (p+2x)mq-2m^2 <{}& (p+2x-3)m^2+3m(tq+c)\\
 &+\ell\bigl(2(t+x)m-3tm+(t-1)\ell/4\bigr).
\end{align*}
The bracket is nonpositive by $\ell<3m$, $2x<1$ and $t\ge3$.
Using $p=3t+1$ and $xq=pm$ leaves
$mq<(2p+2x-1)m^2<2pm^2$, contradicting $q>2pm$.
This proves \eqref{eq:wr-bound}.

\subsection{The Wronskian}
Write $D=s^{[r]}$ and $J=\operatorname{adj}(d\pi)$.
For a constant vector $w$ in the source space let $\delta_w$ denote
differentiation along $Jw$, where $w$ is read modulo $V$. Put
\[
 \mathcal I(w)=\det\bigl(s,\delta_w s,\delta_w^2s\bigr).
\]
In affine coordinates this tests whether velocity and acceleration
are dependent. The determinant is a cubic in $w$.

\begin{lemma}\label{lem:inflection}
The Wronskian $\mathcal I$ vanishes identically.

\end{lemma}
\begin{proof}
On $T$ the coefficients have degree $3m+3(W_\pi-t)$. Indeed $s$
has degree $m$ and the derivation has degree $W_\pi-t$ as in
Section~\ref{sec:weighted-spectral}. Multiplying $s$ or the derivation
by a local unit multiplies the determinant by its cube. Derivatives
of these units only add multiples of earlier columns.

One direction is already a zero. By \eqref{eq:w-theta}, $\delta_Ds$
is in the span of $s,V^{[Q]}$, which are independent since otherwise
$D\cdot F=0$. Differentiating gives the same for $\delta_D^2s$, as
the entries of $V^{[Q]}$ have zero derivative. Substitution of $D$
in the cubic is legitimate here since its entries also have zero
derivative.

In fact the whole line spanned by $V,D$ consists of zeros. To see
why the cubic depends only on the tangent direction modulo $V$,
take $V=(x,y,1)$ at a general point. Up to a common factor
the derivation is
\[
 (w_0-xw_2)\partial_x+(w_1-yw_2)\partial_y .
\]
Acting on its own coefficients it multiplies them by $-w_2$,
so this part of the second derivative has no effect on the
determinant. The remaining terms depend only on the displayed
pair of coefficients. Thus over the function field
$\mathcal I(w)$ is divisible by $(V\times D)\cdot w$.

This linear factor has degree $t+rm$ on $T$, with no common zero of
its coefficients. Indeed if $V\sim D$ along a curve above a source
curve, then $D\cdot F=0$ there. By the product for $R$ this curve
lies over an arrangement line. On normalizing that line to $X=0$
we get $s_0=0$, so the curve is selected. But $V\sim s^{[r]}$
would then give $n_C=rd_C>t$. The general line avoids any isolated
exceptions. Consequently division is regular on $T$ by Gauss's lemma.
If the quotient were nonzero, its degree would satisfy
\[
 0\le 3m+3W_\pi-4t-rm ,
\]
contrary to the estimates above.

\end{proof}

\section[A matrix of powers]{Taking successive roots of a matrix}\label{sec:jet}
Work in the field $K$ of one label. Recall
$t\ge3$, $p>t$, so $p\ge5$. By the degree of a projective
matrix we mean the degree of its entries as projective coordinates
on $T$, after cancelling common zeros. Write $\sim$ for
proportionality, and raise a matrix to a power in square brackets
entry by entry.

\begin{proposition}\label{prop:jet}
We have $Q\ge r$. There is an invertible matrix $M$ over $K$ with
\[
          s\sim M^{[r]}V,\qquad M s\sim V^{[Q/r]}.
\]
Writing $b$ for its degree, we have
$(r-3t/2)b\le m-t$ and $W_\pi\le2(t-1)b$.
\end{proposition}

\begin{proof}
For $e=1$ we know $Q\ge p=r$. Otherwise $r\ge p^2$.
If $Q<r$, then $Q\le r/p$ and
\[
 r-2t+\tfrac12-t(Q-1)\ge r(1-t/p)-t+\tfrac12>0 .
\]
But \eqref{eq:a-upper} gives $1\le m<t(Q-1)/(r-2t+1/2)$.
Thus $Q\ge r$ and $Q/r$ is an integer.

Here is the induction. For $P=p,p^2,\ldots,r$ we shall obtain
an invertible $N$ such that
\begin{equation}\label{eq:jet-first}
 s\sim N^{[P]}V,\qquad N s^{[r/P]}\sim U,\qquad U=V^{[Q/P]} .
\end{equation}
The first identity describes $s$. The second controls the derivatives
of $N$ when $P<r$. Step 1 starts the induction and Step 2 counts
the common zeros. Steps 3--5 prove that $N$ is projectively a
$p$th power whenever $P<r$, giving the next pair of identities.
For $e=1$ go from Step 2 directly to the conclusion of the proof.

\textbf{1. Integrating the cubic identity.}
Take $V=(x_1,x_2,1)$ and affine image coordinates $z=(z_1,z_2)$.
By Lemma~\ref{lem:pbasis}(a) the $x_1^ax_2^b$ with $0\le a,b<p$ form
a basis of $K$ over $K^p$. We call this the $p$-basis expansion.

Write $v_i=\partial_i z$ and $z_{ij}=\partial_i\partial_j z$. The two vectors $v_1,v_2$ are independent by separability of
$\sigma$. For every direction the second derivative of $z$ is
proportional to the first, by Lemma~\ref{lem:inflection}.
For the two axes write $z_{ii}=2\beta_i v_i$.
Substitution of the direction $(1,\lambda)$ and comparison of
the two mixed coefficients then give
\[
 z_{ij}=\beta_i v_j+\beta_j v_i\quad(1\le i,j\le2).
\]
Comparing $\partial_j z_{ii}$ and $\partial_i z_{ij}$ for $i\ne j$
gives $\partial_i\beta_i=\beta_i^2$ and
$2\partial_j\beta_i-\partial_i\beta_j=\beta_i\beta_j$.
Interchange $i,j$ and use $p>3$ to obtain
$\partial_j\beta_i=\beta_i\beta_j$ for all $i,j$.

Take $g=1/\beta_i$ for any nonzero $\beta_i$, or $g=1$ if both
are zero. Then $\partial_jg=-g\beta_j$, so all second partials
of $g,gz_1,gz_2$ are zero. Only $1,x_1,x_2$ can occur in their
$p$-basis expansions. Therefore
\[
 s\sim N^{[p]}V,\qquad N\in\operatorname{GL}_3(K),
\]
where invertibility follows from independence of the $v_i$.
Keep $D=s^{[r]}$ and put $U=V^{[Q/p]}$. Since the matrix of
$p$th powers differentiates to zero, \eqref{eq:w-theta} becomes
$\det(V^{[Q]},N^{[p]}V,N^{[p]}D)=0$.
This is linear in $1,x_1,x_2$ over $K^p$. All three coefficients
vanish. By invertibility, the first and third columns are
proportional. Taking $p$th roots gives
$Ns^{[r/p]}\sim V^{[Q/p]}$, proving \eqref{eq:jet-first} at $P=p$.

\medskip\noindent\textbf{2. What is lost in cancelling common zeros?}
Let $n$ here denote the degree of $N$. The entries of $N^{[P]}V$
have degree $Pn+t$ on $T$ before cancellation. The total loss is
therefore $Pn+t-m$. Consider a curve $C$ above a source curve
and let $j\le t$ be its ramification index. Use local representatives
with no common factor. Write a subscript $0$ for reduction on $C$.

If there is a loss along $C$, then $N_0$ has rank one. Indeed
$N_0^{[P]}V_0=0$. In rank two the kernel point, computed by minors,
would have $p$th-power coordinate ratios. This is impossible for
$V_0$ because the map to the source curve is separable, its degree
being at most $t<p$.

The order lost is at most $j$. Use the chart with last coordinate
one. A row nonzero on reduction must then have at least one of
its first two entries nonzero there, since it annihilates $V_0$
after powering. For such a row $\ell$
and a general constant affine direction $w$, differentiate
$\ell^{[P]}\cdot V$ along $Jw$. The result is
$\det(d\pi)\,\ell^{[P]}\cdot w$ in affine coordinates, of order $j-1$
since $j$ is prime to $p$. A regular derivative lowers order by at
most one. Also $\det N$ has order at least two at a rank-one
specialization, as seen by eliminating one unit pivot. Hence each
loss costs at most $j-1$ from the ramification count and one more
from half the determinant order. Summing on $T$ gives
\[
 Pn+t-m\le W_\pi+\tfrac32 n,\qquad
 n\le\frac{(2t-1)m-t}{P-3/2}<2m .
\]
Here $n<2m$ follows from $P\ge p\ge t+1$ and the $-t$ in
the numerator.

For the next three steps assume $P<r$. In particular $r\ge pP$.

\medskip\noindent\textbf{3. Differentiating the matrix along a selected curve.}
Recall $D=s^{[r]}$. Write $dN(JD)$ for the matrix obtained by
differentiating its entries. To control this derivative consider
\[
 \mathcal W=\det\bigl(s,V^{[Q]},(dN(JD))^{[P]}V\bigr).
\]
Rescaling $N$ only adds, apart from the scale factor, a multiple
of $N^{[P]}V$ to the last column. This has no effect because
$N^{[P]}V\sim s$. Since $JD$ has degree $W_\pi-t+rm$, the degree
of $\mathcal W$ on $T$ is
\begin{equation}\label{eq:jet-height}
                 m+tQ+t+P(n+W_\pi-t+rm).
\end{equation}

On a selected curve $C$ over $X=0$, both $s$ and $V^{[Q]}$ have
first coordinate zero. So does $N^{[P]}V$, since in primitive
local representatives it is a regular multiple of $s$, possibly
zero on $C$. Thus $N_{01}^PY+N_{02}^PZ=0$ on $C$.
The ratio $Y/Z$ cannot be a $p$th power there, by separability.
Hence $N_{01}$ and $N_{02}$ both vanish on $C$. So do their
derivatives along $JD$, which is tangent to $C$ by the proof of
\eqref{eq:w-theta}. The last column also has first coordinate
zero there, proving $\mathcal W=0$ along $C$.

To move a given $L$ to $X=0$, let $V'=AV$ with $A$ rational. Then
$s'=A^{[Q]}s$. As the entries of $A$ lie in $\mathbb F_q$, we have
$A=(A^{[q/P]})^{[P]}$, so $s'\sim A^{[Q]}N^{[P]}A^{-1}V'=N'^{[P]}V'$ with
\[
 N'=A^{[Q/P]}N(A^{[q/P]})^{-1}.
\]
We have $D'=AD$, so all three columns transform by $A^{[Q]}$,
up to units and addition of a multiple of the first column to the
last. This proves the vanishing for every arrangement line.

By \eqref{eq:w-sheets} the selected curves, counted once, meet $T$
in at least $t(q+1)+rm-W_\pi$ points. Subtracting
\eqref{eq:jet-height} from this lower bound gives
\begin{align*}
 &(r-1)(tQ+m)+Pt-(P+1)W_\pi-Pn-Prm\\
 &\qquad>\bigl[r(r-P-2t+1/2)-2Pt+1/2\bigr]m>0.
\end{align*}
Here we used $tQ>(r-2t+1/2)m$, $W_\pi\le2(t-1)m$ and $n<2m$.
Finally $r-P-2t+1/2\ge(p-1)(p-2)+1/2>2$ and $Pt<r$.
Hence $\mathcal W$ vanishes identically.

\medskip\noindent\textbf{4. From one direction to all directions.}
Replace $s$ by $N^{[P]}V$ and $V^{[Q]}$ by $U^{[P]}$ in
$\mathcal W$. We obtain a quadratic in $V$ over $K^P$.
Its six monomials are independent by Lemma~\ref{lem:pbasis}(a).
Taking $P$th roots of the coefficients gives
\[
           \det(U,NY,dN(JD)Y)=0\quad\text{for all }Y .
\]

For a fixed constant vector $Y$ the linear form
\[
 Z\longmapsto\det(U,NY,dN(JZ)Y)
\]
therefore vanishes on $D$, and also on $V$ by definition.
Its coefficients are proportional to $V\times D$, whose entries
have no common zero on $T$ by the Wronskian argument.
By the second identity of \eqref{eq:jet-first}, the degree
$tQ/P$ of $U$ is at most $n+(r/P)m$. Thus the coefficient
triple of the linear form has degree
\[
 tQ/P+2n-t+W_\pi\le 3n+(r/P)m-t+W_\pi
 <(r/P+2t+4)m-t<t+rm,
\]
less than that of $V\times D$, since $r-r/P\ge p(p-1)>2t+4$. A nonzero
multiple would have at least the latter degree, so the form vanishes
identically.
We use a simple matrix observation twice. For $u\ne0$, a matrix $L$
with $\det(Y,u,LY)=0$ for every $Y$ has the form
$\alpha I+u\lambda^{\mathsf T}$. Taking $u=(0,0,1)$, comparison
of coefficients gives $L_{01}=L_{10}=L_{02}=L_{12}=0$ and
$L_{00}=L_{11}$. Vary $Y$ above and apply this observation to
$dN(JZ)N^{-1}$ with $u=U$. Since $J$ is generically invertible,
for \emph{every} derivation $\delta$ of $K$ over the constants,
\begin{equation}\label{eq:jet-rank}
 \delta N=\alpha_\delta N+U\lambda_\delta^{\mathsf T}.
\end{equation}

\medskip\noindent\textbf{5. Taking one more root.}
On our variable line take $a=(-\alpha,1,-\beta)$ and
$\ell=a^{[Q/P]}$, so $\ell U=0$. Multiplying \eqref{eq:jet-rank}
by $\ell$ shows that the ratios of the entries of $\ell N$ have
derivative zero along the line. Indeed, along it we differentiate
by $\partial_x+\alpha\partial_y$, keeping $\alpha,\beta$ constant.
Thus the projective row is a $p$th power by
Lemma~\ref{lem:pbasis}(a) in one variable.

Write $N_i$ for the image of $N$ under the embedding taking $s$ to $s_i$.
The rows $\ell N_i$ for the $t$ labels are distinct. With $V$
fixed, $\ell$ is a variable member of the pencil annihilating $U$,
since $\alpha$ is transcendental even over the splitting field.
By \eqref{eq:jet-first}, multiplication by $N_i$ maps the pencil
bijectively onto the pencil annihilating $s_i^{[r/P]}$.
Two distinct pencils have only one member in common. Thus at most
one choice of $\ell$ could cause coincidence for a given pair.

The projective row has degree at most $n$. After taking $p$th roots
its degree is at most $n/p$. In general, $t$ distinct points can be
separated by forms of degree $t-1$, by taking a product of one
linear form for each unwanted point. The squared determinant of
$t$ such general forms, evaluated at the roots of the rows, therefore
gives, by Lemma~\ref{lem:det-rule},
\[
 W_\pi\le2(t-1)n/p .
\]
Taking roots in the function field of $T$ preserves distinctness
and divides the degree by $p$. With Step 2 this gives
\[
 n\le\frac{m-t}{P-3/2-2(t-1)/p}<\frac{m}{P-7/2}.
\]

We now use also derivatives transverse to $T$. Let $a_0$ be an entry
of $\ell N$ nonzero at a general point of $T$, and take
$\delta=Jw$ for a constant vector $w$. On $T$ the columns of
\[
             a_0\,\delta N-\delta(a_0)N
\]
are proportional to $U$ by \eqref{eq:jet-rank}. We differentiate
before restricting, keeping $\ell$ constant, so that
$\delta(a_0)=\alpha_\delta a_0$ on $T$. Each column has degree
$2n+W_\pi-t$, since rescaling $N$ by a unit multiplies the expression
by its square. A nonzero column would imply
\[
 (r-2t+1/2)m/P<tQ/P\le 2n+W_\pi-t<4n<\frac{4m}{P-7/2}.
\]
This is impossible, since $4P/(P-7/2)\le40/3$ and
$r-2t+1/2\ge p^2-2p+5/2\ge35/2$.
Hence $\delta N$ is proportional to $N$ on $T$, so also in
$K$ by the embedding of Section~\ref{sec:weighted-spectral}.
Varying $w$ shows that all entry ratios have zero derivatives. Write $N\sim N_\ast^{[p]}$. In
\eqref{eq:jet-first} substitute this expression in the first
identity and take $p$th roots of the second, obtaining both
identities at $pP$.

\medskip\noindent\textbf{Conclusion.}
At $P=r$ put $M=N$ and $b=n$. Step 2 bounds every loss by $t$
and gives at least two zeros of the determinant for each positive
loss, counted along a general line. Thus $rb+t-m\le 3tb/2$.
Distinct labels give distinct projective matrices since
$s\sim M^{[r]}V$. Applied to these
points of $\PP^8$, Lemma~\ref{lem:det-rule} gives $W_\pi\le2(t-1)b$.
\end{proof}

\section[Ramification on simple lines]{Counting ramification on the lines of weight one}
\label{sec:global-polar}
Let $\Delta$ be the \emph{branch curve}, the union of the plane curves
over which some ramification index exceeds one. We count where a
simple arrangement line meets $\Delta$, keeping only ramification on
its own selected sheet. Two other sheets can come together without
contributing. Differentiating the product will account for all lines
of higher weight.

\guide{Why is there ramification?}
Otherwise the $t$ sheets of $T$ are unramified everywhere over
the variable line. Write $x$ for its parameter and take algebraically
closed constants. Choose a function $f$ outside the rational function
field in $x$ with no finite poles, by clearing denominators. Minimize
its largest pole order $d$ over infinity. Then $d>0$, since a function
without poles is constant. Differentiating in $x$ creates no finite
pole, and at each infinity the derivative is $-z^2\,d/dz$ for $z=1/x$.
Thus $f'$ is a polynomial in $x$ of degree at most $d-1$ by minimality.
It has no term of degree $ip-1$ by the one-variable basis expansion
in Lemma~\ref{lem:pbasis}. Hence $f'=P'$ for a polynomial $P$ of
degree at most $d$. Now $f-P=g^p$ by the same lemma. But $g$ still
lies outside the rational function field and has pole orders at
most $d/p$, a contradiction.

\subsection{A lower bound for the ramification met by simple lines}
In this count the constants are $\bar k=\overline{\F}_p$. This
matters in Appendix~\ref{app:multiple}, which uses that every element
of $\overline{\F}_p$ lies in a finite field. The plane polynomials and the sheets under consideration are
defined over this field. We use the variable line only to compute
degrees. To meet finitely many given curves transversely and avoid
a prescribed finite set of points, a general line over $\bar k$
suffices.

For each component $C$ of $\Delta$ and each curve $Z$ above $C$
on $\mathcal X$, let $j_Z$ be the ramification index and $f_Z$ the
degree over $C$. Thus each of the $f_Z$ points over a general point
of $C$ accounts for $j_Z$ sheets. Put
\[
 R_{\mathcal X}=\sum_Z(j_Z-1)Z,\qquad
 w_C=\sum_{Z\mid C}(j_Z-1)f_Z,\qquad
 W=\sum_C w_C\deg C=W_\pi>0 .
\]
Divisors are formal sums of curves, effective when all coefficients
are nonnegative. We compare them coefficient by coefficient.
Write $D\cdot E$ for the symmetric bilinear intersection count
of two divisors on the sheets. Then $R_{\mathcal X}\cdot H_0=W$
for the inverse image $H_0$ of a general line.
Let $Y$ be the sum of the selected curves $Y_L$ over
simple arrangement lines. By \eqref{eq:w-sheets} none occurs in
$R_{\mathcal X}$. We shall bound $R_{\mathcal X}\cdot Y$ twice.

\medskip\noindent\textbf{The intersection rules used below.}
A local equation $f$ for $nD$ over a plane point $v$ means that
$\Div f=nD$ along all curves above plane curves through $v$,
including those with coefficient zero.
We need three rules, proved in Proposition~\ref{prop:rules} of
Appendix~\ref{app:facts}.
\begin{itemize}
\item Distinct curves contribute nonnegative local counts, possibly
fractional. For a curve given by one local equation, count its zeros
on each branch of the other curve, as in the plane.
\item Adding the zeros minus the poles of a rational function leaves
intersection numbers unchanged.
\item $R_{\mathcal X}\cdot D\ge0$ for every effective $D$, even when
the two divisors share components.
\end{itemize}
The appendix shows that a positive multiple of each curve has
one equation locally. Thus we can always use the first rule and
divide by the multiplier. It also proves the stronger bound
$R_{\mathcal X}\cdot Z\ge (1-1/j_Z)f_Z\deg C$ by a trace
calculation.

\guide{How degrees enter the count.}
Let $A_{\mathcal X}$ be the zeros of a general linear form in $s$
and put $W_s=R_{\mathcal X}\cdot A_{\mathcal X}\ge0$.
If a nonzero expression homogeneous of degrees $a,b$ in $V,s$
has zero divisor $B'$ in local representatives, then
\[
                     R_{\mathcal X}\cdot B'=aW+bW_s.
\]
Indeed divide by the corresponding powers of general linear forms
in $V$ and $s$. The quotient is a rational function, so the second
rule applies. We use this calculation twice.

\begin{lemma}\label{lem:global-charge}
For the selected curves over the simple lines we have
\[
 \bigl(q+1-(t-1)Q-m\bigr)W\le R_{\mathcal X}\cdot Y .
\]
\end{lemma}
\begin{proof}
By \eqref{eq:selected-div}, the divisor $B_0$ of
$s^{[r]}\cdot F$ on $\mathcal X$ consists exactly of the selected curves
with their ramification indices. Thus $R_{\mathcal X}\cdot B_0=(q+1)W+rW_s$.

Write $M_i$ for the conjugate of $M$ under the embedding taking
$s$ to $s_i$. On the sheet with label $s_i$ put
\[
 \nabla_u\Gamma(V,s_i\times V^{[Q]})=s_i\,T_i .
\]
Differentiating the product leaves just the term in which the
$i$th factor was differentiated. Thus, up to a unit, $T_i$ is
the product of $\det(s_i,s_l,V^{[Q]})$ over $l\ne i$, using vectors
with no common factor at the curve under consideration.

No determinant in this product is identically zero. Otherwise
using $s_i\sim M_i^{[r]}V$ and comparing the six quadratic
monomials over $p$th powers as in Proposition~\ref{prop:jet}
gives, on taking $r$th roots,
\[
 \det(M_i Z,M_l Z,U)=0\quad\text{for all }Z,\qquad U=V^{[Q/r]} .
\]
Lemma~\ref{lem:pbasis}(a) applies in the separable splitting field.
The matrix observation in Step 4 of that proposition now gives
$M_l=\alpha M_i+U\lambda^{\mathsf T}$ with $\alpha\ne0$.
But $M_l s_l\sim U$, so $M_i s_l\sim U\sim M_i s_i$, impossible.

The gradient has degrees $m+(t-1)Q$ in $V$ and $t-1$ in $s_i$.
Divide by a unit coordinate of $s_i$ at each curve. This leaves
$T_i$ of degree $t-2$ in $s_i$, with no pole in these representatives.
Its zeros $B_1$ therefore satisfy
\[
             R_{\mathcal X}\cdot B_1=(m+(t-1)Q)W+(t-2)W_s .
\]

We claim $B_0\le Y+B_1$. Consider a selected curve $Z$ of index $j$
over an arrangement line of weight $w\ge2$. For $j=1$ another
selected label makes one determinant vanish, since both labels
and $V^{[Q]}$ lie on the same line on reduction. All orders are
nonnegative, so the integral order of their product on this sheet
is at least one.

For $j>1$ take the local parameter $z$ with $x=z^j$ at a general
point. Use a primitive matrix $M(z)$. The $j$ conjugates $M(\zeta z)$
agree modulo $z$, so all triples $M(\zeta z)^{[r]}V$ agree modulo
$z^r$. Their common least order $\ell$ is at most $j$ by Step 2
of Proposition~\ref{prop:jet}. After dividing each by $z^\ell$
we have primitive triples agreeing modulo $z^{r-\ell}$. Thus the
$j-1$ other labels of this block alone give
\[
 \ord_Z B_1\ge(j-1)(r-\ell)\ge(j-1)(r-j)\ge j .
\]
This covers the whole multiplicity in $B_0$. Intersecting with
$R_{\mathcal X}$ gives
\[
 (q+1-(t-1)Q-m)W+(r-t+2)W_s\le R_{\mathcal X}\cdot Y .
\]
The second term on the left is nonnegative.
\end{proof}

\subsection{The contribution of one simple line}
A rational function in the plane is \emph{regular} at $v$ if it
can be written with denominator nonzero at $v$. An element of $K$
is \emph{integral} over a ring if it satisfies a monic polynomial
over that ring. We call it \emph{regular over $v$} if it is integral
over the ring of functions regular at $v$. The order test in
Appendix~\ref{app:bases} says equivalently that it has no pole on
any curve above a plane curve through $v$.

Each $Y_L$ has the same one-variable function field as $L$, by
\eqref{eq:w-sheets}. Thus its branches correspond one to one to
the points of $L$, including at specializations. Indeed an element
of that field satisfying a monic equation regular at a point of
$L$ cannot have a pole there.

\guide{Which labels belong together at $v$?}
Fix a source point $v$ and choose local parameters $x,y$.
A \emph{group at $v$} consists of one label and all its conjugates
over the fraction field of $\bar k[[x,y]]$. The $t$ labels split into
such groups, one for each point of $\mathcal X$ over $v$.
A point over $v$ means a simultaneous specialization of the
integral elements of $K$ at $v$. The trace matrix of a field basis
$b_1,\ldots,b_t$ is $(\operatorname{Tr}(b_i b_j))_{i,j}$.
Appendix~\ref{app:formal} proves the correspondence by using this
matrix to pass from polynomials to series. A group has a single specialization since
two different residual roots of a minimal polynomial would give
two coprime factors that lift to series.

Write $S_v^{\rm ram}$ for the number of simple lines through $v$
whose selected curves meet $R_{\mathcal X}$ over $v$. Call a group \emph{active}
if its point lies on $R_{\mathcal X}$ and on such a selected curve.
Every active group has size at least two, since a degree-one
extension has no ramification.

Each group gives a product of auxiliary linear forms over
$\bar k[[x,y]]$ after clearing denominators and removing common
factors. These primitive products multiply to $\Gamma$ up to a unit
by Gauss's lemma. Indeed common coefficient zeros of $\Gamma$ are
isolated, so even locally no curve divides all coefficients.
After coefficient powering and substitution of $F$, they partition
the linear factors of $R$ through $v$, with multiplicity.
The group containing the point of $Y_L$ receives the factor of
a simple line $L$ through $v$. To see this, restrict at the generic
point of $L$ in the power series ring. The sheet on $Y_L$ is
selected there, so its group product vanishes after substitution
by \eqref{eq:selected-div}. Simplicity leaves no second copy for
any other group.

There are no active groups at a nonrational point of a simple line.
Here $R$ has a simple zero, since two rational lines meet at a
rational point. Hence $\Gamma(v,u)$ is nonzero, as a common zero
of its coefficients would give order at least $r$. Normalize the
linear factors to have value one at a constant $u_*$ for which
$\Gamma(v,u_*)\ne0$. Their entries are integral by the monic
equations obtained from $\Gamma(V,zu_*+u)$ with $u$ a coordinate
vector, after division by the leading coefficient. All labels in
one group then have the same specialization at $v$, since the group
corresponds to one point. If it is active, at least two factors
of the specialized powered product vanish at $F(v)$. Every first
derivative of $R$ vanishes there, since coefficient powers have
zero derivative. This contradicts simplicity.

\guide{Transverse lines and a possible tangent.}
Fix a rational point $v$ of $\Delta$. Let $C$ now be one local
branch. Its multiplicity $\mu$ is the smaller of the orders of the
centred coordinates $x,y$ on the branch, equivalently the order of
a general line through $v$. Over the Laurent series field of this
branch the defining polynomial of the residue extension of degree
$f_Z$ has one irreducible factor for each branch $\xi$ of $Z$
above $C$. The degrees of these \emph{residue factors} sum to $f_Z$.

For $Z\ne Y_L$, take a local equation $f$ for $nY_L$ over $v$,
$n>0$. Put $I_\xi(Z,Y_L)=\ord_\xi(f|_Z)/n$, where $f|_Z$ is the
residue of $f$ on $Z$. In the next two formulas $(Z\cdot Y_L)_v$
means the sum of these terms over the branches $\xi$ above $C$
as in Appendix~\ref{app:formal}. If we specify groups, retain only
their branches and count only the corresponding factor degrees
in $f_Z$. Write $I_v(C,L)$ for the
order of the equation of $L$ in a parameter of this branch. If $C\ne L$, we have
\begin{equation}\label{eq:transverse12}
 \sum_{Z\mid C,\ j_Z>1} j_Z (Z\cdot Y_L)_v\le I_v(C,L).
\end{equation}
This is the norm calculation \eqref{eq:branch-norm} with the
unramified terms omitted. Equivalently, the equation of $C$
on $Y_L$ counts all the curves above $C$ with their indices.
This estimate is useful for transverse lines, where $I_v(C,L)=\mu$.
For the one possible tangent, even if $C=L$, we use
\begin{equation}\label{eq:tangent-refined}
 \sum_{Z\mid C,\ j_Z>1}(j_Z-1)(Z\cdot Y_L)_v\le w_C k_v \mu .
\end{equation}
Here $w_C$ is computed on the branch by the same rule as before.

To prove this, \eqref{eq:transverse12} suffices unless $C=L$ or
$I_v(C,L)>k_v\mu$. Write $L:a\cdot V=0$,
$\bar a=a^{[Q]}$, and take a general constant vector $b_0$.
Set $P(z)=\Gamma(V,\bar a+zb_0)$. On $L$ the order of $P'(0)$
is at most $k_v$. Indeed, it is a general constant linear
combination of the two coefficients of $G_L$, while $f_L$ of
\eqref{eq:line} uses a particular combination with regular
coefficients. The order on $C$ is therefore at most $k_v\mu$.
For $C=L$ or $k_v=0$ this is immediate. Otherwise take $L:x=0$
and a parameter $y$ along $L$. On $C$ we have $\ord y=\mu$ and
$\ord x>k_v\mu$, so terms divisible by $x$ cannot change the
first nonzero term.

To relate the derivative to the intersection write
\[
 P(z)=\sum p_j z^j=p_t\prod_i(z+r_i),\qquad
 r_i=\frac{s_i\cdot\bar a}{s_i\cdot b_0},\qquad f_i=p_t r_i .
\]
On the sheet labelled $i$ the function $f_i$ is regular since
\[
 \prod_i(\Xi+f_i)=\Xi^t+\sum_{j=1}^t p_{t-j}p_t^{j-1}\Xi^{t-j}
\]
is monic with regular coefficients. It vanishes on $Y_L$.
First reduce at the general point of $C$. An index-$j$ block
gives $j$ identical ratios after reduction, since its conjugates
are obtained by multiplying a transverse parameter by $j$th
roots of unity. Next take orders along the chosen branch of $C$,
in a common extension for the reduced labels. Cancel common powers
in each reduced triple. We can choose $b_0$ so that every denominator
is a unit, since only finitely many triples are involved. Thus every
$r_i$ has nonnegative order on this branch.

For a ramified label $i$, every term of
$p_1=p_t\sum_l\prod_{a\ne l}r_a$ contains at least one copy of
its ratio $r_i$, even when $l=i$. Hence $f_i$ is nonzero on $Z$
since $p_1$ is, and $p_1/f_i$ has no pole on the branch.
Thus $\ord(f_i)\le\ord(p_1)$ in the common field.
If $f$ defines $nY_L$ locally, then $f_i^n/f$ is regular by the
order test. Thus the zeros of $f_i$ on $Z$ bound the intersection
with $Y_L$.
Passing to orders on the branches of $Z$ above this one branch
multiplies the bound by $f_Z$, by the one-variable degree formula. This proves
\eqref{eq:tangent-refined}. The same bound holds for any subset of
the ramified $Z$'s, with $w_C$ replaced by the corresponding sum
of $(j_Z-1)f_Z$. In the transverse estimate any nonempty such
sum is at least one.

\subsection{The size of an active group}
The following estimate is needed where a component of $\Delta$
passes smoothly through $v$, even if it meets another component
there. Write $I_v(C,C')$ for local intersection multiplicity.
For smooth $C$ this is just the order of the equation of $C'$
on $C$.

\begin{lemma}\label{lem:node-inertia}
Let $C$ be a component of $\Delta$ smooth at a rational point $v$.
Put $\Lambda_v=\sum_{C'\ne C} w_{C'} I_v(C,C')$. If $d_\alpha$ are the
sizes of the active groups, then
\[
 \sum_\alpha (d_\alpha-1)\le \Lambda_v .
\]
\end{lemma}
\begin{proof}
Use formal coordinates $x,y$ with $C:x=0$. Substitute $x=u^\nu$
where $\nu$ is prime to $p$ and divisible by all ramification indices
over $C$. This removes ramification at the generic point of $C$. Indeed, after
separating the residue conjugates, the transverse parameter has
the form $x=z^j$ as in Section~\ref{sec:weighted-spectral}. The equation $z^j=u^\nu$
now has $j$ distinct solutions in powers of $u$.

\guide{An active group cannot split under this substitution.}
Otherwise its field would have a nontrivial intersection with the
cyclic extension obtained by adjoining $u$, hence would contain
$z$ with $z^j=x$, $1<j\mid\nu$. Over this intermediate field
take the product of the linear forms belonging to its embeddings
with one prescribed value of $z$. Choose a primitive representative
over $\bar k[[z,y]]$. Its $j$ conjugates multiply to the original
group product up to a unit by Gauss's lemma. Indeed the original
coefficients have no common curve, so their ideal (all power series
linear combinations of them) contains powers of $x$ and $y$, hence
powers of $z$ and $y$ after substitution.
Write the chosen representative as
$\sum_{i=0}^{j-1}z^i P_i$, with the coefficients of $P_i$
in $\bar k[[x,y]]$.

Power the coefficients and substitute $F$. The terms now have orders
\[
             ir/j+\ord_v P_i^{[r]}(V,F).
\]
Here we give $z$ weight $1/j$ and $y$ weight one, so ordinary
order downstairs is unchanged. The finite values have distinct
fractional parts, since $p\nmid j$. If $i$ gives the minimum,
multiplication over the $j$ conjugates gives initial form
\[
         \operatorname{in}(x)^{ir}
         \bigl(\operatorname{in}(P_i^{[r]}(V,F))\bigr)^j
\]
up to a nonzero constant. The notation $\operatorname{in}$ means
the lowest homogeneous part at $v$. This divides the initial form
of $R$. Every line weight is $<r$, so $i=0$. The group then gives
only repeated directions, whereas an active group contains a
simple line.

\guide{Counting the remaining ramification by a determinant.}
After adjoining $u$, each active group therefore gives a field of
the same degree $d_\alpha$ over the fraction field of
$A=\bar k[[u,y]]$. Write $B$ for the elements of this field integral
over $A$. Put $d=d_\alpha$.
The basis argument in Appendix~\ref{app:bases} gives an $A$-basis
$b_1,\ldots,b_d$ of $B$. Thus each element of $B$ is a unique
linear combination of the $b_i$ with coefficients in $A$.
In particular we may take the determinant
of the matrix $(\operatorname{Tr}(b_i b_j))$. Along each irreducible
series its order is $\sum_Z(j_Z-1)f_Z$ by \eqref{eq:trace-dual}
and the calculation following it.

There is no factor $u$ in the determinant. Away from $u=0$ adjoining
a root of $u^\nu=x$ only separates residue factors, since the derivative
$\nu u^{\nu-1}$ is a unit there. Thus each index is unchanged and the
residue degrees sum to the original one over each new branch.
As in Appendix~\ref{app:formal}, reduced algebraic curves have
distinct formal branches. For the same reason as above, each
$g_{C'}(u^\nu,y)$ is squarefree and different $C'$ give coprime series,
since adjoining $u$ ramifies only along $u=0$, and $C'\ne C$. Consequently the product of the determinants
for the active groups divides, up to a unit,
$\prod_{C'\ne C}g_{C'}(u^\nu,y)^{w_{C'}}$ where $g_{C'}=0$ defines
$C'$ locally. Setting $u=0$ gives order at most $\Lambda_v$ in $y$.
There is no factor $\nu$ in this order.

At $u=y=0$ the trace matrix has rank one. Indeed for any $b\in B$
its monic minimal polynomial has coefficients in $A$. Its reduction
has a single root, since two coprime factors would lift by the
calculation in Section~\ref{tests}, correcting one homogeneous
degree at a time in $u,y$. Thus all conjugates of $b$ have the same
residue. Equivalently $\operatorname{Tr}(b^2)=\operatorname{Tr}(b)^2/d$
at the origin. Polarizing gives rank one since $d,p$ are coprime
and $p$ is odd. After constant row operations all
but one row vanish at the origin. Setting $u=0$ shows that its
determinant is divisible by $y^{d_\alpha-1}$. Multiplying over
the active groups proves the assertion.
\end{proof}

In particular, at a smooth rational point of $\Delta$ the
right hand side is zero. Every active group would have size at
least two, so there is none. We have reduced the entire count
$R_{\mathcal X}\cdot Y$ to singular rational points of $\Delta$.

\section[Directions at singular points]{Counting directions at singular points}\label{sec:slopes}
To bound $R_{\mathcal X}\cdot Y$ from above, we need two numbers
at a singular rational point $v$, the number $S_v^{\rm ram}$ of
contributing simple lines and the excess $k_v$. We bound both by
the order of a single plane polynomial obtained from $\det M$.

\subsection{Two polynomials from the matrix}
Write $M_i$ for the conjugate matrices. Using nine indeterminates
$U_{ab}$, form the product
\[
 \Psi(V,U)=\gamma\prod_{i=1}^{t}\langle M_i,U\rangle,\qquad
 H=H_M=\gamma^3\prod_{i=1}^{t}\det M_i ,
\]
where the pairing is the sum of the nine entrywise products.
Give all matrices value one under the same general linear
functional. Clear denominators in the product, homogenize in $V$
and remove any common factor of the coefficients in $U$. Rescaling a matrix
changes $\gamma$ inversely, so $H$ is independent of the choices
up to a constant. Both expressions are invariant under permutations
of the labels. The change of coordinates in Step 3 of
Proposition~\ref{prop:jet} works also at $P=r$, so a rational
change of coordinates preserves the orders used below.

We have $\deg_V\Psi=b$ by the same product calculation as for
$\deg_T s$ in \eqref{eq:w-basic-intersections}. On the variable line
a general constant $U$ counts the zeros of a linear combination of
matrix entries on $T$. At each curve, normalize each matrix to have
a unit entry and no poles. Then $\gamma$ is a unit by primitivity
and Gauss's lemma. Hence $H$ has no denominator and has degree $3b$
by homogeneity.

Substitute $U_{ab}=u_aV_b$ in $\Psi^{[r]}$. Since $s_i\sim M_i^{[r]}V$,
\begin{equation}\label{eq:matrixsub}
 \gamma^r\prod_i (u\cdot M_i^{[r]}V)= E(V)\Gamma(V,u),
\end{equation}
where $E$ is polynomial by primitivity of $\Gamma$, of degree $rb+t-m$.
If $\ell_Z$ is the order cancelled from $M^{[r]}V$ on $Z$ above $C$, then
\[
 \ord_C E=\sum_{Z\mid C} f_Z\ell_Z,\qquad
 \ord_C H_M=\sum_{Z\mid C} f_Z\ord_Z\det M .
\]
In each sum the $j_Z$ conjugates cancel the denominator $j_Z$
in passing to orders downstairs. By Step 2 of Proposition~\ref{prop:jet},
a positive loss is at most $t$ and costs at least two determinant zeros. Hence
\begin{equation}\label{eq:divloss}
 0\le \Div E\le(t/2)\Div H_M .
\end{equation}
Put $a_v=\ord_v E$, $h_v=\ord_v H_M$ and let $u_v$ be the least
order at $v$ of the coefficients of $\Psi$ in $U$.

\subsection{Detecting a simple direction by the determinant}
\begin{lemma}\label{lem:initial-slope}
At every singular rational point $v$ with $S_v^{\rm ram}>0$,
\begin{align}
 S_v^{\rm ram}+r a_v&\le \left(\frac{r^2}{2}+\frac{t(r+1)}4\right)h_v,
 \label{eq:slope-bound}\\
 k_v+a_v&\le(r/2+t/4)h_v .\label{eq:k-bound}
\end{align}
\end{lemma}
\begin{proof}
Take rational coordinates with $v=(0,0,1)$, and substitute
$V=(z,\lambda z,1)$ with $\lambda$ transcendental. The order in
$z$ is the usual order at $v$. This embeds the fraction field of
$\bar k[[x,y]]$ in $\bar k(\lambda)((z))$. Thus any group at $v$
may split further. Before extending the constants, a label generates
an extension of degree at most $t$, so its residue field has degree
at most $t<p$ over $\bar k(\lambda)$ and is separable.
Now allow fractional powers for the labels. Over the algebraic
closure of $\bar k(\lambda)$ each group at $v$ splits into one or
more sets of conjugate expansions, called \emph{local cycles}.
In a cycle of length $j$ the conjugates are obtained by replacing
$z^{1/j}$ by $\zeta z^{1/j}$, $\zeta^j=1$. Indeed the degree of the
splitting field is prime to $p$, and a local parameter can absorb
the $j$th root of a unit as in Section~\ref{sec:weighted-spectral}.

Normalize each matrix $M_i$ to have least entry order zero.
Let $\nu_i$ be the least order in its first two rows, and $\alpha_i$
the least order in the first two entries of $M_i^{[r]}V$. Then
\[
 \ord\det M_i\ge2\nu_i,\qquad \alpha_i\le1+r\nu_i .
\]
Indeed if an entry of order $\nu_i$ occurs in the last column of
these rows, then $\alpha_i=r\nu_i$. Otherwise the first two columns
give order $1+r\nu_i$, since $r/j>1$. Their leading terms cannot
cancel. The ratio of any two entries of the same order has residue
in the residue field just described, in which $\lambda$ cannot
be a $p$th power.

By Gauss's lemma $\ord\gamma=u_v$. Use \eqref{eq:matrixsub} with
$u_2=0$ and recall \eqref{local}. This gives
\[
 h_v\ge3u_v+2\sum_i\nu_i,\qquad
 k_v+a_v=ru_v+\sum_i\alpha_i\le t+\tfrac r2(h_v-u_v).
\]
Since $S_v^{\rm ram}\le t+rk_v$, both estimates follow at once
if $u_v\ge1$, using $(r+1)t\le r^2/2$, which holds as $r\ge3t+1$. When $u_v=0$ it suffices
to prove $h_v\ge4$.

\guide{A group giving a simple direction.}
Choose an active group of size $d\ge2$. As $u_v=0$, take $U_*$
with $\Psi(v,U_*)\ne0$ and normalize all matrices by
$\langle M_i,U_*\rangle=1$. For a matrix unit $\mathsf E$ the entries
$\langle M_i,\mathsf E\rangle$ are roots of the monic polynomial
$\Psi(V,\Xi U_*-\mathsf E)/\Psi(V,U_*)$ in $\Xi$. They are thus integral
at $v$ and have the same specialization $M_0$ in this group.

For each of the $d$ labels divide the first two entries of $M_i^{[r]}V$
by one of least order and take the resulting projective pair at
$z=0$. We claim that these pairs cannot all be equal.
Indeed take the primitive auxiliary product for this group from
Section~\ref{sec:global-polar}, set $u_2=0$ and let $G(x,y;u_0,u_1)$
be the lowest homogeneous part in $x,y$. The evaluated product
divides $R$ up to a unit, so its order is below $q$. Its initial
form is $G^{[r]}(x,y;y,-x)$ by the calculation in
\eqref{local}. Thus the coefficients of $G$ have no common
nonconstant factor in $x,y$, since every direction has weight $<r$.
At the generic slope $(1,\lambda)$ the binary form $G$ is, up to scale,
the product of the linear forms given by the $d$ pairs, by reduction
of the product. If the pairs agree, their common ratio belongs to
$\bar k(\lambda)$, as one sees from the first two coefficients
of a $d$th power with $d<p$. Clear denominators in the common pair
and homogenize. By primitivity and Gauss's lemma $G$ itself is
then a $d$th power up to a constant. Every direction it gives is
repeated, whereas this group contains a simple line.

Consequently the first two rows of $M_0$ vanish. Otherwise the
common pair would be given by the first two entries of the last
column of $M_0^{[r]}$ if either is nonzero, and by its upper left
block applied to $(1,\lambda)$ otherwise. Indeed each cycle has length $j\le d$, so the changes in the
normalized entries have order at least $1/j$ and hence order greater
than one after powering.

Thus every local cycle of length $j$ in this group has $\nu_i\ge1/j$
for its $j$ labels. There must be at least two cycles. In a single
cycle the leading pairs agree, since replacing $z^{1/j}$ by
$\zeta z^{1/j}$ multiplies terms of the same order by the same
scalar. Hence $\sum_i\nu_i\ge2$ and $h_v\ge4$, as required.
\end{proof}

\subsection{Summing the local bounds by B\'ezout}
For each branch component $C$ put
\[
 \beta_C=\max_{Z\mid C}(1-1/j_Z),\qquad
 w'_C=\frac{2w_C}{w_C+1},\qquad W'=\sum_C w'_C\deg C .
\]
We have $1\le w_C\le t-1$ and $2\beta_C\le w'_C\le w_C$,
since $j_Z\le w_C+1$. The two weights reflect our two estimates
for a simple line. Dividing by $j_Z$ in \eqref{eq:transverse12}
costs only the largest ratio $(j_Z-1)/j_Z$, while
\eqref{eq:tangent-refined} uses their ramification sum.

At a singular rational point $v$ write $C_i$ for the local branches
of $\Delta$ and $\mu_i$ for their multiplicities. In computing
$w_i^*,\beta_i^*$ by the rules for $w_C,\beta_C$ keep only
active groups, taking zero if there are none. These quantities
are at most $w_C,\beta_C$ on the component containing $C_i$.
This follows from the calculation of residue degrees in Appendix~\ref{app:formal}.
Write
\[
 \mu_{\beta,v}^*=\sum_i\beta_i^*\mu_i,\qquad
 \mu_{w,v}^*=\sum_i w_i^*\mu_i .
\]
Then \eqref{eq:transverse12} and \eqref{eq:tangent-refined}
show that
\begin{equation}\label{eq:node-local}
 (R_{\mathcal X}\cdot Y)_v\le
 S_v^{\rm ram}\mu_{\beta,v}^*+ k_v\mu_{w,v}^* .
\end{equation}
For each branch every transverse line costs at most
$\beta_i^*\mu_i$, and at most one simple line is tangent,
including the case of equality with the branch.

When the two curves to be counted share a component,
we must count its contribution separately. At smooth points
of this component the cost can be assigned entirely to its
intersections with other components by Lemma~\ref{lem:node-inertia}.

\begin{lemma}\label{lem:weighted-node-sums}
Let $J$ be a plane curve of degree $b_J$, allowing nonnegative
rational weights on its components, with multiplicities
$\rho_v=\operatorname{mult}_vJ$. Summing over the singular
rational points of $\Delta$, we have
\[
 \sum_v \rho_v\mu_{\beta,v}^*\le b_J W',\qquad
 \sum_v \rho_v\mu_{w,v}^*\le 2 b_J W .
\]
\end{lemma}
\begin{proof}
By linearity take $J$ irreducible. If it is outside $\Delta$,
intersect with the branch curves of weights $w'_C$ and $w_C$.
Suppose $J=C$ is a component of $\Delta$. At singular points
of $C$, with $l=\operatorname{mult}_v C\ge2$, its own branches
contribute at most
\[
 \beta_C l^2\le w'_C l(l-1),\qquad
 w_C l^2\le 2 w_C l(l-1).
\]
A general polar of $C$ bounds the sum of $l(l-1)$ by
$\deg C(\deg C-1)$. Terms involving other components $C'$
are bounded by $w'_{C'} I_v(C,C')$ and $w_{C'} I_v(C,C')$,
respectively.

At a smooth point of $C$ singular on $\Delta$, $\Lambda_v\ge1$.
Write $\Lambda'_v=\sum_{C'\ne C}w'_{C'}I_v(C,C')$. Each contributing
$w_{C'}$ is at most $\Lambda_v$, so $\Lambda'_v\ge2\Lambda_v/(\Lambda_v+1)$.
A group of size $d_\alpha$ has ramification weight over $C$
at most $d_\alpha-1$. Lemma~\ref{lem:node-inertia} therefore
bounds the active weight on $C$ by $\Lambda_v$, and the largest
active index by $\Lambda_v+1$. Adding the other branches gives
\[
 \mu_{\beta,v}^*\le \Lambda_v/(\Lambda_v+1)+\Lambda'_v/2\le \Lambda'_v,\qquad
 \mu_{w,v}^*\le 2\Lambda_v.
\]
Thus all terms at these smooth points are counted by the
intersections with other components. B\'ezout gives the result.
\end{proof}

\subsection{The numerical contradiction}
By Proposition~\ref{prop:jet}, $0<W\le2(t-1)b$. Put
\[
 \omega=\frac{\deg E}{b}=\frac{rb+t-m}{b},\qquad
  \psi=1-W'/W\in[0,1).
\]
A large loss $\omega b$ in the matrix substitution forces a loss in the
reverse substitution too.

Let $\vartheta b$ be the degree on $T$ of the common zeros of the
two-row minors of $M$, counted with their least order. We have
\begin{equation}\label{eq:adj-loss}
 0\le \vartheta\le3/2,\qquad 0\le \omega\le t\vartheta,\qquad \omega\le2\vartheta+3(t-1)\psi .
\end{equation}
Indeed, for a primitive matrix along a curve $Z$ above $C$, let
$a_Z$ be the least order of these minors. Clear the row and
column of a unit entry. All four entries of the remaining square
have order at least $a_Z$. Thus $2a_Z\le\ord_Z\det M$ and summing
gives $2\vartheta b\le3b$. A positive loss $\ell_Z$ forces rank one,
hence $a_Z\ge1$, and is at most $j_Z$ by Proposition~\ref{prop:jet}.
Thus $\ell_Z\le ta_Z$ and $\ell_Z\le2a_Z+\max(j_Z-2,0)$.
For each branch component
\[
 \sum_{Z\mid C} f_Z\max(j_Z-2,0)\le w_C-1\le\tfrac32(w_C-w'_C).
\]
The last inequality is immediate for $w_C=1$ and follows from
$w'_C=2w_C/(w_C+1)$ for $w_C\ge2$. Summing gives
$(\omega-2\vartheta)b\le\tfrac32(W-W')\le3(t-1)\psi b$, proving \eqref{eq:adj-loss}.

Now $s\sim(\operatorname{adj}M)V^{[Q/r]}$. On the inverse
image of a general line the right side has degree $2b+tQ/r$
before removing common zeros, of which at least $\vartheta b$ occur.
Consequently
\begin{equation}\label{eq:adj-height}
 m=(r-\omega)b+t\le (2-\vartheta)b+tQ/r,\qquad
 b\le\frac{tQ}{r(r-2+\vartheta-\omega)} .
\end{equation}
The denominator is positive by $\omega\le3t/2$.

Put $\Omega=3r^2/2+3t(r+1)/4$. The two weighted plane curves
\[
  \frac{\Omega}3\Div H_M-r\Div E,\qquad
  \left(\frac r2+\frac t4\right)\Div H_M-\Div E
\]
have nonnegative coefficients by \eqref{eq:divloss}.
Their multiplicities bound $S_v^{\rm ram}$ and $k_v$ respectively
where needed, by Lemma~\ref{lem:initial-slope}.
Use them in that order in Lemma~\ref{lem:weighted-node-sums}.
By \eqref{eq:node-local} and $W'=(1-\psi)W$ we get
\[
 R_{\mathcal X}\cdot Y\le b W\left[
 (1-\psi)(\Omega-r\omega)+3(r+t/2)-2\omega\right].
\]
Lemma~\ref{lem:global-charge} now gives
\begin{equation}\label{eq:linear-final}
 q<(t-1)Q+m+
 b\left[(1-\psi)(\Omega-r\omega)+3(r+t/2)-2\omega\right].
\end{equation}
Insert the upper bounds for $m$ and $b$ from \eqref{eq:adj-height}.
The multiplier of $b$ after bounding $m$ is positive since
$\vartheta\le3/2$, $\omega\le3t/2$ and $r\ge3t+1$.
Since $q=rQ$ and $r(r-t+1)-t=(r-t)(r+1)$, this forces
\begin{align*}
 \mathcal F={}&(r-t)(r+1)(r-2+\vartheta-\omega)\\
 &-t\left[2-\vartheta+(1-\psi)(\Omega-r\omega)+3(r+t/2)-2\omega\right]<0.
\end{align*}

It suffices to check the smallest possible $r$. Indeed, keep
$\vartheta,\omega,\psi$ fixed, write $r=3t+1+\varepsilon$ with $\varepsilon\ge0$, and use
$0\le\omega\le3t/2$. Since $\Omega'-\omega>0$ and $0\le\psi<1$,
\begin{align*}
 \mathcal F'(r)&\ge (2r-t+1)(r-2-3t/2)+(r-t)(r+1)
                  -t(3r+3t/4+3)\\
 &=15t^2/4+t/2-1+(10t+4)\varepsilon+3\varepsilon^2>0.
\end{align*}
At $r=3t+1$ use $\vartheta\ge (\omega-3(t-1)\psi)/2$, since $\mathcal F$
increases with $\vartheta$. Collecting terms gives
\begin{align*}
 4\mathcal F(3t+1)\ge{}&
 9t^3-24t^2-30t-20+4\bigl(3+3(t-1)\psi-\omega\bigr)\\
 &+\psi\bigl[3(3t^3+8t^2+10t+8)+4t(3t+1)(3t/2-\omega)\bigr].
\end{align*}
Both brackets are nonnegative by \eqref{eq:adj-loss}. The cubic
in the first line is $52+210a+84a^2+9a^3$ for $a=t-4$, so is
positive for $t\ge4$. For $t=3$ it is $-83$, but then $r\ge11$
since $10$ is not a prime power, and $4\mathcal F'(r)\ge137$.
In all cases $\mathcal F(r)>0$, the required contradiction.

\section[Conclusion]{Putting the pieces together}\label{conclusion}
An irreducible obstruction is impossible. Section~\ref{sec:ternary}
excludes it for $t=2$. For $t\ge3$, Sections~\ref{tests}--\ref{sec:jet}
produce the matrix of Proposition~\ref{prop:jet}, leading to the
incompatible counts in Sections~\ref{sec:global-polar} and~\ref{sec:slopes}.

Induction by Lemmas~\ref{lem:fssw} and~\ref{lem:reduce} therefore
gives ordinary minimal summands with all line sizes $1\bmod r$.
Proposition~\ref{prop:unique} gives uniqueness, and
Lemma~\ref{lem:reduce} the size bound. Thus $e(B_i)\ge e$ for every $i$.
For every line $\ell$,
\[
 n_\ell-t=\sum_{i=1}^t\bigl(|\ell\cap B_i|-1\bigr).
\]
If $e<h$ and $e(B_i)>e$ for every $i$, then $n_\ell\equiv t\pmod{p^{e+1}}$
for every line $\ell$, contrary to the choice of $e$.
Thus $e=\min_i e(B_i)$. A line has exponent $h$. For completeness
we give a short proof of the remaining one-fold fact
\cite[Corollary 4.18]{Sziklai} in the notation of this paper.

\guide{Why the exponent of an ordinary summand divides $h$.}
Take a summand other than a line. Use its own parameters
$t=1,c,r,Q,m$ in Sections~\ref{moments} and~\ref{normal}. Here
$c>0$, $2m<Q$ and $\Gamma=s(V)\cdot u$. Some minor $\mathcal M$ of the
two rows $s,\partial s$ for some coordinate derivative $\partial$
is nonzero. Otherwise all ratios are $p$th powers, contrary to
the maximality of $r$ as after Lemma~\ref{lem:reduce}.
The degree of $\mathcal M$ is $2m-1$. At $k_v\ge2$ both rows evaluated
at $v$ annihilate $\lambda_v$ by \eqref{local}, so $\mathcal M(v)=0$.
Here the two affine derivatives suffice, since Euler's identity gives
the radial derivative as $m s(v)$.

If there were no $k_v=1$, all positive excess would lie on $\mathcal M$.
Remove the arrangement lines dividing $\mathcal M$, of total degree $a$
with multiplicities. Use \eqref{eq:line} on these lines and
B\'ezout with $R$ on the rest, where each point contributes
at least $1+rk_v$. We would have
\[
 Q+m(q+1)\le a(Q+m)+(2m-1-a)(Q+m+1/r)
 < m(q+1)+Q ,
\]
since $2m(Q+m+1/r)<m(q+1)$ by $2m<Q$ and $r\ge3$.
Thus some $k_v=1$. Take $v=(0,0,1)$ and put $Z=1$. The lowest
homogeneous part of $R$ is a product of $r+1$ distinct rational
linear forms. By \eqref{NF} it lies in the span of
$X^{r+1},X^rY,XY^r,Y^{r+1}$. This space is invariant under a
rational linear change of coordinates. Sending three roots to
$0,1,\infty$ leaves only a scalar multiple of $X^rY-XY^r$.
Hence $\F_r\subseteq\F_q$, proving the divisibility and
Theorem~\ref{main}.

\guide{Scope of the bound.}
For $t\ge3$, three steps explain the bound $r=p^e\ge3t+1$, namely
the inequality $3Qt<q$ in Section~\ref{sec:large-dual},
the endpoint $p=3t+1$ of \eqref{eq:wr-bound} in Section~\ref{sec:square},
and the estimates beginning with Lemma~\ref{lem:initial-slope} in
Section~\ref{sec:slopes}. In
Section~\ref{sec:large-dual} the hypothesis is forced by the method.
For $p<3t$ and $m\ge2$,
\[
 P(u,V)=(u^{[p]}\cdot V)\,u_0^{3t-p}V_2^{3m-5}
\]
has the required bidegree $(3t,3m-4)$ and $P^{[Q]}(u,F(u))=0$.
Yet the substitution with $\epsilon^2=0$ gives $-\epsilon g$.
The degree information alone therefore cannot force the curvature
identity. The optimal uniform bound remains open.

\section[The size gap]{A gap in the possible sizes}\label{sec:gap}
We now prove Theorem~\ref{thm:gap}. Fix a power $r$ of $p$ dividing
$q$ with $r\ge3t+1$ and $n_v\equiv t\pmod r$ for every line $v$.
The argument has two parts. A weighted average finds a line of positive
excess with few distinct support points. The powers in the R\'edei
polynomial force many distinct points on this very line.

\begin{proof}[Proof of Theorem~\ref{thm:gap}]
Write $|B|=t(q+1)+c\le(r-1)q+t<q^2$. An exterior pencil gives
$r\mid c$, so $2c<q$ implies $2c\le q-r$. Suppose, to the contrary,
that
\[
 \frac12\le x=\frac cq\le r-t-1 .
\]
A line entirely in the support has weight at least $q+t$ by congruence.
For $t=1$ such a line gives $c=0$ by minimality. For $t>1$ removing
one copy leaves a $(t-1)$-fold blocking set with the same $c$ and the
corresponding congruence. It is minimal since every $t$-secant loses
exactly one copy. Repeat until no full line remains. Decreasing $t$
only increases the upper bound on $x$.

Write $n_v=t+rk_v$ as before. Each line contains an exterior point,
so $n_v\le t+c$. The identity \eqref{Phi} and $S_2\le(t-1)|B|$ give
\[
 0\le\Phi_w\le q^2\bigl(t^2-x(r-t-x)\bigr)-rq(t+x).
\]
Thus $x(r-t-x)<t^2$. If $x\ge1$, the left side is at least $r-t-1$
by concavity. This is impossible for $r\ge p^2\ge(t+1)^2$, so
\begin{equation}\label{eq:gap-large}
 c\ge q\quad\Longrightarrow\quad r=p .
\end{equation}

\guide{Finding the line.}
Let $N_v$ count the distinct support points on $v$. The pencil at a
point $a$ gives $r\sum_{v\ni a}k_v=qw_a+c$. To cancel this factor,
count a point of weight $w$ with coefficient
$\omega(w)=(1+x)w/(w+x)$. Put $M_v=\sum_{a\in v}\omega(w_a)$. Then
\[
 r\sum_v k_v M_v=\sum_a(qw_a+c)\omega(w_a)=(q+c)|B|.
\]
By \eqref{M1} some line $v$ with $j=k_v>0$ satisfies
\begin{equation}\label{eq:gap-average}
 N_v\le M_v\le\frac{(q+c)|B|}{tq+c(q+1)}
 <\frac{(1+x)(t+x)}x=t+1+x+t/x .
\end{equation}
Here $\omega(w)\ge1$ for $w\ge1$. The last expression is convex in
$x$. Its values at the endpoints are $3t+3/2$ and $r+t/(r-t-1)$,
both at most $r+1/2$. Fix this line $v$.

\guide{The powers in $R$.}
We show that
\begin{equation}\label{eq:gap-powers}
 R(V)=\sum_{|J|=t} A_J(V)^r V^J .
\end{equation}
Here $J$ is a triple of nonnegative integers, $|J|$ is their sum and
$V^J=X^{J_1}Y^{J_2}Z^{J_3}$. If $c<q$, then $c\le q-r$ and
$c+2t<q$. Thus \eqref{NF} applies. Expanding its $t$ factors from
$F=V\times V^{[q]}$ gives \eqref{eq:gap-powers}.

For $c\ge q$ we have $r=p$ by \eqref{eq:gap-large}. Here some line
weights may exceed $q$, so we give a different argument.
The coefficient of $z$ in $R(V+zV^{[q]})$ is
\[
 R(V)\sum_a w_a(a\cdot V)^{q-1}=0 .
\]
Indeed at a nonzero rational vector the sum equals $|B|$ minus the
corresponding line weight modulo $p$. It vanishes on the whole grid
and has degree only $q-1$.

Write the exponent of each monomial uniquely as $qI+pM+J$, with
$0\le J_i<p$ and $0\le pM_i+J_i<q$. Group the terms for fixed $M$
and $d=|J|$. In one nonempty group replace $V^{qI+pM+J}$ by
$W^IU^J$, retaining its coefficient, where $W,U$ are two independent
triples indexed from $1$ to $3$. The polynomial $P(W,U)$ has bidegree $(a,d)$ with
\[
 a=|I|,\qquad qa+p|M|+d=|B|,\qquad d\equiv t\pmod p.
\]
Only $V^J$ contributes to first order in the substitution above.
A contribution in coordinate $i$ increases $I_i$ by one and lowers
$J_i$ by one. The new exponents still have the prescribed digit ranges,
so they determine $M$, $d$ and the resulting monomial in $W,U$.
Different groups cannot cancel each other. Hence for each group
\[
 \mathcal D P=0,\qquad \mathcal D=\sum_{i=1}^3 W_i\frac{\partial}{\partial U_i}.
\]

If $d\ne t$, then $d\ge p+t$ and $qa\le|B|-d\le(p-1)q-p$, so
$a\le p-2$. Take a nonzero mixed derivative $T$ of $P$ in $U$ of
total order $d-p+1$. Such a derivative exists by differentiating
a chosen monomial, since each $J_i<p$ and distinct surviving monomials
stay distinct. Then $\mathcal D T=0$ and $T$ has bidegree $(a,p-1)$.
Taylor expansion in $z$ gives $T(W,U+zW)=T(W,U)$ since $p-1<p$.
Replace $W$ by $W+zU$ and use the shift $-1/z$. Clearing denominators
gives
\[
 z^{p-1}T(W+zU,U)=T(W+zU,-W).
\]
The coefficient of $z^{p-1}$ on the left is $T(W,U)\ne0$, whereas the
right side has degree at most $a\le p-2$. This proves $d=t$ in every
group, hence \eqref{eq:gap-powers}.

\guide{Counting the roots.}
Use the preceding calculation in coordinates with $v=(0,0,1)$ in the
dual plane. The lowest homogeneous part of $R(X,Y,1)$ is a product of the
$n_v$ linear factors through $v$, up to a constant. By~\eqref{eq:gap-powers}
its terms of degree $t+rj$ can only come from $J$ with third entry
zero, since $t<r$. Choosing a missing direction as infinity and setting
$Y=1$ in this homogeneous part therefore gives
\[
 \chi(X)=G(X,X^r),\qquad \deg_X G\le t,\quad\deg_Y G\le j,
 \qquad\deg\chi=t+rj .
\]
The roots of $\chi$ correspond to the $N_v$ points, with their weights.

Let $H$ be the product of the distinct irreducible factors of $G$
over the algebraic closure that involve $Y$, and put
$\delta=\deg_X H$, $b=\deg_Y H$. Each such factor involves $X$ as
well, since a factor in $Y$ alone would give a root of multiplicity
at least $r>t$. Thus $\delta,b\ge1$ and $\gcd(H,H_X)=1$ since
$\delta\le t<p$. Equality in the degree bound
$\deg\chi\le t+rj$ forces equality for every factor. Hence
$f=H(X,X^r)$ has degree $\delta+rb$ and $f'=H_X(X,X^r)$.
By the resultant identity $\gcd(f,f')$ divides
$\operatorname{Res}_Y(H,H_X)$, a nonzero polynomial of degree at most
$b(2\delta-1)$ in $X$. Consequently
\[
 N_v\ge\#\{\text{distinct roots of }f\}\ge rb+\delta-b(2\delta-1).
\]
For $b\ge2$ the last expression is at least $2r-3t+2>r$, contradicting
$N_v\le M_v<r+1/2$. Hence $b=1$ and $G=G_0(X)H^j$ with $j\delta\le t$.

Write $H=A(X)+YB(X)$. Here $\deg B=\delta$ by the degree of $f$,
and $A,B$ are linearly independent by irreducibility. Hence
\eqref{eq:binomial-count} gives at least $r-\delta+2$ distinct roots
of $f$. If $j\ge2$, each is repeated in $\chi$. Since
$\omega(w)\ge6/5$ for $w\ge2$,
\[
 M_v\ge\tfrac65(r-\delta+2)>r+1
 \qquad\text{as }6\delta\le3t<r .
\]
We are left with $j=1$ and $N_v\ge r-t+2$.

\guide{A line of weight $t+r$.}
For $x\ge t$ we have $\omega(w)=1+x(w-1)/(w+x)\ge(w+1)/2$
for $1\le w\le t$. Thus $M_v\ge(t+r+N_v)/2\ge r+1$, impossible.
For $t/(t+1)\le x\le t$ convexity gives $x+t/x<t+2$, so
\eqref{eq:gap-average} gives $M_v<2t+3\le r-t+2$, also impossible.

Hence $1/2\le x<t/(t+1)$, in particular $t\ge2$. On this interval
$M_v<3t+3/2$ by \eqref{eq:gap-average}. As $N_v\ge r-t+2$,
we must have $r<4t$ and therefore $r=p$, since $p^2\ge(t+1)^2\ge4t$.
Lemma~\ref{lem:first-line}(a) now gives $N_v\ge p+1\ge3t+2$.
This final contradiction proves the gap.
\end{proof}

\appendix
\section{Counting by local equations and traces}\label{app:facts}

Here we prove the three counting rules of Section~\ref{sec:global-polar}
for a separable extension $K/\kappa(x,y)$ of degree $t<p$, where
$\kappa=\overline{\F}_p$. Write $\mathcal X$ for the $t$ conjugate sheets
of this extension over the projective plane. We use the usual orders,
degrees and norm formula for one-variable function fields
\cite[Chs.~1, 3]{Stich}. Above an irreducible plane curve $C$ there are
one or more curves $Z$, with index $j_Z$ and residue degree $f_Z$. Thus
an equation of $C$ has order $j_Z$ at $Z$, and the functions on $Z$ form
an extension of degree $f_Z$ of the field of functions on $C$. A
\emph{divisor} is a finite formal sum of such curves with rational
coefficients, \emph{effective} if all coefficients are nonnegative. Put
\[
             \mathcal R=\sum_Z(j_Z-1)Z .
\]
This is $R_{\mathcal X}$ in the application.

\begin{proposition}\label{prop:rules}
There is a symmetric bilinear intersection number $D\cdot E$ of divisors
on $\mathcal X$, with rational values, such that the following hold.
\begin{enumerate}
\item[(a)] If $D$ and $E$ are effective and have no common curve, then
$D\cdot E$ is a finite sum of nonnegative local terms. If near a plane point $v$ the
divisor $nD$, $n>0$, is the divisor of one regular function $f$, then
the local term of $D$ and a component $Z$ of $E$ over $v$ is $1/n$ times the sum
of the orders of $f$ restricted to $Z$, over the branches of $Z$
over $v$.
\item[(b)] Adding the divisor of a rational function to $D$ leaves
$D\cdot E$ unchanged.
\item[(c)] $\mathcal R\cdot D\ge0$ for every effective $D$. More
precisely, $\mathcal R\cdot Z\ge(1-1/j_Z)f_Z\deg C$ for every curve $Z$
above a plane curve $C$.
\end{enumerate}
\end{proposition}
The main step towards (c) is the inequality
\begin{equation}\label{eq:trace-lower}
           (\mathcal R+Z)\cdot Z\ \ge\ f_Z\deg C .
\end{equation}

\guide{Guide to the proof.}
There are two ideas. First, a curve may lack a single local equation,
but some positive multiple has one. We prove this by finding a
repetition among matrices over a finite ring. Second, to handle a
curve common to both sides of a count, we prescribe the first
coefficient of a rational function along it by a trace. Neither
argument requires a resolution of singularities.
Section~\ref{app:bases} collects the facts on orders, integral
elements and bases that we need. Section~\ref{app:multiple} proves
that the local equations exist. Section~\ref{app:counts} defines the
count and proves (a), (b) and symmetry. Section~\ref{app:sign} proves
\eqref{eq:trace-lower} and (c). For the sign alone, read
Section~\ref{app:sign} with the trace formula \eqref{eq:trace-dual} and
the definition in Section~\ref{app:counts}. Section~\ref{app:formal}
explains how the counts are used on individual branches in
Section~\ref{sec:global-polar}.

\guide{Vocabulary.}
An element is \emph{integral} over a ring if it satisfies a monic
equation with coefficients in that ring. A \emph{finite module} is one
generated by finitely many elements, and an \emph{ideal} is a module
inside its ring. A \emph{prime ideal} $P$ is a proper ideal such that $ab\in P$
forces $a\in P$ or $b\in P$. Here the nonzero prime ideals consist of the functions
vanishing along a curve, or at a point. \emph{Localizing} at a prime
means allowing denominators outside it. Thus localizing at a point
allows denominators nonzero at that point. The resulting ring is
\emph{local}, meaning that its non-units form one ideal, the \emph{maximal ideal},
and the quotient by it is the \emph{residue field}. A \emph{parameter}
along a curve is a function of order one there.

\subsection{Orders and bases}\label{app:bases}
We use three affine charts of the projective plane. On each, take
the two coordinate ratios as variables $x,y$. On overlaps we allow
the denominators of the coordinate changes. All orders below are
unchanged by this convention.

On one chart put $A=\kappa[x,y]$ and let $B$ be the elements
of $K$ integral over $A$, i.e.\ satisfying monic equations over $A$.
One can compute with finitely many generators. Indeed choose a field
basis of integral elements by clearing denominators. The trace
equations put the coordinates of every element of $B$ in
$\delta^{-1}A$, where $\delta\ne0$ is the determinant of the trace
matrix of the basis. Here traces are polynomial since they are
integral and rational. Finite generation follows by the Hilbert basis
theorem. The same proof works with two-variable power series.

The integral elements after localization are obtained by allowing
the same denominators in $B$, as is seen by clearing them in a
monic equation. We use unique factorization and the ascending chain
condition for ideals in two variables, both for polynomials and for
power series.

For the series version, choose the axes so a given nonzero series
$f$ has $f(0,y)\ne0$. After multiplication by a unit suppose
$f(0,y)=y^d$. To divide by $f$ with remainder of $y$-degree below
$d$, simply divide by $y^d$ successively at each power of $x$,
subtracting the corresponding multiple of $f$. Thus the quotient
ring modulo $f$ is finite over $\kappa[[x]]$, giving the ascending
chain condition. Dividing $y^d$ itself shows that $f$ is a unit
times a monic polynomial in $y$ reducing to $y^d$ modulo $x$.
This polynomial is unique by uniqueness of the remainder. The
same procedure applies to each factor, so unique factorization
follows from that in $\kappa[[x]][y]$.

\guide{One polynomial at a time.}
For an irreducible $g$ defining $C$, allow denominators prime to $g$.
The resulting ring downstairs is denoted by $A_{(g)}$. Upstairs the
primes over $g$ give the orders $\ord_Z$. More explicitly, a prime
$P_Z$ consists of the elements of $B$ with positive order at $Z$.
Allowing denominators outside $P_Z$ gives a ring in which every
nonzero element is a unit times a power of one parameter. Its residue
field is $\kappa(Z)=\operatorname{Frac}(B/P_Z)$.

Here are elementary details of this familiar one-variable procedure.
Over a principal ideal ring we use \emph{diagonal reduction},
bringing a matrix to diagonal form by invertible row and column
operations. After allowing denominators prime to $g$, the integral
elements form a free module over $A_{(g)}$ of rank $t$ by diagonal
reduction. Modulo $g$ one gets a finite-dimensional algebra over
$\kappa(C)$, hence a product of finitely many local factors, each
with one maximal ideal. In the ring $S$
obtained by localizing at one of their primes, the maximal ideal
$\mathfrak m$ has a power in $gS$. Take the least such power $n$
and choose $a\in\mathfrak m^{n-1}\setminus gS$. Then
$(a/g)\mathfrak m\subset S$. This product cannot lie in $\mathfrak m$,
since the matrix for its action on generators of $\mathfrak m$
would give a monic equation for $a/g$, and $S$ is integrally closed,
meaning that it contains every element of its fraction field
integral over $S$.
Thus $\mathfrak m=(g/a)S$. Repeated division by this generator
terminates for nonzero elements, since otherwise the increasing chain
of principal ideals would stabilize. This proves the parameter
description. Counting the successive powers modulo $g$ gives
$\sum_{Z\mid C}j_Zf_Z=t$.

Regularity on the chart is precisely nonnegative order on every
curve. Indeed membership above $g$ can be tested at all the primes
over $g$, by clearing denominators. Testing every $g$ then makes
all coefficients of the characteristic polynomial integral at
every irreducible denominator, hence polynomial. The same test
works near a plane point $v$, allowing all denominators nonzero
at $v$ and testing just the curves over curves through $v$. We
denote these rings by $A_v,B_v$. We use one $B_v$ for all points
over $v$ together. These points are the maximal ideals of the finite
algebra obtained by setting $x,y$ equal to their values at $v$.

\guide{The trace test.}
For a divisor $E=\sum d_Z Z$ with integral coefficients let
$L(E)$ consist of the fractions $h\in K$ with $\ord_Z h\ge-d_Z$
on the chart in question. The \emph{trace dual} of $B$ consists
of those $h\in K$ with $\operatorname{Tr}(hb)\in A$ for every $b\in B$.
Then
\begin{equation}\label{eq:trace-dual}
     L(\mathcal R)=\{h:\operatorname{Tr}_{K/\kappa(x,y)}(hB)\subset A\}.
\end{equation}
Allow denominators prime to an irreducible $g$ defining $C$.
The calculation works also for an irreducible power series.
For an integral element $a$ write $\bar a_Z$ for its residue and
$\operatorname{tr}_Z$ for the trace from $\kappa(Z)$ to $\kappa(C)$.
Reduction of the multiplication matrix modulo $g$ gives
\[
  \operatorname{Tr}(a)\bmod g
        =\sum_{Z\mid C}j_Z\operatorname{tr}_Z(\bar a_Z).
\]
Indeed, in the local factor belonging to $Z$ the successive powers
of a parameter give $j_Z$ layers, each a copy of $\kappa(Z)$.
On each layer $a$ acts by multiplication by $\bar a_Z$.
The same calculation with determinants gives the product of the
residue norms raised to the powers $j_Z$.

If $\ord_Z h\ge1-j_Z$ everywhere above $g$, then $ghb$ has
zero residue on every such curve for every integral $b$. Thus
$g\operatorname{Tr}(hb)$ is divisible by $g$. Conversely, if
$\ord_Z h\le-j_Z$ at some $Z$, choose $b$ so that $ghb$ is
integral with residue one there and zero at all the other curves
over $g$. This is just the Chinese remainder theorem. At $Z$
prescribe $b$ to agree with $(gh)^{-1}$ up to order
$-\ord_Z(gh)$ inclusive, and elsewhere prescribe sufficiently
many zero coefficients. Then $g\operatorname{Tr}(hb)$ reduces
to $j_Z f_Z\ne0$, since $j_Z,f_Z<p$. This proves \eqref{eq:trace-dual}.

In an integral basis at $g$ the trace matrix has determinant of order
$\sum_{Z\mid C}(j_Z-1)f_Z$. Indeed diagonal reduction shows that
a diagonal entry of order $a$ allows a pole of order $a$ in the
corresponding dual coordinate. Thus the determinant order counts
the number of free residue coefficients added in passing to the
trace dual. The test just proved adds $j_Z-1$ layers of dimension
$f_Z$ at each $Z$. In particular only finitely many curves occur
in $\mathcal R$.

\guide{Bases at a point.}
For a fixed curve $D$ consider the ideals
\[
             M_i=\{h\in B:\ord_D h\ge i\},\qquad i=0,1,\ldots .
\]
In particular $M_0=B$. We need the following freedom of choice.
Whenever $A'=\kappa[a,b]\subset B$ is a polynomial ring over which
$B$ is finite, each $M_i$ has a basis over $A'$ locally at every
point of the $(a,b)$-plane. Translate that point to the origin.
If $b h\in aM_i$ with $h\in M_i$, then $h/a\in M_i$. Indeed no
curve can have $a=b=0$ since $B/(a,b)B$ is finite-dimensional.
On curves where $a$ vanishes use $h/a=(bh/a)/b$, and elsewhere
use $h/a$ directly. A torsion element is one killed by a nonzero
scalar. Thus $M_i/aM_i$ at the origin has no nonzero torsion over
the local ring of $\kappa[b]$ at zero, and has a basis by diagonal
reduction. Lift this basis. The lifts generate,
since a finite module $N$ with $N=aN$ is zero locally (write this
equality on generators and invert a matrix congruent to the identity
modulo $a$). They are independent by cancelling the common power of
$a$ in a relation and reducing modulo $a$.

Consequently any $A'$-linear map from $M_i$ to a quotient module
lifts to the original module. This is immediate locally by lifting
the images of a basis. For clarity, write the lifting problem on
finitely many generators and relations. The multipliers in $A'$
for which the map times that multiplier lifts form an ideal. By
clearing the finitely many denominators of each local solution,
the ideal is contained in no maximal ideal, so contains $1$.
This also works for arbitrary target modules. The same local basis
argument for $B$ works over $\kappa[[x,y]]$, with reduction modulo
$x$ and diagonal reduction over $\kappa[[y]]$.

\subsection{One local equation for a multiple of a curve}\label{app:multiple}
Fix a plane point $v$, say the origin, and a curve $D$ over a curve
through $v$. We seek $f\in B_v$ of positive order on $D$ and order
zero on every other curve above a plane curve through $v$. For
comparison, in the ring with $z^2=xy$ the curve $x=z=0$ occurs twice
in the single equation $x=0$. This is the one place where we use that
the constants are $\overline{\F}_p$, since every element of $\kappa$ lies in a
finite field. The analogous statement can fail over the complex numbers.

\guide{How many coefficients must we remember?}
In bases over $A_v$, multiplication by the generators of $B$ on an
ideal $M_i$ is given by $t$ by $t$ matrices. We will show that for
two such ideals to be isomorphic it suffices that these matrices
agree modulo $(x^{2\ell},y^{2\ell})$ for some $\ell$ independent of $i$.
The key is a way to lift maps while keeping them linear over $B$.

\guide{Lifting with a multiplier.}
Call $d\in B$ a \emph{multiplier} if the following holds for every
$i$, every surjection $N\to N'$ of $B$-modules and every $B$-linear map
$\phi:M_i\to N'$. We require that $d\phi$ lift to a $B$-linear map $M_i\to N$.
The multipliers form an ideal, and the definition does not depend on
$i$. We show that
on each curve $Z$ some multiplier is nonzero.

Write the equation of the image of $Z$ as $g(X,Y)=0$ in linear
coordinates in which $g$ is monic in $X$ and $g_X\ne0$. Such a
direction exists since $\kappa$ is infinite and perfect and $g$
is irreducible. Choose $a_0\in B$ of order one at $Z$, by clearing
a denominator outside $P_Z$. Put
\[
             a=a_0+g^n,\qquad b=Y .
\]
For large $n$ we have $\ord_Z a=1$ and $B$ is finite over
$A'=\kappa[a,b]$. Indeed substitute $a-g^n$ for $a_0$ in its
monic equation over $\kappa[X,Y]$. The highest power of $X$ comes
only from the leading term and has constant coefficient $\pm1$.
Thus $X$ is integral over $A'$ and $a,b$ are algebraically independent.

Take generators $z_1,\ldots,z_l$ of $B$ as an $A'$-algebra.
In $\kappa(Z)$ each $z_i$ satisfies an equation $F_i(b,z_i)=0$
with nonvanishing derivative in $z_i$, since $\kappa(Z)$ is
separable over $\kappa(b)$. As $a$ is a parameter at $Z$, clearing
denominators there gives relations in $B$
\[
       P_i(z)=e_i(z) F_i(b,z_i)-a\,d_i(z)=0,\qquad e_i\notin P_Z .
\]
Here $d_i,e_i$ are polynomials in the generators over $A'$.
Take a second copy $z'$ with the same $a,b$. Subtract one
coordinate at a time, obtaining
\[
 P_i(z)-P_i(z')=\sum_j \Delta_{ij}(z,z')(z_j-z'_j),\qquad
 \det \Delta(z,z')=\sum_h u_h(z)v_h(z').
\]
With both copies satisfying the relations, the adjugate identity
gives $(z_j-z'_j)\det \Delta=0$ for every $j$.

Choose an $A'$-linear lift $L$ as above. The map
\[
                  m\longmapsto\sum_h u_h L(v_hm)
\]
is $B$-linear. Indeed let $z_j$ act by multiplication outside $L$
and $z'_j$ by multiplication inside it. These actions commute,
agree on $A'$ and satisfy both sets of relations. The adjugate
identity says precisely that the new map commutes with each
generator. Modulo the kernel of $N\to N'$ it gives the original
map times $\det \Delta(z,z)$. This determinant is nonzero on $Z$, since
there the matrix is diagonal with entries $e_i F_i'(b,z_i)\ne0$.

The multiplier ideal therefore contains the powers $x^\ell$ and
$y^\ell$, for some $\ell$, after allowing denominators nonzero at $v$. Indeed for each $g$
it becomes the unit ideal over $A_{(g)}$, since it is contained in
none of the primes over $g$.
Clearing denominators gives a multiplier in $A$ prime to $g$.
Fix a nonzero plane multiplier. A general linear combination
of others avoids all its prime factors. These two coprime
polynomials have a finite-dimensional quotient algebra, so locally
at $v$ their ideal contains the asserted powers. The lifting property persists locally. Restrict a map to
the original $M_i$, lift there and extend by the allowed denominators.

\guide{Two divisions.}
Work now over $A_v,B_v$, retaining the notation $M_i$.
Suppose $M_i$ and $M_j$ are isomorphic modulo $(x^{2\ell},y^{2\ell})$
as $B_v$-modules, i.e.\ there is an isomorphism
\[
  M_i/(x^{2\ell},y^{2\ell})M_i \longrightarrow M_j/(x^{2\ell},y^{2\ell})M_j
\]
commuting with multiplication by the elements of $B_v$. Compose
it with reduction on $M_i$. Multiply this map by $y^\ell$ and lift to
$M_j/x^{2\ell}M_j$. Its values are divisible by $y^\ell$, so divide by
$y^\ell$, which is injective modulo $x^{2\ell}$ by freeness over $A_v$.
The map so obtained still agrees with the given one modulo
$(x^{2\ell},y^\ell)$. Next multiply by $x^\ell$, lift to $M_j$ and
divide by $x^\ell$. The final map gives the original isomorphism
modulo $(x^\ell,y^\ell)$. Its square matrix over $A_v$ therefore has
unit determinant, proving $M_i\simeq M_j$.

\guide{Why a repetition occurs.}
Use a primitive element of $K$ over $\kappa(x,y)$ and choose a
power of coefficient Frobenius fixing its equation. It acts on $K$
by fixing the primitive element and $x,y$. A further power fixes
a finite list of generators of $B$ and fixes $D$, since it fixes
the plane equation and permutes the finitely many curves above it.
It also fixes the point $v$, whose coordinates lie in a finite field.
Thus one and the same Frobenius power preserves every $M_i$.

Write $\sigma$ for this power, acting on constants by
$c\mapsto c^{q_0}$. Each $M_i$ has a basis over $A_v$ fixed
by $\sigma$. To see this, take a generator $h$ before localization.
It has finite orbit, say $\sigma^n h=h$. Choose an $\F_{q_0}$-basis
$c_1,\ldots,c_n$ of $\F_{q_0^n}$. The elements
\[
                         \sum_{a=0}^{n-1}\sigma^a(c_jh)
              \qquad(1\le j\le n)
\]
are fixed and their $\kappa$-span contains $h$. Indeed the matrix
$(c_j^{q_0^a})$ is invertible. A dependence among its rows would
give a nonzero $\F_{q_0}$-linear polynomial of degree less than
$q_0^n$ vanishing on all of $\F_{q_0^n}$. Apply this to a finite
set of generators, then select a basis modulo $(x,y)$ as above.
In these bases the multiplication matrices for the fixed generators
of $B$ have entries fixed by Frobenius. Modulo $(x^{2\ell},y^{2\ell})$ there
are only finitely many such matrices, as each coefficient belongs
to one fixed finite field. Thus two ideals with $i<j$ are isomorphic.

Any isomorphism between them is multiplication by a fraction $f$,
as one sees on passing to $K$. At $D$ the minimum order in $M_i$
is $i$ and at every other curve over $v$ it is zero, by localization
at the corresponding prime. Comparing with $M_j$ gives
\[
                      \Div f=(j-i)D\qquad\text{over }v .
\]
This proves the assertion. Taking products and quotients supplies
a local equation for a positive multiple of any divisor. For the
general geometric result giving such multiples over $\overline{\F}_p$
see \cite[Theorem~4.5]{Tanaka}. The argument here uses only the polynomial
rings and the finite field.

\subsection{The count and its symmetry}\label{app:counts}
First suppose the divisor $E$ has coefficient zero on an irreducible
curve $Z$. At each plane point $v$ take an equation $f$ for $nE$
over $v$ as above. On every branch of $Z$ over $v$ count
\[
                        \frac1n\ord(f|_Z).
\]
Here $f|_Z$ is the nonzero residue in the one-variable field
$\kappa(Z)$, and a branch is a place of this field. The sum is
$E\cdot Z$. It is independent of the choices, since two equations
for the same multiple differ by a unit of $B_v$. Only finitely
many terms are nonzero. An equation chosen at $v$ serves at every
point off finitely many plane curves avoiding $v$. Let $h_v$ be the
product of their homogeneous equations. By the Hilbert basis theorem
the ideal generated by all the $h_v$ is generated by finitely many of
them, and these have no common zero, since no $h_v$ vanishes at its own
point $v$. So finitely many such neighbourhoods cover the plane. On
each, a nonzero function on $Z$ has only finitely many zeros and poles. For $E$ effective,
$f\in B_v$, so each term is nonnegative.

If $Z$ occurs in $E$, subtract the divisor of a rational function
of the prescribed order at $Z$ and use the same definition. Two
choices differ by a quotient of order zero there, whose residue
has equally many zeros and poles on $Z$. This proves independence,
additivity and invariance under adding a principal divisor, i.e.\
the divisor of a rational function. Clear denominators for rational
coefficients.

\guide{A fractional count.}
In the example $z^2=xy$ take $D:x=z=0$ and $Z:y=z=0$. Locally
$\Div x=2D$. On $Z$ the function $x$ has a simple zero at the
origin, so the contribution is $1/2$. Reversing $x,y$ gives the
same answer.

\guide{Why the two orders give the same answer.}
Let $f,g$ define $nD,n'Z$ over $v$, where $D,Z$ are distinct
irreducible curves meeting above $v$. We claim that their local count
over $v$ is
\begin{equation}\label{eq:local-length}
 \frac{\dim_\kappa B_v/(f,g)}{nn'}.
\end{equation}
Use the same ideals $M_i$ as above. We have
$B_v=M_0\supset\cdots\supset M_n=fB_v$ by the order test.
Choose $u\in B_v$ of order one at $D$. Put $S=B_v/P_D$.
The map $h\mapsto(h/u^i)|_D$ identifies $M_i/M_{i+1}$ with a
finitely generated $S$-module $N_i$ in $\kappa(D)$ containing $S$.
Since $\ord_D g=0$, we have $M_i\cap gB_v=gM_i$. Thus reducing
the chain modulo $g$ gives $n$ successive quotients $N_i/gN_i$
for $B_v/(f,g)$. Here $g$ acts on $N_i$ by its residue on $D$.

We may replace each $N_i$ by $S$ and then by the ring of integral
functions on the branches of $D$ over $v$. Indeed both enlargements
of $S$ have finite-dimensional quotient. For $N_i$ clear a common
denominator. For the integral functions, project the image of $D$
onto a separating coordinate with monic equation in the other one.
Before localization both rings are finite over the one-variable
polynomial ring by the trace argument and have the same rank.
This also shows that a quotient by a nonzero denominator is
finite-dimensional.

Why is the dimension modulo $g$ unchanged? For $S\subset N$ as
above, count $\dim_\kappa N/gS$ in two ways, inserting first $S$
and then $gN$. The extra terms cancel since multiplication by $g$
identifies $N/S$ with $gN/gS$. In the ring of integral functions
we simply count parameter powers on each branch. Hence
\[
 \dim_\kappa B_v/(f,g)=n\sum_{\xi\mid v\text{ on }D}\ord_\xi(g|_D)
                    =n'\sum_{\eta\mid v\text{ on }Z}\ord_\eta(f|_Z).
\]
This proves \eqref{eq:local-length} and symmetry. The same calculation
can be localized at any one point above $v$.

\subsection{The sign from polynomial interpolation}\label{app:sign}
The coefficient of $Z$ in $\mathcal R+Z$ is $j_Z$. To count
against $Z$ we need a function $h$ with a pole of that exact order.
We will arrange for the count after cancellation to have no negative
terms, and to gain the whole contribution of a line at infinity.

Fix $Z$ over $C$. Choose affine coordinates so the equation $g(x,y)$
of $C$ is monic in $y$ of degree $\deg C$ with $g_y\ne0$.
Put $S=A/(g)$ and $P=P_Z$. Use $\operatorname{Tr}$ for the trace
from $K$ and $\operatorname{tr}$ for the trace from $\kappa(Z)$ to
$\kappa(C)$. The essential step is to find $h\in L(\mathcal R+Z)$
on this chart such that
\begin{equation}\label{eq:trace-prescribe}
       g\operatorname{Tr}(hb)\bmod g
        =g_y\operatorname{tr}(b\bmod P)\qquad(b\in B).
\end{equation}

Why include the derivative? The trace on the right belongs to
$\kappa(C)$ and is integral over $\kappa[x]$. For any such element
$u$ we have $g_yu\in S$, even at singularities of $C$. Indeed let
$y_i,u_i$ be the corresponding conjugates over $\kappa(x)$.
The interpolation polynomial
\[
                 \sum_i u_i\prod_{l\ne i}(\Xi-y_l)
\]
has coefficients in $\kappa(x)$ integral over $\kappa[x]$, hence
polynomial. Its value at $\Xi=y$ is $g_yu$. This proves the assertion.

The right side of \eqref{eq:trace-prescribe} is therefore an
$A$-linear map $B\to A/(g)$, nonzero already on $1$ since $f_Z<p$.
Lift it to a map $B\to A$ by the basis argument above. Over the
fraction field every linear functional is a trace pairing, so
write the lift as $b\mapsto\operatorname{Tr}(ghb)$. It sends $P$
into $(g)$. Applying \eqref{eq:trace-dual} to all products of an
element of $P$ with elements of $B$ gives
$hP\subset L(\mathcal R)$. This allows one extra pole at $Z$
and none elsewhere, since the least order in $P$ is one at $Z$
and zero at every other curve. The extra pole must occur, since
otherwise the left side of \eqref{eq:trace-prescribe} would vanish.
Thus $\ord_Z h=-j_Z$. Any two solutions differ by an element of
$L(\mathcal R)$, by the same trace test.

\guide{The gain at infinity.}
All points of $C$ at infinity are in the chart
$x'=1/x,\ y'=y/x$ by monicity. The equation there is
$g'=x^{-\deg C}g$, again monic, and $g'_{y'}=x^{1-\deg C}g_y$.
Construct $h'$ by \eqref{eq:trace-prescribe} on this chart.
On the overlap $h$ and $x'h'$ have the same leading term along
$Z$. Indeed
\[
 g'\operatorname{Tr}(hb)\bmod g'
       =x^{-\deg C}g_y\operatorname{tr}(\bar b)
       =x'g'_{y'}\operatorname{tr}(\bar b).
\]
Their difference has order at least $1-j_Z$ there, by the trace test
on the overlap. As $x'h'$ has order exactly $-j_Z$ along $Z$, the
quotient $h/(x'h')$ is $1$ plus a function of positive order along $Z$,
and its restriction to $Z$ is $1$.

Now $\mathcal R+Z+\Div h$ has coefficient zero on $Z$. At a finite
point, if $\psi$ defines $n(\mathcal R+Z)$, then $\psi h^n$ is integral
and has order zero along $Z$. At a point at infinity let $\psi$ be a
local equation of $n(\mathcal R+Z)$ there. By the last paragraph the
restriction of $\psi h^n$ to $Z$ equals that of $\psi(x'h')^n$. Since
$\psi(h')^n$ is integral, each branch contributes at least the order of
$x'$, after division by $n$. These orders sum to $f_Z\deg C$, the
degree of the projection of $Z$ to the $x$-line. This proves
\eqref{eq:trace-lower}.

Finally, putting $j=j_Z$, we have
\[
 j\,\mathcal R\cdot Z
   =(j-1)(\mathcal R+Z)\cdot Z+
                  \bigl(\mathcal R-(j-1)Z\bigr)\cdot Z .
\]
The last count involves only distinct curves and is nonnegative.
This gives $\mathcal R\cdot Z\ge(1-1/j_Z)f_Z\deg C$, and (c) of
Proposition~\ref{prop:rules} follows by bilinearity, since $\mathcal
R\cdot Z\ge0$ also for the curves $Z$ not in $\mathcal R$, by (a).

\subsection{Separating branches at a point}\label{app:formal}
We record how to use the counts with power series. Take the origin
for $v$ and replace $A_v$ by $\widehat A=\kappa[[x,y]]$. This
passage to formal power series is called \emph{completion}. The same
basis and multiplication table for $B_v$ give an algebra $\widehat B$
over $\widehat A$. Over the fraction field it splits as a product of
fields, since the original field extension is separable.

\guide{Testing integrality after passing to series.}
Test one irreducible series at a time. If it does not divide the
trace determinant, the trace equations show that all integral
elements already have integral coordinates there. Otherwise it
divides a unique irreducible polynomial factor $g$ of the determinant
and does so just once in $g$. Indeed two coprime polynomials
have no common formal branch by elimination. A repeated formal
factor of $g$ would also divide every partial derivative. As $g$
is irreducible over a perfect field, some partial is nonzero and
coprime to $g$. Thus $g$ is still a parameter
downstairs along this branch.

The residue field $\kappa(C)$ of $g=0$ now extends to the field
of the branch. Each separable residue field $\kappa(Z)$ over it
splits into fields of the same total degree by factoring its
defining polynomial. Localize at one of the resulting primes
of $\widehat B$ above the irreducible series. A denominator outside
$P_Z$ remains invertible there, so the original
parameter $z$ at $Z$ still generates the maximal ideal. In fact
modulo $z$ we have just one of these fields, and $z^{j_Z}$ is
$g$ times a unit. To see the reduction explicitly, first reduce
the multiplication table modulo $g$ and extend the residue field.
Its local factors before extension have maximal ideal generated
by $z$ modulo $g$, and this ideal is nilpotent. After factoring
the residue polynomial the quotient by $z$ in each local factor
is therefore a field. Since $g$ is a nonzero divisor by freeness,
so is $z$. Repeated division as before proves that each local ring
has the order test, with index still $j_Z$. Hence all integral
elements have integral coordinates at this irreducible series too.
Testing all denominators in the factorial ring $\widehat A$ proves
the assertion.

In particular the elements selecting the individual field factors
(one in one factor and zero elsewhere) are integral. Thus
$\widehat B$ itself splits into their rings of integral elements.
Each has one point over the origin. Indeed the monic minimal
polynomial of any integral element reduces to a polynomial with
a single distinct root. Otherwise two coprime factors lift by
successive correction in homogeneous degrees, contradicting
irreducibility. Distinct points would give different residues of
some element. Setting $x=y=0$ gives the same multiplication table
as before completion. This proves that the field factors correspond
exactly to the points over $v$.

\guide{Restricting to one plane branch.}
At an irreducible equation $g$ of $C$, multiplication by an integral
$f\ne0$ has determinant $\Nm(f)$. Diagonal reduction counts the
successive parameter powers in the quotient by $f$, giving
\[
           \ord_g\Nm(f)=\sum_{Z\mid C} f_Z\ord_Z f .
\]
Each power at $Z$ contributes $f_Z$ residue coefficients.
Thus if $Y_L$ has index and residue degree one over a line $L$ and
$\Div f=nY_L$ over $v$, the norm of $f$ is a unit times the
$n$th power of the equation of $L$.
Take a branch $\gamma$ of an irreducible plane curve $C$ through
$v$, different from $L$. Write $I_v(\gamma,L)$ for the order of
the equation of $L$ on this branch. On every branch
$\xi$ above $\gamma$ on a curve $Z$ put
$I_\xi(Z,Y_L)=\ord_\xi(f|_Z)/n$. Then
\begin{equation}\label{eq:branch-norm}
        \sum_{Z,\xi\mid\gamma} j_Z I_\xi(Z,Y_L)=I_v(\gamma,L).
\end{equation}
Indeed restrict the determinant of multiplication by $f$ to
$\gamma$. The field of a formal branch is the completion
of $\kappa(C)$ at that place, the Laurent series field in a local
parameter. Indeed project onto a separating
coordinate $x$ with the other coordinate satisfying a monic equation.
The plane curve ring embeds in its ring of integral functions
with finite-dimensional quotient, as in Section~\ref{app:counts}.
Passing to series at $x=0$ and then inverting $x$ kills the quotient
(by diagonal reduction). On one side this factors the monic
equation over $\kappa((x))$. On the other it separates the places
over zero by the Chinese remainder theorem. The same argument for
$Z$ shows that the factors above $\gamma$ correspond to its places
over that branch.

In each factor the successive powers of $z$ modulo $g$, the
equation of $C$,
give $j_Z$ copies of the residue field. Thus the determinant is
the product of the corresponding residue norms to powers $j_Z$.
Taking orders proves the formula. When the branch is $L$ itself,
the individual terms for $Z\ne Y_L$ remain defined. If a regular
element $h$ vanishes along $Y_L$ and is nonzero on $Z$, then
$I_\xi(Z,Y_L)\le\ord_\xi(h|_Z)$, simply because $h^n/f$ is regular.
In particular, at a point outside $Y_L$ one can take such an $h$
nonzero there. Then $f$ is a unit there too. This explains why
only the active groups contribute in Section~\ref{sec:slopes}.

\paragraph{Declaration of use of generative AI and AI-assisted technologies.}
This research was based on the ideas of the author; then many details, parts, drafting and proofreading were  assisted by AI tools. The tools used: ChatGPT Astra and Claude Opus 5.5. Finally,
the author reviewed and edited all content and takes full responsibility
for the manuscript.

\end{document}